\documentclass[11pt]{article}
\usepackage[letterpaper,margin=1in]{geometry}
\usepackage{amsmath,amssymb,amsthm}
\usepackage{times}
\usepackage{bm,graphicx,xcolor}
\usepackage[labelfont=bf,labelsep=period,font=small]{caption}
\usepackage[authoryear,round]{natbib}
\usepackage[hidelinks]{hyperref}
\theoremstyle{plain}
\newtheorem{theorem}{Theorem}
\newtheorem{proposition}{Proposition}
\newtheorem{lemma}{Lemma}
\newtheorem{corollary}{Corollary}
\theoremstyle{definition}
\newtheorem{definition}{Definition}
\newtheorem{assumption}{Assumption}
\newtheorem{example}{Example}
\theoremstyle{remark}
\newtheorem{remark}{Remark}

\newenvironment{proof}[1]{\par\smallskip\noindent{\itshape #1}\ \ignorespaces}{\par\smallskip}
\newcommand{\Halmos}{\mbox{\quad$\square$}}
\newcommand{\up}{\rule{0pt}{13pt}}
\newcommand{\down}{\rule[-5pt]{0pt}{5pt}}
\newsavebox{\tabbox}
\newcommand{\TABLE}[3]{\caption{#1}\begin{center}\footnotesize\let\small\footnotesize\setlength{\tabcolsep}{4.5pt}%
  \sbox{\tabbox}{#2}\ifdim\wd\tabbox>\linewidth\resizebox{\linewidth}{!}{\usebox{\tabbox}}\else\usebox{\tabbox}\fi\end{center}%
  \if\relax\detokenize{#3}\relax\else{\footnotesize\noindent #3\par}\fi}
\newcommand{\FIGURE}[3]{\begin{center}#1\end{center}\caption{#2}%
  \if\relax\detokenize{#3}\relax\else{\footnotesize\noindent\textit{Note.} #3\par}\fi}
\newcommand{\ECHead}[1]{{\noindent\Large\bfseries #1\par}\addcontentsline{toc}{section}{#1}\bigskip}
\makeatletter
\newcommand{\ECreset}[1]{\setcounter{#1}{0}%
  \expandafter\def\csname the#1\endcsname{EC.\arabic{#1}}%
  \expandafter\def\csname theH#1\endcsname{EC.\arabic{#1}}}
\newcommand{\ECSwitch}{\clearpage
  \ECreset{section}\ECreset{equation}\ECreset{table}\ECreset{figure}%
  \def\thesubsection{\thesection.\arabic{subsection}}\def\theHsubsection{\theHsection.\arabic{subsection}}%
  \ECreset{theorem}\ECreset{proposition}\ECreset{lemma}\ECreset{corollary}%
  \ECreset{definition}\ECreset{assumption}\ECreset{example}\ECreset{remark}\ECreset{algo}}
\makeatother

\newcommand{\C}{\mathcal{C}}
\newcommand{\B}{\mathcal{B}}
\newcommand{\T}{\mathcal{T}}
\newcommand{\X}{\mathcal{X}}
\newcommand{\F}{\mathcal{F}}
\newcommand{\Pred}{\mathrm{P}}
\newcommand{\R}{\mathrm{R}}
\newcommand{\E}{\mathbb{E}}
\newcommand{\ind}{\mathbb{1}}
\newcommand{\Vstat}{V^{\mathrm{stat}}}
\newcommand{\VPI}{V^{\mathrm{PI}}}

\newcommand{\cE}{\mathsf{E}}
\newcommand{\cN}{\mathcal{N}}
\newcommand{\cH}{\mathcal{H}}
\newcommand{\cD}{\mathcal{D}}
\newcommand{\cM}{\mathcal{M}}
\newcommand{\cL}{\mathcal{L}}
\newcommand{\cV}{\mathcal{V}}
\newcommand{\Lgen}{\mathcal{L}^{\mathrm{gen}}}
\newcommand{\Lpr}{\mathcal{L}^{\mathrm{pr}}}
\newcommand{\Lown}{\mathcal{L}^{\mathrm{own}}}
\newcommand{\Lst}{\mathcal{L}^{\mathrm{st}}}
\newcommand{\Lfr}{\mathcal{L}^{\mathrm{fr}}}
\newcommand{\Lx}{\mathcal{L}^{\times}}
\newcommand{\Bop}{\mathsf{T}}
\newcommand{\Wbar}{\overline{W}}
\newcommand{\RH}{\mathrm{RH}}
\newcommand{\LA}{\mathrm{LA}}
\newcommand{\PRH}{\mathrm{PRH}}
\newcommand{\Ncdf}{\mathsf{N}}
\newcommand{\Var}{\mathrm{Var}}
\newcommand{\sd}{\mathrm{sd}}
\newcounter{algo}

\title{Scheduling with Start-Triggered Revelation: Dual Bounds, Probing Policies, and an Application to Open-Pit Mining}
\author{Andr\'es H. Catal\'an \and Dar\'io A. Canut-de-Bon}
\date{December 2026}

\begin{document}
\maketitle
\vspace{-1.5em}
\begin{center}\small
Department of Engineering Sciences, Universidad Andres Bello, Vi\~na del Mar 2531015, Chile
\end{center}

\begin{abstract}
In many planning problems, work obeys precedence and capacity constraints, and the payoff of an item, observed only once it starts, is informative about items not yet started. For open-pit mining under geological uncertainty, we ask how much re-planning loses and when scheduling for information pays. Using information relaxation duality, we show that under precedence, start indicators describe what a policy cannot yet have seen. Penalties built on them are valid under arbitrary dependence and any choice of features, and keep the relaxed problem a scheduling problem. We establish strong duality and exactness conditions for simple families; deciding whether adaptivity has value is NP-hard. Re-planning never pays for information; we relate the gain from probing to what a probe adds beyond what the natural sequence of work reveals, and propose a probing policy. In experiments with dual bounds, re-planning is near optimal when outer pushbacks are profitable, and probing adds almost nothing when they are marginal but geology is spatially continuous. When a marginal decision hinges on information specific to it, probing improves on re-planning by 12\% to 31\% in a designed family and by 4\% to 18\% on real geometries with an added pushback-specific grade effect.

\end{abstract}

\section{Introduction}\label{sec:intro}

Many sequential planning problems share the following structure. Work is divided into items that must be carried out in an order compatible with precedence constraints and with limited capacity; the payoff of an item is uncertain; and what is learned about an item comes from starting it or a related item. What is observed at that point is informative about items that have not been started, because the uncertain quantities are statistically dependent. The order in which the work is done therefore determines what the decision maker learns and when, and a schedule can be chosen in part for the information it will produce. Open-pit mines are a leading example: the grades of a portion of a deposit become known when it is drilled for blasting and mined, and through spatial correlation they sharpen the estimates of what is still in the ground. Information can also be bought apart from production, as when a mine drills ahead of mining; a drilling campaign is then an item of its own, with a cost, no tonnage, and an informative signal, and the model covers it as well. Exploration campaigns over dependent prospects and the sequencing of clinical trials have the same form.

In mining the stakes are large and the available tools are uneven. Deterministic production scheduling is solved to near optimality at industrial scale \citep{chicoisne2012,rivera2020}. Under geological uncertainty, most models fix one extraction sequence before any uncertainty is resolved \citep{goodfellow2016,lamghari2014}, and the studies that let the schedule respond to revealed grades re-optimize the plan in a rolling horizon and measure the result against a planner who knows every grade in advance \citep{lagos2020,armstrong2021}. That benchmark can lie far above what any policy can earn. Two questions have therefore remained open, in mining and in the general problem. How much value does plain re-planning leave on the table? And when does it pay to schedule deliberately for information, for instance by opening a marginal pushback earlier than any plan would, or by drilling it, in order to see what it contains?

This paper studies both questions in a general model, which we call precedence-constrained scheduling with \emph{start-triggered revelation}. Items are partially ordered, each item carries a random signal, the joint law of the signals is arbitrary, and the signal of an item is revealed when the item starts. In the mine, the items are bench-phases and the signals are block grades drawn from a spatial random field. The information available to the decision maker is thus controlled by the schedule itself. We show that the adaptive problem is hard even when its deterministic counterpart is trivial, so we look for two things: upper bounds on the value of every adaptive policy that are tighter than the perfect-information bound, and policies whose distance to those bounds can be measured.

Our bounds come from information relaxation duality \citep{bss2010}, in which the decision maker is allowed to use future information and is charged a penalty for doing so. When observations depend on actions, the penalties in the literature are differences of conditional expectations of an approximate value function along the action-dependent history \citep{brownsmith2022,min2025,sha2025}. An approximate value function is easy to name here, the value of the plan re-optimized at the current conditional means, but the penalty it generates conditions on what the schedule itself has observed, so the relaxed problem loses the structure of the deterministic scheduling problem. Scenario trees with conditional nonanticipativity constraints \citep{goelgrossmann2006,boland2008} rely on scenarios that share their early observations, and with continuous signals any two sampled scenarios are told apart by the first observation.

Our first contribution is a way around both obstacles. The set of items started by a feasible schedule is closed under predecessors, so the event that neither an item nor any of its successors has been observed is described by a single start indicator, and on that event every nonanticipative decision is a function of the signals outside the successor set of the item. Penalties built from functions that are centered given those signals therefore have zero mean under every admissible policy, whatever the dependence among the signals. Formally, they are the penalties of the standard duality for a better-informed decision maker who, as long as nothing in a successor set has started, knows every signal outside it, and every admissible policy is of this kind. What is new is the choice of the better-informed class and what it does to the relaxed problem. The conditioning does not depend on the policy, validity requires no value function, and for the \emph{start penalties}, whose charge is linear in the start indicators, the relaxed problem on each sample path is the deterministic scheduling problem with modified start costs, and the bound is convex in the penalty weights. With finitely many schedules and an arbitrary law of the signals, the families of penalties are the Lagrange multipliers of explicit measurability requirements, the simplest being that the start period of an item be measurable with respect to the signals outside its successor set. This orders the families in a hierarchy of relaxations and tells what each of them cannot detect. The largest family attains the optimal value, with or without a discretization of production, which adapts the strong duality of \citet{bss2010} to a conditioning set that the schedule chooses.

We then ask when the simple families are exact. Decomposing the ideal penalty into own innovations, one per started item, and lateral terms, we show that the family gated by single start indicators attains the optimal value when the signals have a lateral Markov property, which covers chains, independent sectors, and tree-structured Markov fields, and that it attains it in the limit under a positivity condition. The property fails in a pit, where a bench-phase has two immediate predecessors and the field is correlated in every direction; there the decomposition says which terms the simple family leaves unpriced. Examples separate the families of the hierarchy, and a bound identifies the gap left by the simplest penalties with the value of lateral information.

Such bounds matter because the adaptive problem is hard. Deciding whether adaptivity has any value is strongly NP-hard in two-period instances without precedence relations or binding capacity, where the deterministic problem is solved by inspection. The problem is in NP when scenarios are listed explicitly, and it is polynomial when, in addition, the width of the precedence order is bounded and items are processed whole. The dual bound of a start penalty, by contrast, costs one deterministic scheduling problem per sample path.

The same objects explain what re-planning does and does not do. When rewards are linear in the item values, re-planning with conditional means is the open-loop feedback controller of the problem; that it never does worse than a static plan is a classical property \citep{bertsekas2005}, which we use and do not claim. What re-planning ignores is the \emph{information premium} of a decision, the probing term of dual control \citep{barshalom1974}. We give in closed form the wedge of stripping costs on which re-planning earns nothing although the optimal value is positive, and instances in which it forfeits all the value. We propose a probing policy with commitment whose guarantee, relative to the static plan, holds for arbitrary sets of candidate probes, and we show that a policy and a penalty generated by the same approximate value function bracket the optimal value, with an exact expression for the slack. Finally, we bound the information premium of a decision by what it reveals beyond what has been observed, and its advantage over the re-planning decision by what it reveals beyond what re-planning would reveal anyway; in a closed-form model with a natural source of information, the loss of re-planning is governed by the same quantity. No comparable bound is available for the total loss of re-planning, and the diagnostic that we use in the experiments rests on the one-step comparison.

We test the theory on a designed family of instances, on synthetic pits, and on two deposits from the MineLib library \citep{espinoza2013minelib}, with pathwise certificates that bracket the optimal value; all the certificates quoted here hold at the $95\%$ confidence level. Three regimes emerge. When pushbacks are comfortably profitable there is little to learn: on both deposits at base prices the rolling horizon is certified within $1.5\%$ and $0.06\%$ of optimal. When prices make the outer pushbacks marginal, learning matters but it is passive: re-planning captures between $41\%$ and $61\%$ of the gap between the static plan and the clairvoyant, which the certificates show to be at least $48\%$ to $64\%$ of what any policy could capture, and deliberate probing adds at most about $2\%$. Probing pays when the quality of a marginal pushback depends on an effect of its own. In the designed family the probing policy then improves on re-planning by $12\%$ to $31\%$ as the spread of that effect grows at a fixed prior value, and in three cells at the base spread the certificates place re-planning between $7\%$ and $39\%$ below the optimal value. On the two deposits, an effect of this kind turns probing from worthless into a gain of $4\%$ to $18\%$ over re-planning; on KD with the larger effect, the probing policy is certified within $4.5\%$ of the optimal value and re-planning between $5.5\%$ and $18.5\%$ below it. On these deposits a simpler rule that opens every pushback as early as it can does as well as the probing policy, but in the designed instances in which the static plan already opens an outer pushback the same rule recovers at most $11\%$ of the probing policy's gain.

What separates the regimes is not how uncertain a pushback is but how much of that uncertainty only the pushback itself can resolve. Once the earlier phases are known, the first bench-phase of a pushback adds at most $7\%$ to the explained variance of its grade level in the two real geometries with a spatially continuous field, and at most $8\%$ when the range of the field is shortened or made anisotropic, against $44\%$ to $95\%$ in the designed family and in the deposits with a pushback-specific effect. An effect of the same size attached to the rock types of Newman1, which occur in the core as well as in the pushbacks, is revealed by the natural sequence: re-planning then gains far more over the static plan, and probing adds nothing, as the index predicted before the policies were run. For a planner, probing adds little to re-planning when the natural sequence delivers the information that later decisions need, but only on KD do the certificates show re-planning to be near optimal in that regime; on Newman1 they still allow a loss of up to $21.3\%$. Probing should be reserved for marginal decisions that hinge on information specific to them, and a diagnostic computed from the geostatistical model tells the two cases apart.

Section~\ref{sec:lit} reviews the literature and Section~\ref{sec:model} presents the general model and the mine. Sections~\ref{sec:duality} and~\ref{sec:structure} develop the duality theory and the structure-preserving penalties, Section~\ref{sec:complexity} deals with complexity and Section~\ref{sec:policies} with policies, Section~\ref{sec:computational} reports the computational study, and Section~\ref{sec:conclusions} concludes. Proofs not given in the text are in the e-companion.

\section{Related Literature}\label{sec:lit}

The questions of this paper touch four lines of work: information relaxation duality, stochastic programming with decision-dependent uncertainty, the control and search literature on paying for information, and mine planning under geological uncertainty. Each supplies part of what we need, and we take them in that order, saying where our problem departs from each.

Information relaxation duality was introduced by \citet{bss2010}, who prove weak and strong duality for stochastic dynamic programs with a fixed filtration and build penalties from approximate value functions; \citet{brownsmith2022} review the theory and its applications. The approach extends the martingale duals of optimal stopping \citep{rogers2002,haughkogan2004,andersen2004}, and it has since been developed for infinite horizons \citep{brownhaugh2017}, for analytical performance bounds \citep{balseiro2019}, and for partially observed problems \citep{haugh2020}. Only a few applications let information depend on actions: an assortment problem with censored demand \citep[Section~7]{brownsmith2022}, Bayesian bandits with independent arms, for which \citet{min2025} also derive policies from the relaxed problems, and job scheduling with precedence constraints and material ordering, where the random consumption of a job is revealed when the job is processed \citep{sha2025}. The last is the nearest to our setting. \citet{sha2025} apply the penalty of \citet{bss2010} with a hand-built linear approximation of the value function and obtain bounds tighter than both perfect information and a Lagrangian bound, but the consumptions of different jobs are independent, so observing one job says nothing about another. We study the complementary case, in which the signals are dependent and learning across items is the point.

That case calls for penalties of a different kind. Ours condition on a $\sigma$-field that does not depend on the policy, they need no approximation of the value function to be valid, and we give conditions under which they are exact. They are chosen so that the relaxed problem remains a mixed-integer scheduling problem, much as the gradient penalties of \citet{brownsmith2014} are chosen so that each relaxed problem remains a deterministic convex program. The work closest in spirit is that of \citet{brownsmith2013}, who bound the sequential exploration of dependent prospects, one well at a time and without precedence, by relaxations in which the decision maker in charge of a cluster of prospects knows the outcomes of all other clusters. They do not use penalties and leave them for future work. Our penalties reveal less than their relaxation does, because a successor cannot be observed before its predecessors.

Stochastic programming reached decision-dependent information by another route. Programs in which decisions determine when uncertainty is resolved go back to \citet{jonsbraten1998} and \citet{goelgrossmann2006}, who introduced conditional nonanticipativity constraints on scenario trees. \citet{apap2017} and \citet{hellemo2018} give models and taxonomies, \citet{colvin2008} apply the idea to the planning of clinical trials, \citet{escudero2020} develop matheuristics, and \citet{boland2008,boland2016} treat open-pit scheduling and minimal sets of such constraints. Lagrangian bounds dualize the unconditional constraints and relax the conditional ones \citep{goelgrossmann2006,gupta2014}. Closer to probing, \citet{ma2024} let a first-stage decision probe random variables that are correlated with the uncertain data and obtain statistical bounds below perfect information for continuous distributions in a two-stage setting, and \citet{vayanos2025} study decision-dependent information discovery in robust optimization. Our penalties can be read as multipliers of consequences of the conditional nonanticipativity constraints, dualized at the level of the true distribution rather than on a scenario tree, and over many stages.

Control theory has long known what re-planning misses. A controller that re-optimizes an open-loop plan each period with the information at hand never does worse than the best open-loop plan, also when observations depend on the controls \citep[Section~6.2]{bertsekas2005}, whereas certainty-equivalent controllers in general have no such property. Because our rewards are linear in the item values, the rolling horizon of the mine planning literature is the open-loop feedback controller of our problem. Its blind spot is the dual effect of control \citep{barshalom1974}: a decision also buys information, and a controller that plans as if no further information will arrive puts no value on it. In a concurrent preprint, \citet{maynardzhang2026} quantify the resulting loss as a function of the horizon in a scalar linear--quadratic model with action-dependent observations. Valuing a measurement by the expected improvement of the decision it informs is the idea behind knowledge-gradient policies \citep{frazier2009}, which \citet{ryzhov2012} apply to linear programs with uncertain objective coefficients. In our problem the measurement is not a separate decision but a by-product of production, restricted by precedence, and the question is when it should change the schedule. Our probing policy borrows the device that makes rollout algorithms sequentially improving \citep{bertsekas1997}.

A separate literature asks what to pay for information when what can be sampled is constrained. In the Pandora's box problem of \citet{weitzman1979}, opening a box that holds an independent reward has a cost, the decision maker keeps the best reward found, and an index rule is optimal. \citet{boodaghians2023} add precedence constraints on the order of opening: a threshold rule remains optimal when the constraints form a tree, and finding an approximately optimal strategy is NP-hard for general acyclic constraints. \citet{singla2018} extends priced information to combinatorial problems such as matching and spanning trees, and \citet{gupta2016} bound adaptivity gaps for stochastic probing under prefix-closed constraints on the order of probes, which include precedence. These models assume independent values, and the value collected depends on a final selection. Adaptive submodularity \citep{golovin2011} does not need independence, but the property depends on the prior and has to be established problem by problem. The difficulty of choosing which information to buy is that of optimal decision trees \citep{hyafil1976} and of sequential search with correlated values \citep{chawla2020}, and adaptivity gaps are known for stochastic packing with independent items \citep{dean2008}.

The problem closest to ours that we know of comes from online stochastic combinatorial optimization. Anticipatory algorithms choose the decision whose relaxed problems, solved with sampled scenarios revealed, have the best average, and \citet{mercier2007} bound their expected loss by the anticipatory gap, the loss from exchanging expectation and maximization, summed over the stages. \citet{mercier2011} apply these ideas to the scheduling of research projects in a pharmaceutical company: the outcome of a task is observed only by executing it, tasks are subject to precedence and to laboratory capacity, and revenue depends on completion times. They solve sampled problems by heuristic search guided by the expected value of the clairvoyant, and the optimal value of a sampled problem gives a statistical upper bound. Our problem differs from the selection and probing models in three respects: the signals of different items are dependent, value comes from production over the whole horizon rather than from a final selection, and an item is observed only by starting to produce it, under capacity and precedence. The problem of \citet{mercier2011} shares the last two features, but its dependence runs along the tasks of one project, whose outcomes form a Markov chain, and different projects are independent. The expected value of the clairvoyant that guides their search is our dual bound with zero penalty, and the clairvoyant gap, the difference between the perfect-information value and the optimal adaptive value, plays for the whole problem the role that the anticipatory gap plays for one stage. Our penalties reduce it.

In mine planning, the deterministic problem is well understood. Open-pit production scheduling is a precedence-constrained knapsack over time; its linear relaxations are solved at scale by decomposition \citep{bienstock2010,chicoisne2012,munoz2018bz}, \citet{rivera2020} solve phase design and bench-phase scheduling to near optimality, benchmark instances are collected in MineLib \citep{espinoza2013minelib}, and large-neighborhood search built on these ideas is used in industrial planning \citep{blom2026}. Uncertainty is another matter. Most models of geological uncertainty decide the extraction sequence before uncertainty is resolved and limit recourse to destinations, stockpiles, or penalties \citep{goodfellow2016,lamghari2014}; see also \citet{rimele2020}. The value of additional drilling has been measured by comparing a plan optimized for each conditional simulation with a single plan for all of them, a perfect-information difference that bounds what drilling can add \citep{froyland2018}. \citet{dimitrakopoulos2013} update the geological simulations with the grade-control data that future drilling will produce and schedule against the updated simulations; the information is anticipated, but the schedule is a single plan, and where information is collected is not a decision. \citet{brennan1985} value the options to close, reopen, and abandon a mine as the output price moves; in our model the uncertainty is geological, and the option is to learn about a pushback before committing to strip it.

Schedules that adapt to what is mined have received less attention. \citet{boland2008} recognized that geological information is decision dependent and wrote nonanticipativity with variables of the scheduling model. \citet{lagos2020} and \citet{armstrong2021} propose rolling-horizon policies that update a geostatistical model as blocks are mined and evaluate them against perfect information; \citet{delara2017} cast scheduling as a control problem with index strategies; \citet{kumar2020} apply reinforcement learning to short-term decisions; and a recent preprint applies one-step lookahead in belief space to block scheduling, with simulated annealing as the value oracle and without bounds \citep{khalifi2026}. The adaptive rolling horizon is therefore the established benchmark, and lookahead for mines is not new. To our knowledge, though, no bound on the optimal adaptive value of a mine that is tighter than perfect information has been available, and neither has an analysis of when re-planning is enough.

\section{Model}\label{sec:model}

We first describe the general problem and then the open-pit mine, which is its leading instance and the source of most of our terminology.

\subsection{Scheduling with Start-Triggered Revelation}\label{sec:general}

\paragraph{Items, precedence and signals.}
Let $\C$ be a finite set of \emph{items} with a partial order that represents precedence. We write $\Pred(c)\subseteq\C$ for the immediate predecessors of $c$ and $\R(c)$ for the set formed by $c$ and all of its successors. A set $S\subseteq\C$ is \emph{closed} if $\Pred(c)\subseteq S$ for every $c\in S$, and a set $A$ is a \emph{filter} if $\C\setminus A$ is closed. Every $\R(c)$ is a filter, which we call the \emph{principal filter} of $c$. Item $c$ carries a random \emph{signal} $G_c$ with values in a Polish space. The vector $Y=(G_c)_{c\in\C}$ is defined on a probability space $(\Omega,\F,\mathbb{P})$, and its joint law is arbitrary. For $B\subseteq\C$ we write $G_B=(G_c)_{c\in B}$, and $y_B$ for the corresponding coordinates of a realization $y$; we also write $G_{-A}$ for $G_{\C\setminus A}$.

\paragraph{States, schedules and rewards.}
Time is divided into periods $\T=\{1,\dots,T\}$. The system moves through states $x_0,x_1,\dots,x_T$ in a compact metric space. The initial state $x_0$ is given, and $x_t$ is chosen in a nonempty compact set $\cD_t(x_{t-1})$, where the graph of $\cD_t$ is closed. A \emph{schedule} is a sequence $d=(x_1,\dots,x_T)$ of such choices; $\X$ is the set of schedules and $d_{1:t}=(x_1,\dots,x_t)$. A map $S$ assigns to each state the set $S(x)\subseteq\C$ of items that have been started. It is locally constant, $S(x_0)=\emptyset$, and $S(x_{t-1})\subseteq S(x_t)$ whenever $x_t\in\cD_t(x_{t-1})$. For a schedule $d$ we write $S_t(d)=S(x_t)$ for the items started by the end of period $t$, $N_t(d)=S_t(d)\setminus S_{t-1}(d)$ for those started in period $t$, $z_{ct}(d)=\ind\{c\in S_t(d)\}$ for the start indicators, and $\Delta z_{ct}=z_{ct}-z_{c,t-1}$. The reward of period $t$ is a jointly measurable function $r_t(x_{t-1},x_t,y)$ that is upper semicontinuous in the states, with $\sum_t\sup_{x}|r_t(\cdot,\cdot,y)|\le\bar R(y)$ and $\E\bar R(Y)<\infty$. The reward of a schedule is $r(d,y)=\sum_{t\in\T}r_t(x_{t-1},x_t,y)$.

\paragraph{Information and policies.}
The signal of an item becomes known at the end of the period in which the item starts, and nothing else is ever observed. A policy $\pi$ chooses $x_t=\pi_t(h_{t-1})$ as a Borel function of the history $h_{t-1}=(x_1,o_1,\dots,x_{t-1},o_{t-1})$, where $o_s=G_{N_s(d)}$ collects the signals revealed in period $s$. It is \emph{admissible} if $x_t\in\cD_t(x_{t-1})$ for all $t$ and every realization of $Y$. We denote by $\Pi$ the set of admissible policies, by $d^\pi(y)$ the schedule that $\pi$ generates on $y$, and by $\F^\pi_t=\sigma(h_t)$ the information of the policy after period $t$, which depends on the policy. The value of $\pi$ and the optimal value are
\[
J(\pi)=\E\bigl[r\bigl(d^\pi(Y),Y\bigr)\bigr]
\]
and $V^\ast=\sup_{\pi\in\Pi}J(\pi)$.

\paragraph{Four properties.}
The results below use four properties of this model selectively, so we name them.
\begin{itemize}
\item[(G1)] \emph{Closure.} $S(x)$ is closed for every state that can be reached from $x_0$.
\item[(G2)] \emph{Start-triggered revelation.} The decision $x_t$ is a function of $x_0,\dots,x_{t-1}$ and of the signals $G_{S(x_{t-1})}$ of the items started so far.
\item[(G3)] \emph{Exogenous feasibility.} The sets $\cD_t(x_{t-1})$ do not depend on $Y$.
\item[(G4)] \emph{Local rewards.} $r_t(x_{t-1},x_t,\cdot)$ depends on $y$ only through $y_{S(x_t)}$.
\end{itemize}
Properties (G2) and (G3) are part of the definitions above. Properties (G1) and (G4) are assumptions: items start in an order that respects precedence, and only started items generate rewards. Weak and strong duality need (G2) and (G3) only. Property (G1) is what makes the penalties simple, because it lets a single start indicator describe what a policy cannot have seen, and (G4) enters the exactness results of Section~\ref{sec:structure}; Section~\ref{sec:ec-scope} lists which result uses which property.

\subsection{Linear Rewards and the Open-Pit Mine}\label{sec:mine}

In the \emph{linear case}, each item has a value $V_c=v_c(G_c)$, an integrable function of its signal, the state records for each item a completed fraction $w_{c}\in[0,1]$ that is zero for items not yet started and nondecreasing over time, and the reward of period $t$ is
\[
r_t(x_{t-1},x_t,y)=\delta_t\sum_{c\in\C}V_c(y)\,(w_{ct}-w_{c,t-1}),
\]
where $\delta_t\in(0,1]$ is the discount factor of period $t$. Property (G4) then holds, and $\bar R=\sum_c|V_c|$.

\begin{figure}[t]
\FIGURE
{\includegraphics[width=\textwidth]{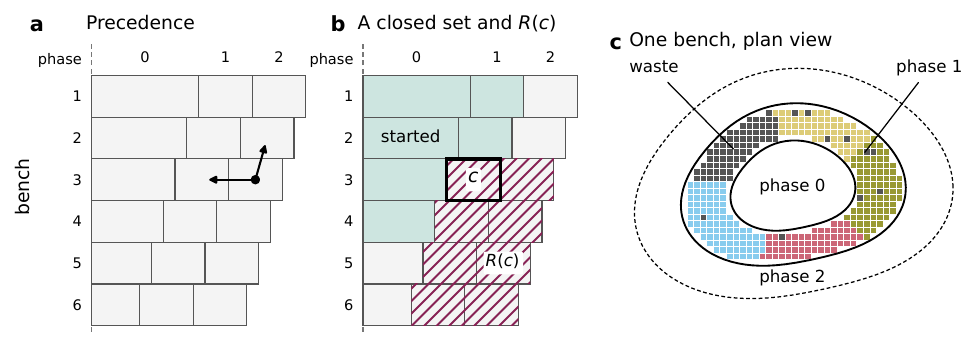}}
{Bench-phases, precedence, and what a schedule can have revealed.\label{fig:pit}}
{(a) A vertical half-section of a pit with three nested phases and six benches; the dashed line is the axis of the pit. Each cell is a bench-phase; in a regular geometry its immediate predecessors, marked by the arrows for one bench-phase, are the bench above it in the same phase and the same bench in the previous phase. (b) The bench-phases started by a schedule (shaded) form a closed set. The successor set $\R(c)$ of an unstarted bench-phase $c$ (hatched) is disjoint from it, so every decision taken while $c$ is unstarted is a function of the grades outside $\R(c)$. (c) In the instances built from block models, nested pits define the phases, and the blocks of a bench-phase, here the one of phase~1 on a bench seen from above, are grouped into a few spatial composites (colors) and one composite of waste (gray). The geometry is schematic.}
\end{figure}

The mine is the linear case with the following feasible sets. An open pit is developed in phases, or pushbacks, which are nested volumes mined from the top down, and a \emph{bench-phase} is the part of a bench that belongs to a phase. The items are the bench-phases, shown in Figure~\ref{fig:pit}. Bench-phase $c$ has tonnage $q_c>0$ and consists of a set $\B_c$ of blocks, and the sets $\B_c$ partition the block set $\B$. Its signal is the vector $G_c=(Y_b)_{b\in\B_c}$ of the (transformed) grades of its blocks, which become known through blast-hole sampling when extraction starts, and its value is $V_c=\sum_{b\in\B_c}v_b(Y_b)$, where the known function $v_b$ includes the ex post choice of destination by grade control. Bench-phases are mined uniformly, so extracting a fraction of a bench-phase yields that fraction of its value. A state is a pair $x_t=(w_{\cdot t},z_{\cdot t})$ of cumulative extraction fractions $w_{ct}\in[0,1]$ and start indicators $z_{ct}\in\{0,1\}$, with $w_{c0}=z_{c0}=0$, and $\cD_t(x_{t-1})$ is the set of states that satisfy
\begin{align}
& w_{c,t-1}\le w_{ct}\quad\text{and}\quad z_{c,t-1}\le z_{ct}, && c\in\C, \label{eq:mono}\\
& \eta\, z_{ct}\le w_{ct}\le z_{ct}, && c\in\C, \label{eq:start}\\
& z_{ct}\le w_{jt}, && j\in\Pred(c),\ c\in\C, \label{eq:pi}\\
& \textstyle\sum_{c\in\C} q_c\,(w_{ct}-w_{c,t-1})\le K_t. && \label{eq:cap}
\end{align}
Constraint \eqref{eq:pi} is the partial-integrality condition of \citet{rivera2020}: a bench-phase may start in period $t$ only if its predecessors are complete by the end of that period. Constraint \eqref{eq:start} requires a minimum fraction $\eta\in(0,1]$ to be mined in the period in which a bench-phase starts, so that a start always produces material, and hence information. Constraint \eqref{eq:cap} limits the tonnage mined in period $t$ to the capacity $K_t$.

\begin{lemma}\label{lem:closed}
In the mine, the set $S_t(d)=\{c:z_{ct}=1\}$ is closed for every schedule and every $t$, so \textup{(G1)} holds. Consequently, $S_t(d)\cap\R(c)=\emptyset$ if and only if $z_{ct}=0$.
\end{lemma}

\begin{proof}{Proof.}
If $c\in S_t$ and $j\in\Pred(c)$, then \eqref{eq:pi} and \eqref{eq:start} give $1=z_{ct}\le w_{jt}\le z_{jt}$, so $j\in S_t$. For the second claim, $c\in\R(c)$ gives one direction. Conversely, if some $c'\in\R(c)$ belongs to $S_t$, then either $c'=c$ or $c$ precedes $c'$, and applying closedness along a chain of immediate predecessors from $c'$ to $c$ gives $c\in S_t$. \Halmos
\end{proof}

In the computational study $Y$ is a Gaussian random field of log-grades. The theory of Sections~\ref{sec:duality} to~\ref{sec:complexity} does not require Gaussianity, and it is stated for the general model; where a result is specific to the linear case or to the mine, we say so.

\subsection{Benchmarks and Scope}\label{sec:benchmarks}

Two benchmarks bracket the optimal value. The \emph{static value} $\Vstat=\max_{d\in\X}\E[r(d,Y)]$ is the best value of a schedule that is fixed in advance; in the linear case it is the optimal value of the deterministic problem with coefficients $\E V_c$. The \emph{perfect-information value} $\VPI=\E[\max_{d\in\X}r(d,Y)]$ is what a clairvoyant earns. Clearly $\Vstat\le V^\ast\le\VPI$. The literature on adaptive mine planning reports performance relative to $\VPI$; the difference $V^\ast-\Vstat$ is the value of adaptivity.

Besides bench-phase scheduling, three settings fit the model. Block-level scheduling of an open pit or of an underground mine is the same problem with blocks as items. In the sequential exploration of dependent prospects \citep{brownsmith2013} the items form an antichain, so $\R(c)=\{c\}$. In the planning of clinical trials \citep{colvin2008} each drug is a chain of trials whose outcomes are revealed when the trials are run, and drugs compete for resources; that a failed trial makes the later trials of the drug worthless is a property of the rewards, which leaves the feasible sets exogenous. Property (G3) excludes problems in which what is revealed limits what can be done next, such as packing with random sizes \citep{dean2008} or the development of fields with uncertain reserves \citep{goelgrossmann2006}; we have not examined how much of the theory survives there.

Information that is bought apart from production fits the model as well: a drilling campaign over part of a deposit is an item of its own, with a cost, a signal that is informative about the grades it samples, and whatever gives access to it as predecessors; the tests in the proof of Proposition~\ref{prop:hard} are items of this kind. In the instances of Section~\ref{sec:computational} the only way to learn about a bench-phase is to start it, with the minimum fraction $\eta$ standing in for the cost of a probe. A start reveals the whole signal of a bench-phase, however small the fraction mined; the signal arrives at the end of the period, so nothing learned within a period is used in it; and, by (G3), neither the duration of an operation nor the capacity depends on what is revealed.

\section{Information Relaxation with Start-Triggered Revelation}\label{sec:duality}

A \emph{penalty} is a jointly measurable function $\Phi(d,y)$ of a schedule and a signal vector. It is \emph{dual feasible} if $\E[\Phi(d^\pi(Y),Y)]\le0$ for every admissible policy $\pi$.

\begin{proposition}[Weak duality]\label{prop:weak}
If $\Phi$ is dual feasible, then $V^\ast\le U(\Phi):=\E\bigl[\sup_{d\in\X}\{r(d,Y)-\Phi(d,Y)\}\bigr]$.
\end{proposition}

\begin{proof}{Proof.}
For $\pi\in\Pi$, $J(\pi)=\E[r(d^\pi)-\Phi(d^\pi)]+\E[\Phi(d^\pi)]\le\E[\sup_{d\in\X}\{r(d)-\Phi(d)\}]$. \Halmos
\end{proof}

The zero penalty gives $U(0)=\VPI$. The difficulty lies in constructing dual-feasible penalties that do better and can be computed. In the framework of \citet{bss2010} a penalty is a sum of terms, each of which is the difference between a function of the current decision and its conditional expectation given what is known when the decision is made. Here what is known depends on what has been started, the penalty must be evaluated on schedules that no admissible policy generates, and a useful choice of the function requires an approximation of the value function. The next lemma leads to penalties in which the conditioning does not depend on the schedule.

\subsection{The Blind Lemma and Filter Penalties}\label{sec:filter}

\begin{lemma}[Blind lemma]\label{lem:blind}
Let $\pi$ be an admissible policy, $A\subseteq\C$ and $t\in\T$, and let $E=\{y: S_{t-1}(d^\pi(y))\cap A=\emptyset\}$. There is a Borel map $\tilde d_{1:t}$ of $y_{-A}$ such that $d^\pi_{1:t}(y)=\tilde d_{1:t}(y_{-A})$ for every $y\in E$, and the event $E$ is determined by $y_{-A}$.
\end{lemma}

\begin{proof}{Proof.}
Fix a reference value $g^0_A$ and let $\tilde d(y_{-A})$ be the schedule that $\pi$ generates on the signal vector $\tilde y=(y_{-A},g^0_A)$; it is feasible by (G3). We claim that $d^\pi_s(y)=\tilde d_s(y_{-A})$ for $s\le t$ whenever $y\in E$. Both equal $\pi_1(\emptyset)$ for $s=1$. If the claim holds for all $u<s$, the started sets $S_u$ coincide under $y$ and $\tilde y$ for $u<s$, and for $y\in E$ they are contained in $S_{t-1}(d^\pi(y))$ and hence disjoint from $A$. By (G2), the observations $o_u$, $u<s$, therefore involve only coordinates outside $A$, on which $y$ and $\tilde y$ agree, so the two histories coincide and so do the decisions at $s$. The same induction started from $\tilde y$ shows that $y\in E$ if and only if $S_{t-1}(\tilde d(y_{-A}))\cap A=\emptyset$, which depends on $y_{-A}$ only. \Halmos
\end{proof}

As long as a policy has started nothing in $A$, then, it acts as if it were blind to the signals in $A$: its decisions are functions of the other signals. The lemma does not use the precedence structure. Precedence enters through (G1): because $S_{t-1}(d)$ is closed, it avoids $A$ if and only if it avoids the filter generated by $A$, and for a filter $A$ this event is described by the start indicators of the minimal elements of $A$,
\begin{equation}\label{eq:indicator}
\ind\{S_{t-1}(d)\cap A=\emptyset\}=\prod_{a\in\min A}(1-z_{a,t-1}).
\end{equation}
Filters are therefore the natural index set, and the principal filters $\R(c)$ are the ones whose indicator is the single variable $1-z_{c,t-1}$, as panel (b) of Figure~\ref{fig:pit} illustrates.

To state the penalties we need conditional expectations in which the schedule is held fixed. For $B\subseteq\C$ and a jointly measurable function $f(d,y)$ with an integrable envelope, $(\cE_Bf)(d,y)$ denotes the conditional expectation of $f(d,Y)$ given $G_B=y_B$, computed for the fixed schedule $d$; the precise definition, through regular conditional distributions, is in Section~\ref{sec:ec-prelim}. For $t\in\T$, we write $\cN_t(B)$ for the set of jointly measurable functions $\varepsilon(d,y)$ that depend on $d$ only through $d_{1:t}$, have an integrable envelope, and are \emph{centered given} $G_B$, that is, $\cE_B\varepsilon=0$; and $\cN(B)$ for those that do not depend on $d$. If $f$ depends on $d$ through $d_{1:t}$, then $f-\cE_Bf\in\cN_t(B)$. Moreover $\cN_t(B')\subseteq\cN_t(B)$ whenever $B\subseteq B'$, by the tower property: being centered given more information is the stronger requirement.

\begin{theorem}[Filter penalties]\label{thm:filter}
For every $t\in\T$ and every nonempty filter $A\subseteq\C$ let $\varepsilon_{tA}\in\cN_t(\C\setminus A)$. Then
\begin{equation}\label{eq:genpen}
\Phi(d,y)=\sum_{t\in\T}\sum_{A}\ind\{S_{t-1}(d)\cap A=\emptyset\}\,\varepsilon_{tA}(d,y)
\end{equation}
satisfies $\E[\Phi(d^\pi(Y),Y)]=0$ for every admissible policy $\pi$, deterministic or randomized. In particular, $\Phi$ is dual feasible.
\end{theorem}

The proof is in Section~\ref{sec:ec-duality}. By the blind lemma, on the event that nothing in $A$ has been started the decisions of the first $t$ periods are functions of $G_{-A}$, so they can be frozen when conditioning on $G_{-A}$, and the conditional expectation of $\varepsilon_{tA}$ given $G_{-A}$ vanishes. Nothing is assumed about the dependence among signals, and the conditioning $\sigma$-field does not depend on the policy. The theorem uses (G2) and (G3) only and holds with an arbitrary set $A$ in place of a filter; (G1) is what turns the indicator into a product of a few start variables.

We denote by $\Lgen$ the set of penalties of the form \eqref{eq:genpen}. Three subfamilies will be important. The \emph{principal} family $\Lpr$ uses only principal filters and consists of the penalties
\begin{equation}\label{eq:filterpen}
\Phi(d,y)=\sum_{t\in\T}\sum_{c\in\C}(1-z_{c,t-1})\,\varepsilon_{tc}(d,y)
\end{equation}
with $\varepsilon_{tc}\in\cN_t(\C\setminus\R(c))$. In the \emph{own-start} family $\Lown$ the term attached to $c$ is charged only in the period in which $c$ starts, $\Phi=\sum_{t,c}\Delta z_{ct}\,\varepsilon_{tc}(d,y)$. In the \emph{start} family $\Lst$ the charge does not depend on the rest of the schedule either, $\Phi=\sum_{t,c}\Delta z_{ct}\,\psi_{tc}(y)$ with $\psi_{tc}\in\cN(\C\setminus\R(c))$. Since $\Delta z_{ct}=\Delta z_{ct}(1-z_{c,t-1})$, we have $\Lst\subseteq\Lown\subseteq\Lpr\subseteq\Lgen$. A start penalty charges an item, at the moment it starts, a function of the signals that is centered given everything outside its successor set. It is linear in the start indicators, which is what will make the relaxed problem tractable in Section~\ref{sec:structure}.

\subsection{Strong Duality}\label{sec:strong}

Theorem~\ref{thm:filter} also describes what an admissible policy knows. Write $(\cE_{S_{t-1}}f)(d,y)$ for $(\cE_Sf)(d,y)$ evaluated at $S=S_{t-1}(d)$.

\begin{corollary}[No selection bias]\label{cor:nobias}
Let $\pi$ be admissible, $t\in\T$, and let $f$ be jointly measurable with an integrable envelope and depend on $d$ only through $d_{1:t}$. Then $\E[f(d^\pi,Y)\mid\F^\pi_{t-1}]=(\cE_{S_{t-1}}f)(d^\pi,Y)$ almost surely.
\end{corollary}

In words, the fact that a policy chose to start some items and not others carries no information about the unobserved signals beyond the signals it has seen. This gives the dynamic program of the problem a simple form. Set $\cV_{T+1}\equiv0$ and, for $t=T,\dots,1$,
\begin{align}
Q_t(x_{t-1},x_t,y)&=\cE_{S(x_{t-1})}\bigl[r_t+\cV_{t+1}\bigr](x_{t-1},x_t,y),\label{eq:Q}\\
\cV_t(x_{t-1},y)&=\sup_{x_t\in\cD_t(x_{t-1})}Q_t(x_{t-1},x_t,y),\label{eq:bellman}
\end{align}
where $\cV_{t+1}$ is evaluated at $(x_t,\cdot)$. Both functions depend on $y$ only through the observed signals $y_{S(x_{t-1})}$. Lemma~\ref{lem:dpcont} in the e-companion shows that $Q_t$ is upper semicontinuous in the states, that the supremum is attained by a measurable selector, that $\cV_1(x_0,\cdot)=V^\ast$, and that an optimal admissible policy $\pi^\ast$ exists. For a schedule $d\in\X$ with states $x_0,x_1,\dots,x_T$ define
\begin{equation}\label{eq:ideal}
\begin{aligned}
F_t(d,y)&=r_t(x_{t-1},x_t,y)+\cV_{t+1}(x_t,y),\\
\Phi^\ast(d,y)&=\sum_{t\in\T}\bigl(F_t-\cE_{S_{t-1}}F_t\bigr)(d,y).
\end{aligned}
\end{equation}
Each term compares what the schedule earns and is left with after the signals revealed in period $t$ with what could be expected before they were revealed. This is the counterpart of the ideal penalty of \citet{bss2010}; the difference is that the conditioning set $S_{t-1}(d)$ is chosen by the schedule itself.

\begin{theorem}[Strong duality]\label{thm:strongcont}
The penalty $\Phi^\ast$ belongs to $\Lgen$. For every $y$ in a set of probability one and every $d\in\X$, $r(d,y)-\Phi^\ast(d,y)\le V^\ast$, with equality for $d=d^{\pi^\ast}(y)$. Consequently
\[
V^\ast=U(\Phi^\ast)=\min_{\Phi\in\Lgen}U(\Phi).
\]
\end{theorem}

The theorem holds for continuous decisions. This matters in the mine, where the value functions are not continuous in the extraction fractions: a bench-phase can start in the next period only if the capacity left after completing its predecessors reaches $\eta q_c$, and the value of a state jumps where this threshold is crossed. The value functions are upper semicontinuous, however, and that is enough. Strong duality also gives the basic tool for judging a tractable family: for every dual-feasible penalty $\Phi$,
\begin{equation}\label{eq:approx}
0\le U(\Phi)-V^\ast\le\E\Bigl[\sup_{d\in\X}\bigl\{\Phi^\ast(d,Y)-\Phi(d,Y)\bigr\}\Bigr],
\end{equation}
because $r-\Phi=(r-\Phi^\ast)+(\Phi^\ast-\Phi)\le V^\ast+\sup_d\{\Phi^\ast-\Phi\}$ almost surely. Theorem~\ref{thm:strongcont} settles the question of existence but not the question of use, since $\Phi^\ast$ involves the optimal value function and the indicator $\ind\{S_{t-1}(d)=S\}$ is a product over all items. Its role is to show what good penalties look like and how far a tractable family can be from optimal.

\subsection{Penalties as Multipliers of Measurability Constraints}\label{sec:multipliers}

The families of penalties can be read as Lagrangian duals, and this reading shows what each family can and cannot detect. An \emph{anticipative rule} is a Markov kernel $\mu$ that assigns to each signal vector $y$ a probability distribution $\mu_y$ on $\X$; it may use all the signals, and it may randomize. Its value is $v(\mu)=\E\int r(d,Y)\,\mu_Y(dd)$. Admissible policies are anticipative rules, and so is the clairvoyant. For a measurable set $H$ of schedules, $\mu_Y(H)$ is the probability, given the signals, that the rule produces a schedule in $H$. For a prefix $\hat d_{1:t}$ let $H(\hat d_{1:t})=\{d\in\X:d_{1:t}=\hat d_{1:t}\}$, and let $H_{tc}=\{d\in\X:c\in N_t(d)\}$ be the set of schedules in which $c$ starts in period $t$. We define four classes of anticipative rules; in these definitions, a random variable \emph{is a function of} $G_B$ if it is almost surely equal to a measurable function of $G_B$.
\begin{itemize}
\item[$\cM^{\mathrm{st}}$:] $\mu_Y(H_{tc})$ is a function of $G_{\C\setminus\R(c)}$ for all $t$ and $c$.
\item[$\cM^{\mathrm{own}}$:] $\mu_Y(H(\hat d_{1:t}))$ is a function of $G_{\C\setminus\R(c)}$ for all $t$, all $c$, and all prefixes in which $c$ starts in period $t$.
\item[$\cM^{\mathrm{pr}}$:] the same for all prefixes in which $c$ has not been started before period $t$.
\item[$\cM^{\mathrm{gen}}$:] $\mu_Y(H(\hat d_{1:t}))$ is a function of $G_{S_{t-1}(\hat d)}$ for all $t$ and all prefixes.
\end{itemize}
When $\X$ is finite, $\cM^{\mathrm{gen}}$ is the set of randomized nonanticipative policies, as we show in Section~\ref{sec:ec-multipliers}, and the other classes, which keep only part of nonanticipativity, are nested, $\cM^{\mathrm{gen}}\subseteq\cM^{\mathrm{pr}}\subseteq\cM^{\mathrm{own}}\subseteq\cM^{\mathrm{st}}$, in the order opposite to that of the families.

\begin{assumption}[Finite schedules]\label{ass:grid}
The set of states is finite. In the mine, this is the case when the fractions $w_{ct}$ take values in a finite grid $\Gamma\subset[0,1]$ that contains $0$, $\eta$, and $1$.
\end{assumption}

\begin{proposition}[Families as Lagrangian duals]\label{prop:multipliers}
Suppose that Assumption~\ref{ass:grid} holds, and let $(\cL,\cM)$ be one of the pairs $(\Lgen,\cM^{\mathrm{gen}})$, $(\Lpr,\cM^{\mathrm{pr}})$, $(\Lown,\cM^{\mathrm{own}})$, or $(\Lst,\cM^{\mathrm{st}})$. Then, whatever the law of the signals,
\[
\inf_{\Phi\in\cL}U(\Phi)=\max_{\mu\in\cM}v(\mu),
\]
and the maximum is attained. The infimum is attained if $Y$ has finite support and, for $\Lgen$, in every case.
\end{proposition}

For $\Lgen$ the proposition restates strong duality and adds that randomization does not help. For the other families it identifies what remains of nonanticipativity. A start penalty is a multiplier of the requirement that the start period of each item be measurable with respect to the signals outside its successor set, a requirement that every admissible policy meets by Lemma~\ref{lem:blind} and that involves no conditional constraint. Dualizing nonanticipativity goes back to \citet{rockafellar1976}, who associate with the nonanticipativity constraints of a multistage stochastic program a system of Lagrange multipliers with a martingale property; \citet{brownsmith2014} relate information relaxations to this line of work. In the scenario formulations of \citet{goelgrossmann2006} and \citet{boland2008}, nonanticipativity between two scenarios is conditional on what has been observed, and Lagrangian bounds dualize the unconditional constraints and drop the conditional ones. Proposition~\ref{prop:multipliers} exhibits consequences of the conditional constraints that can be dualized after all, with multipliers that are functions of the signals and are valid for the true distribution, not for a sampled tree. Its proof is a minimax argument over the anticipative rules, which form a compact set in a weak topology, and it needs no discretization of the signals. This matters when signals are continuous: any two sampled scenarios then differ in every item, so in a sampled tree the first observation identifies the scenario and almost no nonanticipativity is left to dualize.

The proposition also shows what a family cannot see. A rule in $\cM^{\mathrm{st}}$ is constrained only in \emph{when} each item starts. How much is produced after a start may depend on all the signals, and a start may depend on lateral signals that no policy could have observed. The first freedom is removed by $\cM^{\mathrm{own}}$, which constrains the whole history up to a start. The second is the subject of Section~\ref{sec:gap}. An anticipative rule that satisfies the constraints of a family is a certificate of how much that family can achieve at best, and we use such certificates in the examples below.

\section{Structure-Preserving Penalties and Their Exactness}\label{sec:structure}

A penalty is useful only if the relaxed problem $\sup_{d\in\X}\{r(d,y)-\Phi(d,y)\}$ can be solved for many sample paths. This section identifies the penalties for which the relaxed problem keeps the structure of the deterministic problem, and it measures what is lost by restricting attention to them.

\subsection{Start Penalties}\label{sec:start}

Let $\psi_{ck}\in\cN(\C\setminus\R(c))$, $k=1,\dots,p$, be functions of the signals that are centered given the signals outside the successor set of $c$; we call them \emph{features}. For weights $\theta=(\theta_{tck})$, the \emph{start penalty} with these features is
\begin{equation}\label{eq:featpen}
\Phi_\theta(d,y)=\sum_{t\in\T}\sum_{c\in\C}\Delta z_{ct}\sum_{k=1}^{p}\theta_{tck}\,\psi_{ck}(y).
\end{equation}
In the linear case the basic features are the innovations $\varepsilon_{cc'}=V_{c'}-\E[V_{c'}\mid G_{\C\setminus\R(c)}]$ of the values of $c$ and of its successors $c'\in\R(c)$, relative to everything outside the successor set of $c$, which give
\begin{equation}\label{eq:startpen}
\Phi_\theta(d,y)=\sum_{t\in\T}\sum_{c\in\C}\Delta z_{ct}\sum_{c'\in\R(c)}\theta_{tcc'}\,\varepsilon_{cc'}.
\end{equation}

\begin{corollary}\label{cor:start}
For every $\theta$, the penalty \eqref{eq:featpen} belongs to $\Lst$ and has zero mean under every admissible policy. With $\kappa_{tc}(y)=\sum_k\theta_{tck}\psi_{ck}(y)$, the relaxed problem on a sample path is
\[
\sup_{d\in\X}\ \sum_{t\in\T}\Bigl[r_t(x_{t-1},x_t,y)-\sum_{c\in\C}\kappa_{tc}(y)\,\Delta z_{ct}\Bigr],
\]
the deterministic problem with a charge $\kappa_{tc}$ for starting item $c$ in period $t$. The bound $U(\theta):=U(\Phi_\theta)$ is a convex function of $\theta$, and $U(0)=\VPI$.
\end{corollary}

\begin{proof}{Proof.}
The function $\sum_k\theta_{tck}\psi_{ck}$ belongs to $\cN(\C\setminus\R(c))$, so $\Phi_\theta\in\Lst$ and Theorem~\ref{thm:filter} gives zero mean. For each $y$ the relaxed value is a supremum of functions that are affine in $\theta$, hence convex, and expectations preserve convexity. \Halmos
\end{proof}

In the mine the relaxed problem is $\max_{(w,z)\in\X}\sum_{t,c}[\delta_tV_c\,\Delta w_{ct}-\kappa_{tc}\,\Delta z_{ct}]$, a deterministic bench-phase scheduling problem with start-dependent costs over the same feasible set. This has a practical consequence that drives the computational part of the paper. The relaxed problems can be strengthened with every valid inequality known for deterministic scheduling, including the early-start and clique cuts of \citet{rivera2020}; the bound $\inf_\theta U(\theta)$ can be computed by sample average approximation with a cutting-plane method in $\theta$; and because the penalty has zero mean under every admissible policy, it serves as a control variate when the bound and a policy are evaluated on common paths; Section~\ref{sec:ec-control} gives the estimator. Proposition~\ref{prop:multipliers} extends to this finite-dimensional family: its dual class requires only that the start indicators of a rule be uncorrelated with the features, $\E[\mu_Y(H_{tc})\,\psi_{ck}(Y)]=0$ for all $t$, $c$, and $k$.

\subsection{When Are Principal Filters Enough?}\label{sec:exact}

We now relate the ideal penalty to the principal family. Fix a linear extension $\preceq^\ast$ of the precedence order. For a schedule $d$, a period $t$, and an item $c\in N_t(d)$, let $S^{c}_t(d)=S_{t-1}(d)\cup\{c'\in N_t(d):c'\preceq^\ast c\}$ and $S^{c-}_t(d)=S^{c}_t(d)\setminus\{c\}$. With $g_{tc}=\cE_{S^{c}_t}F_t$, define for $c\in N_t(d)$
\begin{equation}\label{eq:ownlat}
\begin{aligned}
\varepsilon^{\mathrm{own}}_{tc}&=g_{tc}-\cE_{\C\setminus\R(c)}\,g_{tc},\\
\Lambda_{tc}&=\cE_{\C\setminus\R(c)}\,g_{tc}-\cE_{S^{c-}_t}\,g_{tc},
\end{aligned}
\end{equation}
and set both to zero when $c\notin N_t(d)$. The function $g_{tc}$ is the expected reward-to-go once the signals of $c$ and of the items that precede it in period $t$ are known. The \emph{own innovation} $\varepsilon^{\mathrm{own}}_{tc}$ measures what $G_c$ adds to all the signals outside $\R(c)$, and the \emph{lateral term} $\Lambda_{tc}$ measures what the signals outside $\R(c)$ that have not been observed would add to the ones that have.

\begin{lemma}[Own--lateral decomposition]\label{lem:decomp}
Assume \textup{(G1)} and \textup{(G4)}. Outside a null set that does not depend on the schedule, every $d\in\X$ satisfies
\[
\Phi^\ast=\sum_{t\in\T}\sum_{c\in N_t(d)}\bigl(\varepsilon^{\mathrm{own}}_{tc}+\Lambda_{tc}\bigr),
\]
and $\Phi^{\mathrm{own}}=\sum_{t,c}\Delta z_{ct}\,\varepsilon^{\mathrm{own}}_{tc}$ belongs to $\Lown$.
\end{lemma}

The lateral terms vanish under a conditional independence property, and they can be redistributed among other principal filters under a positivity property.

\begin{definition}\label{def:LM}
The signals have the \emph{lateral Markov property} if, for every closed set $S$ and every $c\notin S$ with $\Pred(c)\subseteq S$, the vectors $G_c$ and $G_{\C\setminus(S\cup\R(c))}$ are conditionally independent given $G_S$. They are \emph{blockwise positive} if the law of $(G_c)_{c\in\C}$ is equivalent to a product measure $\bigotimes_{c\in\C}\nu_c$.
\end{definition}

A nondegenerate Gaussian field is blockwise positive, and so is every field obtained from one by transforming signals item by item. The lateral Markov property is a restriction on the precedence order as much as on the distribution. By Proposition~\ref{prop:LMcases}, it holds when the order is a chain, for any distribution; when $\C$ is a union of mutually unrelated sets with independent signals, each of which has the property; and when every item has at most one immediate predecessor and the signals are globally Markov with respect to the resulting forest.

\begin{theorem}[Exactness of principal filters]\label{thm:exact}
Assume \textup{(G1)} and \textup{(G4)}.
\begin{itemize}
\item[(a)] If the signals have the lateral Markov property, then $\Phi^\ast=\Phi^{\mathrm{own}}$ almost surely for all schedules, and
$\min_{\Phi\in\Lown}U(\Phi)=\min_{\Phi\in\Lpr}U(\Phi)=V^\ast$.
\item[(b)] If Assumption~\ref{ass:grid} holds, the signals are blockwise positive, and $\E\bar R(Y)^2<\infty$, then $\inf_{\Phi\in\Lpr}U(\Phi)=V^\ast$.
\end{itemize}
\end{theorem}

Part (a) covers chains without any lag between consecutive starts: when $c$ and its predecessor $j$ start in the same period, the decision maker has not seen $G_j$ when committing to $c$, which is harmless because the own innovation of $c$ is centered given the larger vector $G_{\C\setminus\R(c)}$, which contains $G_j$. Part (b) rests on Lemma~\ref{lem:intersection}: under blockwise positivity, a function that is centered given the signals in an intersection of sets can be approximated by sums of functions centered given each set. The positivity condition cannot be dropped. In Example~\ref{ex:degenerate} two bench-phases without precedence relations carry the same signal, every penalty in $\Lpr$ is null, and the principal family returns the perfect-information bound. Under positivity the split of a lateral term among the filters of other unstarted items deteriorates as lateral correlations grow, with coefficients of order $(1-\rho^2)^{-1}$ for two parallel items with correlation $\rho$, as Remark~\ref{rem:conditioning} in the e-companion shows. The value of principal filters lies in economy: under the lateral Markov property one term per started item suffices, and no approximation is involved.

\subsection{Cross-Start Penalties and the Hierarchy}\label{sec:families}

Lemma~\ref{lem:decomp} and Theorem~\ref{thm:exact} suggest one extension of $\Lst$ that keeps the relaxed problem tractable. The \emph{cross-start} family $\Lx$ consists of the penalties
\begin{equation}\label{eq:cross}
\begin{aligned}
\Phi&=\sum_{t,c}\Delta z_{ct}\,\psi_{tc}(y)\\
&\quad+\sum_{t}\sum_{c\ne c'}\Delta z_{ct}\,(1-z_{c',t-1})\,\chi_{tcc'}(y),
\end{aligned}
\end{equation}
with $\psi_{tc}\in\cN(\C\setminus\R(c))$ and $\chi_{tcc'}\in\cN(\C\setminus\R(c))+\cN(\C\setminus\R(c'))$. The product $\Delta z_{ct}(1-z_{c',t-1})$ indicates that $c$ starts in period $t$ while $c'$ is still unstarted. It contains both $(1-z_{c,t-1})$ and $(1-z_{c',t-1})$, so $\Lx\subseteq\Lpr$ and Theorem~\ref{thm:filter} applies. Because the factors are binary, the product is linearized by one variable and four inequalities, so the relaxed problem is the deterministic problem with start costs and one linking variable for each pair $(c,c')$ that is given a cross term; in practice these are pairs of lateral neighbors. As in Corollary~\ref{cor:start}, the bound is convex in the weights of a finite-dimensional subfamily.

The start family is already exact in the simplest sequential setting. In a mine whose precedence order is a chain, with $\eta=1$ and at most one start per period, the planner faces what is essentially an optimal stopping problem, and part (b) of Proposition~\ref{prop:unitchain} shows that the ideal penalty is the start penalty whose charge for starting bench-phase $c$ in period $t$ is the innovation, given the bench-phases above $c$, of the value of $c$ plus the continuation value; it is the increment of the martingale that appears in the duals of \citet{rogers2002} and \citet{haughkogan2004}. The ideal start penalty is thus made of the innovation of the item's own value and of the innovation of a continuation value, which is a convex, option-like function of the updated beliefs about the successors. Two features of the general model take $\Phi^\ast$ out of $\Lst$ even on a chain: several items may start in the same period, and with $\eta<1$ the term depends on the fraction mined at the start. The second has a simple remedy when a bench-phase starts either with the fraction $\eta$ or in full: by part (c) of the same proposition, with one start per period a charge that is affine in that fraction is exact, and the relaxed problem keeps its structure. The linear family \eqref{eq:startpen} is smaller still.

Two examples in the e-companion show what each family misses. In Example~\ref{ex:linear}, a chain of two bench-phases, the start penalties with linear innovations give $1/3$ while $V^\ast=1/4$: the missing ingredient is the innovation of the option to continue, which is not a linear function of the values. This suggests enriching \eqref{eq:startpen} without leaving $\Lst$, with features $\psi_{ck}=\zeta_{ck}-\cE_{\C\setminus\R(c)}\zeta_{ck}$, where $\zeta_{ck}$ is a function of $G_c$ and of the signals outside $\R(c)$ that mimics a continuation value, such as the positive part of the updated mean of a successor of $c$, or the optimal value of the deterministic problem after $G_c$ is revealed; the bound stays convex in $\theta$, as in regression-based duals for optimal stopping \citep{desai2012}, and these are the features of Section~\ref{sec:computational}. In Example~\ref{ex:parallel}, two parallel bench-phases with correlated grades, the best bounds are $1/4$ over $\Lst$, $1/8$ over $\Lown$, and $0=V^\ast$ over $\Lx$; the own-start gap is the value of using the grade of one bench-phase to decide on the other, and cross terms remove it. Explicit penalties and undetectable rules that certify these values are given in Section~\ref{sec:ec-certificates}. The families are thus nested, $\Lst\subseteq\Lown\subseteq\Lpr\subseteq\Lgen$ and $\Lst\subseteq\Lx\subseteq\Lpr$, so that
\begin{equation}\label{eq:chain}
\begin{aligned}
V^\ast=\min_{\Lgen}U&\le\inf_{\Lpr}U\le\inf_{\Lx}U\le\inf_{\Lst}U\\
&\le\inf_\theta U(\theta)\le\VPI
\end{aligned}
\end{equation}
and $\inf_{\Lpr}U\le\inf_{\Lown}U\le\inf_{\Lst}U$, where $U(\theta)$ refers to \eqref{eq:startpen}. Examples~\ref{ex:degenerate}, \ref{ex:linear} and~\ref{ex:parallel} show that each of these inequalities can be strict, except possibly $\inf_{\Lpr}U\le\inf_{\Lx}U$, for which we have no example.

\subsection{The Lateral Gap}\label{sec:gap}

Outside the conditions of Theorem~\ref{thm:exact}(a), own-start penalties leave a gap, and the lateral terms of \eqref{eq:ownlat} measure it.

\begin{theorem}[Lateral gap]\label{thm:gap}
Assume \textup{(G1)} and \textup{(G4)}.
\begin{itemize}
\item[(i)] The own-start family satisfies
\begin{align*}
0&\le\inf_{\Phi\in\Lown}U(\Phi)-V^\ast\le U(\Phi^{\mathrm{own}})-V^\ast\\
&\le\E\Bigl[\sup_{d\in\X}\sum_{t\in\T}\sum_{c\in N_t(d)}\Lambda_{tc}(d,Y)\Bigr].
\end{align*}
\item[(ii)] For every fixed schedule, $\cE_{S^{c-}_t}\Lambda_{tc}=0$ almost surely and, if $\E\bar R(Y)^2<\infty$,
$\E[\Lambda_{tc}^2]=\E[(\cE_{\C\setminus\R(c)}\,g_{tc})^2]-\E[(\cE_{S^{c-}_t}\,g_{tc})^2]$.
\item[(iii)] $\Lambda_{tc}=0$ almost surely whenever $G_c$ and $G_{\C\setminus(S^{c-}_t\cup\R(c))}$ are conditionally independent given $G_{S^{c-}_t}$.
\end{itemize}
\end{theorem}

The right-hand side of (i) is the expected amount collected by a clairvoyant who is paid the lateral term each time an item starts, the value of lateral information for the reward-to-go; by (ii), each term is as large as the part of the variance of the reward-to-go that the unobserved signals outside $\R(c)$ explain beyond the observed ones. The bound is not meant to be computed; its role is to identify where cross terms are needed. For Gaussian signals and Lipschitz values, Proposition~\ref{prop:screening} bounds the conditional second moment of a lateral term by the square of a Lipschitz constant times the norm of the reduction $\Sigma_{c\mid S}-\Sigma_{c\mid\C\setminus\R(c)}$ that the unobserved lateral signals would bring to the conditional covariance of $G_c$. In a pit, when a bench-phase starts, the benches above it and the same bench in the earlier phases have been started, and for a covariance that decays with distance these observed neighbors tend to screen much of the effect of the lateral bench-phases that are still unobserved. This is the screening effect of kriging, which \citet{stein2002} proves for prediction at a point from a regular grid of observations that becomes dense, when the spectral density decays algebraically at high frequencies, as it does for exponential covariances; it can fail for other covariance models, and our observations, averages over bench-phases, are not covered by his results \citep[see also][]{stein2011}. In the synthetic pits of Section~\ref{sec:ec-gap} the lateral term has between one fifth and one third of the standard deviation of the own innovation. The fitted cross-start weights are negligible, but with one weight per period shared by all lateral pairs they are no evidence on this point.

\subsection{Comparison with Clairvoyant Bounds}\label{sec:comparison}

When do start penalties improve on perfect information at all? Proposition~\ref{prop:strict}, which also covers ties, answers for the mine: when the start times of the clairvoyant's schedule $d^{\mathrm{PI}}(Y)$ are almost surely unique, $\inf_\theta U(\theta)<\VPI$ if and only if $\E[\Delta z^{\mathrm{PI}}_{ct}\,\varepsilon_{cc'}]\ne0$ for some $t\in\T$, $c\in\C$, and $c'\in\R(c)$. The penalties help exactly when the clairvoyant's start decisions are correlated with innovations that no admissible policy could have known at that point. Partially clairvoyant relaxations fit in this picture as penalties that condition on more. \citet{brownsmith2013} bound sequential exploration problems by giving the decision maker in charge of a cluster of targets perfect information about the outcomes of all other clusters. The counterpart here centers the term attached to $c$ given all the signals outside its cluster, successors included, and Proposition~\ref{prop:cluster} shows that such penalties form a subfamily of $\Lown$. The inclusion expresses the one piece of structure that precedence adds to an exploration problem: the successors of $c$ cannot have been observed when $c$ starts, so the relaxation need not reveal them. The improvement can be strict; in Example~\ref{ex:linear} the best penalty that conditions on all other grades gives $3/8$, while the own-start family attains $V^\ast=1/4$.

\section{Complexity}\label{sec:complexity}

The deterministic scheduling problem of the mine is NP-hard, since it contains the precedence-constrained knapsack problem, and so are the computation of $\Vstat$ and of $\VPI$. These facts say nothing about the cost of adaptivity itself. The next result separates the two: the adaptive problem is hard in instances whose deterministic counterpart is trivial.

\begin{proposition}[Hardness of the adaptive value]\label{prop:hard}
Consider instances of the mine in which the grades are given by a list of equally likely scenarios. Deciding whether $V^\ast>\Vstat$ is strongly NP-hard, even when $T=2$, there are no precedence relations, capacities are not binding, $\eta=1$, and there is no discounting. In these instances $\Vstat=0$, and the relaxed problem of every start penalty is solved by inspection. Consequently, unless $\mathrm{P}=\mathrm{NP}$, no polynomial-time algorithm approximates $V^\ast$, or the value of adaptivity $V^\ast-\Vstat$, within any factor.
\end{proposition}

The proof, in Section~\ref{sec:ec-complexity}, is a reduction from \textsc{Set Cover} \citep{karp1972}. Each subset becomes a \emph{test}, an item that costs one unit to mine and whose grade tells whether the scenario belongs to the subset; a single \emph{prize} item has a positive value in one scenario and a large negative value in all the others. The prize is worth mining only when every other scenario has been ruled out, which requires the tests mined in the first period to form a cover, and the values are calibrated so that learning pays if and only if a cover with at most $k$ subsets exists. What is hard is to choose which information to buy, as in the construction of optimal decision trees \citep{hyafil1976} and in sequential search with correlated values \citep{chawla2020}.

\begin{proposition}[Membership and width]\label{prop:width}
Consider instances of the mine in which the grades are given by a list of $m$ scenarios with rational data.
\begin{itemize}
\item[(a)] Deciding whether $V^\ast\ge v$ is in NP, hence NP-complete.
\item[(b)] If $\eta=1$ and the largest antichain of the precedence order has $\alpha$ elements, then $V^\ast$ can be computed in time polynomial in $(|\C|+1)^{\alpha}$, $T$, and $m$.
\end{itemize}
\end{proposition}

The instances in the proof of Proposition~\ref{prop:hard} are antichains, so their width grows with the number of tests. For chains, at the other extreme, the adaptive problem is easy and own-start penalties are exact by Theorem~\ref{thm:exact}(a). When the distribution is given in product form or is continuous, the list of scenarios is exponentially long or infinite and the certificate behind part (a) is no longer short; whether the problem is then harder than NP is open. The known hardness results for adaptive stochastic packing \citep{dean2005} do not settle the question, because there what is random is the size of an item, which property (G3) excludes. In contrast, for a fixed start penalty the bound $U(\Phi)$ is an expectation of deterministic scheduling problems, one per sample path, of the kind that is solved routinely at industrial scale.

\section{Policies: Re-Planning, Probing, and Their Guarantees}\label{sec:policies}

This section works in the linear case of Section~\ref{sec:mine}. It asks how much adaptivity can be worth, what re-planning captures of it, and when it pays to probe. The dual of Section~\ref{sec:duality} is used twice: its penalties bound the value of adaptivity, and an approximate value function generates a policy and a penalty that bracket the optimal value.

\subsection{The Value of Adaptivity}\label{sec:adaptivity}

Adaptivity creates value in two ways: a policy can learn about an item from the signals of other items before committing to it, and it can abandon an item after its own signal disappoints. Proposition~\ref{prop:adaptivity}, proved in the e-companion, bounds each effect: in the mine, with nonincreasing discount factors, the value of adaptivity $V^\ast-\Vstat$ is at most a discounted sum over the bench-phases of $\E[(M_c-\E V_c)^+]$ and of $(1-\eta)\,\E[(V_c-\E V_c)^+]$, one term for each effect, where $M_c=\E[V_c\mid G_{\C\setminus\R(c)}]$ is the best prediction of the value of $c$ from everything that could conceivably be observed before $c$ starts. In particular $V^\ast=\Vstat$ when the grades of different bench-phases are independent and $\eta=1$. A two-bench example with closed forms shows that the bound is tight and that both benchmarks can be far from $V^\ast$. Let $\Psi(m,s)=\E[(m+sZ)^+]=m\,\Ncdf(m/s)+s\,\phi(m/s)$ for a standard normal $Z$, with $\Psi(m,0)=m^+$, where $\Ncdf$ and $\phi$ denote the standard normal distribution function and density.

\begin{example}[Stripping to learn]\label{ex:module}
Consider a chain $1\prec2$ with $T=2$, $\eta=1$, one bench-phase per period, $\delta_1=1$, and $\delta_2=\beta$. Bench-phase 1 is overburden with $V_1=-k\le0$, bench-phase 2 has value $V_2=\mu+\sigma G_2$, and $(G_1,G_2)$ is standard bivariate normal with correlation $\rho$. A static plan mines both bench-phases or none; an adaptive plan strips bench-phase 1 and mines bench-phase 2 when $\E[V_2\mid G_1]=\mu+\sigma\rho G_1>0$; a clairvoyant mines both when $\beta V_2>k$. Hence
\begin{align*}
\Vstat&=(\beta\mu-k)^+,\\
V^\ast&=\bigl(\beta\,\Psi(\mu,|\rho|\sigma)-k\bigr)^+,\\
\VPI&=\beta\,\Psi(\mu-k/\beta,\sigma).
\end{align*}
For $k=\mu=0$ these become $\Vstat=0$, $V^\ast=\beta|\rho|\sigma/\sqrt{2\pi}$, and $\VPI=\beta\sigma/\sqrt{2\pi}$, so that $V^\ast=|\rho|\,\VPI$, and Proposition~\ref{prop:adaptivity} holds with equality.
\end{example}

By Proposition~\ref{prop:loose}, independent copies of the example give instances of any size in which $\Vstat=0$ and $0<V^\ast=\epsilon\,\VPI$ for any prescribed $\epsilon\in(0,1]$. A static plan can thus forfeit all of the attainable value while the perfect-information benchmark overstates it by an arbitrary factor, which is why neither benchmark can tell how good an adaptive policy is.

\subsection{Re-Planning and the Information Premium}\label{sec:premium}

The adaptive policies proposed for mine planning re-optimize the schedule each period after updating the geological model with the grades observed so far \citep{lagos2020,armstrong2021}. With linear rewards, the expected value of a plan depends on the signals only through the conditional means of the item values, so re-optimizing a plan amounts to solving the deterministic problem with those means. For a closed set $S$ let $m(S,y)\in\mathbb{R}^{\C}$ be the vector of conditional means, $m_c(S,y)=(\cE_SV_c)(y)$, so that $m_c(S,y)=V_c(y)$ for $c\in S$. For a vector $v\in\mathbb{R}^{\C}$ and a state $x_{t-1}$, let $W_t(x_{t-1};v)$ be the value of the deterministic continuation problem with item values $v$, that is, the maximum of $\sum_{s=t}^{T}\delta_s\sum_{c}v_c\,(w_{cs}-w_{c,s-1})$ over $x_s\in\cD_s(x_{s-1})$, $s=t,\dots,T$, with $W_{T+1}\equiv0$. The \emph{static value} of a state is $\Wbar_t(x_{t-1},y)=W_t(x_{t-1};m(S(x_{t-1}),y))$, the best conditional expected reward of a plan that is fixed in period $t$; in particular $\Wbar_1(x_0,\cdot)=\Vstat$. Write $\bar r_t=\delta_t\sum_cm_c(S,y)\,(w_{ct}-w_{c,t-1})$ for the conditional expected reward of period $t$, where $S=S(x_{t-1})$ is the set observed at the beginning of period $t$, and $m=m(S,y)$.

The \emph{rolling-horizon} policy $\pi^{\RH}$ implements in each period the first decision of an optimal plan for the current means; it maximizes $\bar r_t+W_{t+1}(x_t;m)$ over $x_t\in\cD_t(x_{t-1})$. It evaluates the continuation with the means it has now. The \emph{lookahead} policy $\pi^{\LA}$ evaluates it with the means it will have: it maximizes $\bar r_t+\cE_{S}[\Wbar_{t+1}(x_t,\cdot)]$. The two objectives differ by the \emph{information premium} of the decision,
\begin{equation}\label{eq:premium}
b_t=\cE_{S}\bigl[\Wbar_{t+1}(x_t,\cdot)\bigr]-W_{t+1}(x_t;m),
\end{equation}
a function of $(x_{t-1},x_t,y)$.

\begin{lemma}\label{lem:premium}
(i) $W_t(x_{t-1};\cdot)$ is convex and positively homogeneous. (ii) $b_t\ge0$ almost surely, and $b_t=0$ if $x_t$ starts no item. (iii) $\Wbar_t(x_{t-1},y)\le\max_{x_t\in\cD_t(x_{t-1})}\{\bar r_t+\cE_{S(x_{t-1})}[\Wbar_{t+1}(x_t,\cdot)]\}$ almost surely.
\end{lemma}

The premium is nonnegative by Jensen's inequality, because the continuation value is convex in the means and the updated means average to the current ones. The rolling horizon is thus the lookahead policy with the premium set to zero: it reacts to information that arrives and never pays for information. With linear rewards the best open-loop plan given the current information is the deterministic plan at the current means, so the rolling horizon is the open-loop feedback controller of the problem, and the premium is the probing value of a decision, which such a controller ignores \citep{barshalom1974}. The premium is also a knowledge-gradient quantity \citep{frazier2009,ryzhov2012} and, in the terms of \citet{howard1966}, the expected value of the information that the decision reveals, for a planner who fixes the plan once that information is in.

\subsection{Primal--Dual Pairs}\label{sec:pairs}

To state guarantees we need the operator behind both policies. Let $f=(f_t)_{t=1}^{T+1}$ be a family of functions $f_t(x_{t-1},y)$ that depend on $y$ through the observed signals $y_{S(x_{t-1})}$ and satisfy the regularity conditions of Section~\ref{sec:ec-policies}, with $f_{T+1}=0$, and define
\[
(\Bop f)_t=\max_{x_t\in\cD_t(x_{t-1})}\cE_{S(x_{t-1})}\bigl[r_t+f_{t+1}(x_t,\cdot)\bigr],
\]
a function of $(x_{t-1},y)$.
The optimal value function is the fixed point, $\cV=\Bop\cV$. We call $f$ a \emph{subsolution} if $f_t\le(\Bop f)_t$ for all $t$, and we call the policy $\pi_f$ that selects a maximizer in the definition of $(\Bop f)_t$ the \emph{greedy} policy of $f$. Lemma~\ref{lem:premium}(iii) says that $\Wbar$ is a subsolution, and $\pi^{\LA}$ is its greedy policy. Since $\Bop$ is monotone, $\Bop f$ is a subsolution whenever $f$ is.

\begin{theorem}[Primal--dual pairs]\label{thm:pair}
Let $f$ be a subsolution, let $\pi_f$ be its greedy policy, and let
\begin{align*}
F^f_t(d,y)&=r_t(x_{t-1},x_t,y)+f_{t+1}(x_t,y),\\
\Phi^f(d,y)&=\sum_{t\in\T}\bigl(F^f_t-\cE_{S_{t-1}}F^f_t\bigr)(d,y),\\
R^f&=\E\Bigl[\sup_{d\in\X}\sum_{t=2}^{T}\bigl((\Bop f)_t-f_t\bigr)(x_{t-1},Y)\Bigr].
\end{align*}
Then $\Phi^f\in\Lgen$, the expected reward of $\pi_f$ from period $t$ on, given $\F^{\pi_f}_{t-1}$, is at least $(\Bop f)_t(x_{t-1},Y)$, and
\begin{align*}
(\Bop f)_1(x_0)\le J(\pi_f)&\le V^\ast\le U(\Phi^f)\\
&\le(\Bop f)_1(x_0)+R^f.
\end{align*}
\end{theorem}

A policy and a penalty generated by the same approximate value function thus bracket $V^\ast$, and the width of the bracket is at most the residual $\Bop f-f$ accumulated along the schedule a clairvoyant would choose. \citet{balseiro2019} use the same pairing for stochastic knapsack and scheduling problems with independent outcomes; here the information on which the conditional expectations are taken is chosen by the schedule. The slack of the bound has an exact expression. Let $D=\cV-f$ be the error of $f$, let $\xi^f_t(d,y)=D_{t+1}(x_t,y)-(\cE_{S_{t-1}}D_{t+1}(x_t,\cdot))(y)$ be its innovation along a schedule, and let $\mathrm{reg}_t(d,y)=\cV_t(x_{t-1},y)-Q_t(x_{t-1},x_t,y)\ge0$ be the regret of the decision of period $t$. Then
\begin{equation}\label{eq:slack}
U(\Phi^f)-V^\ast=\E\Bigl[\sup_{d\in\X}\sum_{t\in\T}\bigl(\xi^f_t-\mathrm{reg}_t\bigr)(d,Y)\Bigr],
\end{equation}
so the bound is loose only to the extent that a clairvoyant can collect more innovation of the error than it pays in regret. Remark~\ref{rem:slack} in the e-companion derives the identity and shows that the bound can be tight even when $f$ is far from the value function.

\begin{corollary}[Rolling horizon and lookahead]\label{cor:lookahead}
Let $V^{(\ell)}=(\Bop^\ell\,\Wbar)_1(x_0)$ for $\ell\ge0$; it is the value of the best policy that adapts during the first $\ell$ periods and then commits to a plan.
\begin{itemize}
\item[(a)] $\Vstat=V^{(0)}\le V^{(1)}\le\dots\le V^{(T-1)}=V^\ast$.
\item[(b)] $J(\pi^{\RH})\ge\Vstat$, and $J(\pi^{\LA})\ge V^{(1)}\ge\Vstat$. More generally, the greedy policy of $\Bop^{\ell-1}\Wbar$ earns at least $V^{(\ell)}$.
\item[(c)] $V^\ast-J(\pi^{\LA})\le\max_{x_1\in\cD_1(x_0)}\E[(\cV_2-\Wbar_2)(x_1,Y)]$.
\item[(d)] $U(\Phi^{\Wbar})-J(\pi^{\LA})\le R^{\Wbar}\le\E[\sup_{d\in\X}\sum_{t=2}^{T}\max_{x}b_t(x_{t-1},x,Y)]$, where the inner maximum is over $x\in\cD_t(x_{t-1})$.
\end{itemize}
\end{corollary}

For the rolling horizon, part (b) is the classical property of open-loop feedback control \citep[Section~6.2]{bertsekas2005}, which fails for certainty-equivalent controllers in general. Parts (b) and (c) separate the two policies: the rolling horizon is guaranteed the value of a plan, and lookahead the value of the best policy that learns once. What lookahead can lose is the value of adaptivity that remains after the first period, which obeys a conditional version of Proposition~\ref{prop:adaptivity} given in Section~\ref{sec:ec-policies}.

\subsection{When Re-Planning Is Not Enough, and When It Is}\label{sec:wedge}

Both policies are optimal when nothing can be learned, and neither dominates the other. The next two results describe the simplest situation in which re-planning fails.

\begin{proposition}[The wedge]\label{prop:wedge}
In Example~\ref{ex:module}, with ties broken in favor of idling, $J(\pi^{\LA})=V^\ast=(\beta\,\Psi(\mu,|\rho|\sigma)-k)^+$, whereas $J(\pi^{\RH})=V^\ast$ if $\beta\mu>k$ and $J(\pi^{\RH})=0$ otherwise. The information premium of stripping is $b_1=\beta\,[\Psi(\mu,|\rho|\sigma)-\mu^+]$. Hence the rolling horizon is optimal unless
\[
\beta\mu\le k<\beta\,\Psi(\mu,|\rho|\sigma),
\]
and on this wedge it earns nothing while $V^\ast>0$.
\end{proposition}

The wedge is where a pushback has a negative expected value and a positive option value. Its width, measured in stripping cost, is the premium. It widens with the uncertainty $\sigma$ of what lies below and with the informativeness $|\rho|$ of what is stripped.

\begin{proposition}[Re-planning can forfeit all the value]\label{prop:forfeit}
For every $n\ge1$ and $T\ge2$ there are instances of the mine with $2n$ bench-phases and geometric discounting in which $J(\pi^{\RH})=\Vstat=0$ and $J(\pi^{\LA})=V^\ast>0$.
\end{proposition}

In the other direction, one-step lookahead prices only the information that the next decision reveals, and it can give up a plan whose value comes from information that the plan would collect later on its own; Section~\ref{sec:ec-wedge} gives an instance with five bench-phases in which the rolling horizon is optimal and lookahead earns half of the optimal value.

The wedge says when a pushback is worth probing if nothing else is informative about it. In a mine, however, the pushback is rarely the only source of information: the phases that any plan mines first reveal grades that are correlated with what lies behind them. The next two results relate the gain from probing to what the probe adds to that natural flow of information: the first for the one-step objective of any decision, the second for the total loss of re-planning in a module with a natural source of information. For a decision $x_t$ taken in a state with observed set $S$, and a closed set $S^\circ\supseteq S$ that may depend on the observed signals, define the \emph{incremental information} of $x_t$ beyond $S^\circ$ as
\begin{equation}\label{eq:increment}
\begin{aligned}
I_t(x_t;S^\circ)&=\delta_{t+1}\sum_{c\notin S^\circ}(1-w_{ct})\;\cE_S\bigl[\Delta_c^+\bigr],\\
\Delta_c&=m_c(S(x_t)\cup S^\circ,\cdot)-m_c(S^\circ,\cdot),
\end{aligned}
\end{equation}
and let $\Upsilon_t(x_t;S^\circ)=\bar r_t+\cE_S[W_{t+1}(x_t;m(S^\circ,\cdot))]$ be the value of deciding $x_t$ and then planning once with the signals of $S^\circ$, whatever $x_t$ itself reveals. The lookahead objective of a decision is $\Upsilon_t(x_t;S(x_t))$.

\begin{proposition}[Incremental information]\label{prop:increment}
In the linear case with nonincreasing discount factors, let $x_{t-1}$ be a state with observed set $S$.
\begin{itemize}
\item[(i)] For every decision $x_t$, $b_t(x_{t-1},x_t,\cdot)\le I_t(x_t;S)$.
\item[(ii)] Let $x^{\RH}_t$ be the rolling-horizon decision and $S^{\RH}=S(x^{\RH}_t)$. For every decision $x_t$,
\begin{align*}
&\Upsilon_t\bigl(x_t;S(x_t)\bigr)-\Upsilon_t\bigl(x^{\RH}_t;S^{\RH}\bigr)\\
&\qquad\le\bigl[\Upsilon_t\bigl(x_t;S^{\RH}\bigr)-\Upsilon_t\bigl(x^{\RH}_t;S^{\RH}\bigr)\bigr]\\
&\qquad\quad+I_t\bigl(x_t;S^{\RH}\bigr).
\end{align*}
\item[(iii)] If $\E V_c^2<\infty$, then $\cE_S[\Delta_c^+]\le\frac12\{\cE_S[\Var(V_c\mid G_{S^\circ})-\Var(V_c\mid G_{S(x_t)\cup S^\circ})]\}^{1/2}$ in \eqref{eq:increment}. If the values are affine functions of jointly Gaussian signals, then $\cE_S[\Delta_c^+]=\phi(0)\,\{\Var(V_c\mid G_{S^\circ})-\Var(V_c\mid G_{S(x_t)\cup S^\circ})\}^{1/2}$, with $\phi(0)=1/\sqrt{2\pi}$.
\end{itemize}
\end{proposition}

Part (i) bounds the premium of a decision by the reduction that it brings to the conditional variances of what remains to be mined; the premium vanishes when the decision reveals nothing new. Combined with Corollary~\ref{cor:lookahead}(d), it bounds the bracket of one-step lookahead, $U(\Phi^{\Wbar})-J(\pi^{\LA})$, by $\E[\sup_{d\in\X}\sum_{t=2}^{T}\max_{x\in\cD_t(x_{t-1})}I_t(x;S_{t-1}(d))]$, where $x_{t-1}$ is the state of $d$: the incremental information that a clairvoyant schedule could accumulate from the second period on. No bound of this kind is available for the total loss of re-planning. Part (ii) compares a candidate with the decision that re-planning would take: the advantage of the candidate splits into the advantage it would have if the signals revealed by the rolling-horizon decision arrived in any case, which has to do with timing and not with learning, and the information that the candidate adds to those signals. The ingredients of parts (i) and (iii) are those of the knowledge gradient \citep{frazier2009,ryzhov2012}; what is specific to our problem is the comparison with the information that re-planning collects anyway. The proposition concerns the one-step objective, and a decision that reveals nothing can open the way to one that does, which is why the probes defined below may span several periods. A probe can also look attractive at the prior and be nearly worthless once the natural sequence is taken into account, as the following extension of Example~\ref{ex:module} shows in closed form.

\begin{proposition}[Probing next to a natural source of information]\label{prop:core}
Add to Example~\ref{ex:module} a \emph{core} item $0$ with value $v_0>0$ and no precedence relations, let $T=3$, $\eta=1$, and $\delta_t=\beta^{t-1}$ with $\beta<1$, and let tonnages and capacity be such that the core never competes for capacity with bench-phases 1 and 2, while these two cannot be mined in the same period. Let $(G_0,G_1,G_2)$ be jointly normal with standard margins, and write $m_0=\E[V_2\mid G_0]$, $s_0=\sd(m_0)$, $s_{01}=\sd(\E[V_2\mid G_0,G_1])$, and $s_{\mathrm{inc}}=(s_{01}^2-s_0^2)^{1/2}$, the standard deviation of what the cap adds to the core about the ore. Let $X=\beta\,\Psi(m_0,s_{\mathrm{inc}})-k$. Then $V^\ast-v_0=\max\{\E X,\ \beta\,\E X^+\}$. If $\beta\mu\le k$ and ties are broken in favor of idling, then $J(\pi^{\RH})-v_0=\beta\,\E[\ind\{\beta m_0>k\}X]$ and
\begin{align*}
V^\ast-J(\pi^{\RH})&\le\beta\,\phi(0)\,s_{\mathrm{inc}}\,\mathbb{P}(\beta m_0\le k)\\
&\quad+\frac{1-\beta}{\beta}\,\bigl(J(\pi^{\RH})-v_0\bigr).
\end{align*}
\end{proposition}

Every sensible policy mines the core first and learns $G_0$; this is the natural sequence. The rolling horizon then opens the pushback when the core makes it look profitable, and what it loses is at most the incremental information of the cap, weighted by the probability that the core leaves the pushback closed, plus one period of interest on its own profit from the pushback. If the core is independent of the pushback, then $s_{\mathrm{inc}}=|\rho|\sigma$ and we are back on the wedge of Proposition~\ref{prop:wedge}. If the cap adds nothing to the core, as when both reflect a common regional effect that the core reveals, then $s_{\mathrm{inc}}=0$ and only the interest term remains, however uncertain the pushback is at the prior. The gain from probing thus depends on how much of the uncertainty about a marginal pushback is specific to it, a quantity that Section~\ref{sec:real} measures in our instances.

\subsection{Probing with Commitment}\label{sec:commit}

When the informative bench-phase lies under a barren one, as ore lies under overburden, the next decision may reveal nothing of use; its premium is then zero, and one-step lookahead behaves like the rolling horizon. The greedy policy of $\Bop\Wbar$ looks two periods ahead, but its objective is a nested expectation. A cheaper remedy is to let the policy commit for a few periods. A \emph{probe} from a state $x_{t-1}$ is a partial plan $p=(x_t,\dots,x_u)$ with $t\le u\le T$ and $x_s\in\cD_s(x_{s-1})$ for all $s$. Its \emph{score} is
\[
\varsigma_t(p)=\cE_{S(x_{t-1})}\Bigl[\,\sum_{s=t}^{u}r_s+\Wbar_{u+1}(x_u,\cdot)\Bigr],
\]
the conditional expected reward of executing the probe without looking and then committing to the best plan given what the probe has revealed. A decision is a probe with $u=t$, and its score is the lookahead objective; a complete plan is a probe with $u=T$. A \emph{probing policy} forms in each period a finite set $P_t$ of probes from the current state, which may depend on the history, selects a probe with the highest score, and implements its first decision.

\begin{proposition}[Probing with commitment]\label{prop:commit}
Suppose that in every period $P_t$ contains the rolling-horizon decision and, whenever the probe selected in period $t-1$ extends beyond that period, its remaining part. Then the expected reward of the probing policy from period $t$ on, given its information, is at least $\max_{p\in P_t}\varsigma_t(p)$, which is at least $\Wbar_t$. In particular its expected reward is at least the best score in period 1 and at least $\Vstat$, and it is at least $V^{(1)}$ if $P_1$ contains the first decision of $\pi^{\LA}$.
\end{proposition}

The first condition makes the policy at least as good as a plan. The second prevents it from abandoning a probe for an alternative that scores lower; it is the device by which rollout algorithms are made sequentially improving \citep{bertsekas1997}. The sets $P_t$ are otherwise unrestricted, so they can be generated by any heuristic. The guarantee is the static value and the best score, not the value of the rolling horizon; a policy that is guaranteed $J(\pi^{\RH})$ is the rollout of the rolling horizon, at the price of up to $T-t$ deterministic problems per sample instead of one. Commitment is necessary when the informative item is not the next one. In the chain of three bench-phases of Section~\ref{sec:ec-commit}, stripping the first reveals nothing, neither the rolling horizon nor lookahead ever strips, and a two-period probe attains $V^\ast$.

\paragraph{The probing rolling horizon.}
The maximization that defines $\pi^{\LA}$ is a two-stage stochastic program whose second-stage distribution depends on which items the first stage starts, and we do not solve it. Algorithm~\ref{alg:prh} in the e-companion describes the probing policy that we implement, the \emph{probing rolling horizon} (PRH). Its candidates are the rolling-horizon decision, the probe inherited from the previous period, and one probe for each unstarted item near the frontier of the started set; their scores are estimated by sampling the signals that each probe would reveal, with the linear relaxation of the continuation problem. A deviation from the rolling-horizon decision must pass a gate of $\gamma$ standard errors and is then confirmed on fresh samples with the continuation problem solved to integrality, because the linear relaxation can reach deep bench-phases without completing the ones above them and so overvalues probes that open a new phase late in the horizon. With exact scores, $\gamma=0$, and no relaxation, the guarantee is that of Proposition~\ref{prop:commit}; with estimated scores the gate is the practical safeguard.

The policy pays the premium, and a penalty charges the corresponding innovation. When a decision starts $c$ from an observed set $S$, the value of the plan after the update is its value at the current means, plus the premium, which is known before the start, plus an innovation that is centered given $G_S$. The penalty $\Phi^{\Wbar}$ of Theorem~\ref{thm:pair} charges that innovation, but it is not structure preserving. Its start-penalty counterpart replaces $S$ by $\C\setminus\R(c)$ and the state by the initial one. With $m^{c}=m((\C\setminus\R(c))\cup\{c\},\cdot)$, this gives the \emph{continuation-value feature}
\begin{equation}\label{eq:qown}
\psi_c=W_1(x_0;m^{c})-\cE_{\C\setminus\R(c)}\bigl[W_1(x_0;m^{c})\bigr],
\end{equation}
the innovation of the value of the deterministic plan when the signal of $c$ is added to everything outside its successor set. It belongs to $\cN(\C\setminus\R(c))$ and is one of the features used in Section~\ref{sec:computational}.

\section{Computational Study}\label{sec:computational}

The study has three purposes: to find out when probing pays, to measure how close re-planning is to optimal in pits of different kinds, and to see what the fitted penalties look like and what they cost.

\subsection{Setup}\label{sec:setup}

\paragraph{Instances.}
We use three groups of instances, described in Section~\ref{sec:ec-instances}. In all of them the signals are block log-grades with a Gaussian law, and a block is processed when its grade pays for processing, so its value is a convex function of its log-grade minus a mining cost.

The \emph{designed family} isolates the wedge of Proposition~\ref{prop:wedge} inside a pit with capacity, discounting, and several pushbacks: three phases, six benches, hence $18$ bench-phases, and six periods. Phase 0 is a rich core that every policy mines first. Each of the two outer pushbacks has a waste cap on top of an ore zone whose mean log-grade is $\mu_{\mathrm{ore}}+\tau Z_p$, where $Z_p$ is a standard normal level that is specific to pushback $p$ and is shared by its cap, so that stripping the cap reveals the level at the cost of the fraction mined. A local field with exponential covariance is superimposed, and the minimum start fraction is $\eta=0.05$. We vary $\mu_{\mathrm{ore}}$, which moves the prior value of a pushback through zero, and we vary $\tau$ with the means adjusted so that the prior value per ton of each pushback stays at its base level, which is close to zero; in the base case $\tau=0.6$.

The \emph{synthetic pits} are six pits of $32$ to $72$ bench-phases and $8$ to $12$ periods with a smooth Gaussian field. The \emph{real geometries} come from two MineLib deposits, Newman1 ($1{,}060$ blocks) and KD ($14{,}153$ blocks). Phases are obtained from nested pits, which gives $27$ and $25$ bench-phases, with $6$ and $8$ periods; the blocks of a bench-phase are aggregated into at most five composites, which play the role of blocks. Block values, tonnages, precedence, and discount rates are those of the library, while capacity is a single tonnage limit per period in place of the resource limits of the library; Section~\ref{sec:ec-instances} gives the details. The log-grade field has a short-range and a long-range component with standard deviation $0.25$ each. Each deposit is run at the price of the library and at a low price, $0.61$ and $0.45$ times that price, at which the second of the three nested pits is marginal in the deterministic model of the library and the third does not pay. In a second experiment the long-range standard deviation $s$ is raised to $0.5$ and $0.75$ with the prior expected value of every composite held fixed, as in the sweep in $\tau$.

\paragraph{Policies.}
We compare the static plan, the rolling horizon (RH), the probing rolling horizon of Algorithm~\ref{alg:prh} (PRH) and the clairvoyant. PRH uses $n_1=30$ screening samples, a gate of $\gamma=1$ standard error, targets within two layers of the started set, and $n_2=30$ confirmation samples. Probes are restricted to one period, and targets that cannot be started within the period are skipped, so the commitment device of Proposition~\ref{prop:commit} is not exercised and the PRH that we run is a sampled one-step lookahead over a short list of candidates with a statistical gate, a knowledge-gradient policy in the sense of \citet{ryzhov2012}. Three baselines address natural objections: an \emph{optimistic} rolling horizon, which values unstarted bench-phases at their conditional mean plus $\lambda$ conditional standard deviations, with $\lambda$ tuned on validation paths; the \emph{rollout} of RH; and, on the deposits, \emph{blanket probing}, which opens every pushback as early as it can. Sections~\ref{sec:ec-effect} and~\ref{sec:ec-tables} describe the three.

\paragraph{Certificates.}
Upper bounds use start penalties \eqref{eq:featpen} with period-specific weights on four features of a bench-phase, namely the innovation $V_c-M_c$ of its own value, two option features, and the continuation-value feature \eqref{eq:qown}, and one cross-start term per period, as in \eqref{eq:cross}; Section~\ref{sec:ec-features} defines them. The weights are fitted on $80$ training paths by minimizing the sample average of the \emph{pathwise gap} of a benchmark policy $\pi$, here RH,
\begin{equation}\label{eq:pgap}
g(\theta,y)=u(\theta,y)-r\bigl(d^{\pi}(y),y\bigr)+\Phi_\theta\bigl(d^{\pi}(y),y\bigr),
\end{equation}
where $u(\theta,y)=\max_{d\in\X}\{r(d,y)-\Phi_\theta(d,y)\}$ is the value of the relaxed problem, with $40$ validation paths to select the iterate of the cutting-plane method, and they are evaluated on fresh test paths. By Proposition~\ref{prop:control}, the pathwise gap is nonnegative on every path and its mean is $U(\theta)-J(\pi)\ge V^\ast-J(\pi)$; Section~\ref{sec:ec-control} shows that its standard error is several times smaller than that of the bound itself. We report the \emph{certified gap}, the mean of $g$ on the test paths, and the bound $g/(J(\pi)+g)$ on the relative suboptimality $(V^\ast-J(\pi))/V^\ast$ that it implies; for the bound at the $95\%$ level we report the $95$th percentile of its bootstrap distribution, with $g$ and $J(\pi)$ resampled together over the paths. A better policy gives a bound from the other side, since $V^\ast-J(\pi^{\RH})\ge J(\pi^{\PRH})-J(\pi^{\RH})$.

\paragraph{Statistics.}
Policies are compared on common sample paths, with paired differences, their standard errors, and percentile bootstrap intervals at the $95\%$ level. The static plan is the optimal schedule of the deterministic problem at the prior means, so its expected value is known exactly, and in the designed family and on the deposits we use it as a control variate: the value of a policy is estimated by the exact value of the static plan plus the mean paired difference between the two. Ratios of estimated quantities come with joint percentile bootstrap intervals, every term resampled together over the paths. The gain from probing has the payoff of an option, a small loss on most paths and a large gain on a few, so we use $500$ paths in the cells of the designed family where the gain is largest and $200$ or $300$ elsewhere; Section~\ref{sec:ec-features} checks that the mean gain does not rest on the best few paths. Integer programs are solved with Gurobi and linear programs with HiGHS.

\subsection{When Probing Pays: The Designed Family}\label{sec:designed}

\begin{figure}[t]
\FIGURE
{\includegraphics[width=\textwidth]{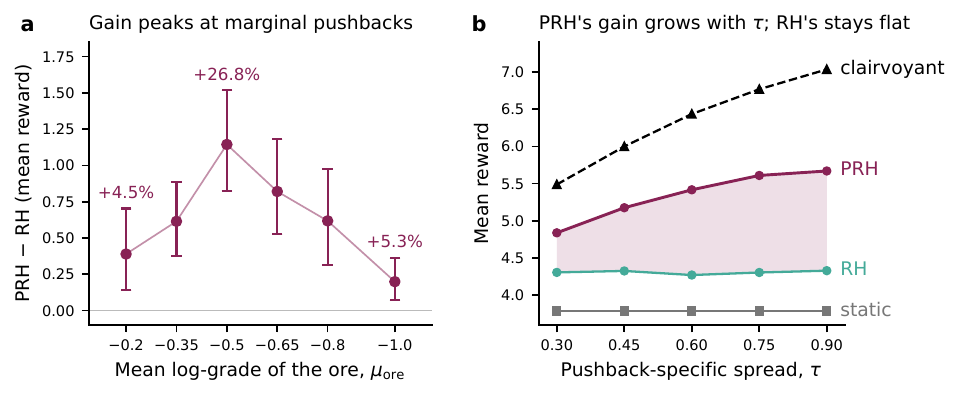}}
{The designed family: when probing pays.\label{fig:designed}}
{(a) Gain of PRH over RH, with $95\%$ bootstrap intervals, against the mean log-grade of the ore, for $\tau=0.6$ ($500$ common paths for $\mu_{\mathrm{ore}}=-0.35$, $-0.5$, and $-0.65$, and $300$ for the others). The labels give the gain relative to RH at the two ends and at the peak. The gain peaks where the prior value of a pushback is close to zero and falls off on both sides. (b) Mean rewards of the static plan, RH, PRH, and the clairvoyant against the pushback-specific spread $\tau$, with the prior value of each pushback held fixed ($500$ common paths); the shaded band is the gain of PRH over RH.}
\end{figure}

Figure~\ref{fig:designed}(a) shows the sweep in $\mu_{\mathrm{ore}}$; the numbers are in Table~\ref{tab:muore} of the e-companion. The gain of PRH over RH is a hump: it is $4.5\%$ when the pushbacks are profitable at the prior and a plan opens them anyway, peaks at $26.8\%$ where the prior value of the ore is about zero, and declines to $5.3\%$ when the pushbacks are far out of the money. This is the wedge. At the peak the gap to the clairvoyant falls from $33.6\%$ to $15.8\%$. The paired difference is negative on $58\%$ to $82\%$ of the paths, with a median of about $-0.02$, and its maximum is between $29$ and $46$: the policy pays a small premium on most paths and collects a large payoff on a few.

The wedge predicts that, at a fixed prior value, the premium grows with the spread of what there is to learn. Figure~\ref{fig:designed}(b) and Table~\ref{tab:tau} test this with the value-preserving sweep in $\tau$ on common paths. The static plan never opens the pushbacks, and the gain of RH over the static plan stays between $0.48$ and $0.54$, so passive learning does not scale with the spread. The gain of PRH over RH rises from $12.3\%$ to $30.9\%$, by $0.81\pm0.24$ from $\tau=0.3$ to $\tau=0.9$ on the same paths, and levels off above $\tau=0.75$; PRH recovers about half of the clairvoyant gap of RH in every cell, while that gap grows from $21.5\%$ to $38.4\%$. Good news comes on about one path in three in every cell, and what grows with $\tau$ is the size of the upside. The prior value must be held fixed in such comparisons: when $\tau$ is raised to $0.9$ without adjusting the means, the pushbacks become profitable at the prior, re-planning opens them anyway, and the measured gain drops to $1.5\%$, which is not significantly different from zero.

\paragraph{Sensitivity and baselines.}
The gain depends on the cost of a probe in the expected way. Raising the minimum start fraction from $0.05$ to $0.5$ and to $1$ lowers the gain at $\mu_{\mathrm{ore}}=-0.50$ from $26.8\%$ to $24.3\%$ and to $6.9\%$, and when the level is shared by the ore zone only, so that learning costs the whole cap, the gain at $\mu_{\mathrm{ore}}=-0.35$ is $7.7\%$. Table~\ref{tab:baselines} compares PRH with the baselines. A tuned exploration bonus matches PRH at the peak of the hump but not away from it, where PRH is significantly better; the rollout of RH improves on RH but recovers less than half of the gain of PRH; and restricting the targets to the frontier and dropping the confirmation step makes no significant difference.

\paragraph{Certificates.}
Table~\ref{tab:certdesigned} brackets the optimal value in three cells of the family. The dual bound certifies PRH within $9.0\%$ to $14.9\%$ of optimal, and within $10.9\%$ to $19.5\%$ at the $95\%$ level. For RH the bracket is two-sided, because PRH is a feasible policy: RH is between $13.0\%$ and $20.2\%$ below the optimal value at $\mu_{\mathrm{ore}}=-0.35$ and between $22.0\%$ and $33.6\%$ below it at the peak, or between $7.3\%$ and $26.2\%$ and between $15.2\%$ and $39.2\%$ at the $95\%$ level. Re-planning leaves a substantial part of the value on the table in this family, and the probing policy recovers more than half of what the certificate leaves open for RH. The penalties close only $6\%$ to $17\%$ of the clairvoyant gap of RH; it is the policy, not the bound, that narrows the bracket.

\begin{table}[t]
\TABLE{Designed family, certificates ($200$ test paths).\label{tab:certdesigned}}
{\small\begin{tabular}{@{}rrrrcccc@{}}
\hline\up
 & & & & \multicolumn{2}{c}{Certified gap} & \multicolumn{2}{c}{Relative suboptimality}\\
$\mu_{\mathrm{ore}}$ & $J(\pi^{\RH})$ & $J(\pi^{\PRH})$ & Clairvoyant & RH & PRH & RH, between & PRH, at most\down\\\hline\up
$-0.35$ & 5.968 & 6.857 & 7.791 & $1.507\pm0.238$ & $0.678\pm0.082$ & $13.0\%$ and $20.2\%$ & $9.0\%$\\
$-0.50$ & 4.189 & 5.373 & 6.503 & $2.120\pm0.321$ & $0.944\pm0.189$ & $22.0\%$ and $33.6\%$ & $14.9\%$\\
$-0.65$ & 3.882 & 4.670 & 5.468 & $1.489\pm0.267$ & $0.692\pm0.157$ & $16.9\%$ and $27.7\%$ & $12.9\%$\down\\\hline
\end{tabular}}
{The upper bounds are $g/(J+g)$ with $g$ the certified gap. The lower bound for RH is $1-J(\pi^{\RH})/J(\pi^{\PRH})$; the differences $J(\pi^{\PRH})-J(\pi^{\RH})$ on these paths are $0.889$, $1.184$, and $0.788$, with bootstrap intervals $[0.46,1.42]$, $[0.69,1.75]$, and $[0.38,1.29]$. Values are the exact expected value of the static plan ($4.729$, $3.787$, and $3.787$) plus mean paired differences with it. The $200$ test paths are the first $200$ of the $500$ paths of Table~\ref{tab:muore}, which is why the levels differ from those of that table. At the $95\%$ level (the $5$th and $95$th percentiles of the joint bootstrap distributions of the two ends), the brackets for RH are $[7.3\%,26.2\%]$, $[15.2\%,39.2\%]$, and $[10.2\%,33.6\%]$, and the bounds for PRH are $10.9\%$, $19.5\%$, and $17.3\%$.}
\end{table}

\subsection{Synthetic Pits and Real Geometries: Three Regimes}\label{sec:real}

\paragraph{Synthetic pits.}
In the six synthetic pits of Table~\ref{tab:synthetic} re-planning is nearly optimal: the clairvoyant gap of RH is between $2.9\%$ and $8.1\%$, and the certificates place RH within $1.9\%$ to $5.0\%$ of the optimal value, or $2.3\%$ to $5.6\%$ at the $95\%$ level. PRH, which we ran on the four pits of $32$ bench-phases, gains $1.3\%$ in the pit with central ore, and in the other three it departs from RH on fewer than one path in five, with differences of at most $0.04$ in absolute value. With a smooth field and pushbacks that are worth mining, there is nothing to probe, and the probing policy recognizes it.

\paragraph{Real geometries at two prices.}
Table~\ref{tab:minelib} reports the two deposits. At the price of the library the pushbacks are deep in the money and there is nothing to learn: the clairvoyant gap of RH is $1.6\%$ on Newman1 and $0.03\%$ on KD, RH is certified within $1.2\%$ and $0.03\%$ of optimal ($1.5\%$ and $0.06\%$ at the $95\%$ level), and even the static plan is within $0.5\%$ and $0.1\%$ of RH. At the low prices learning matters. RH improves on the static plan by $52\%$ on Newman1 and by $7.1\%$ on KD simply by re-planning as grades are revealed, with joint $95\%$ intervals $[39\%,64\%]$ and $[4.5\%,9.9\%]$. PRH finds no profitable probe in either deposit; its only significant difference with RH in the table is a loss of $0.004$ on KD at the price of the library, about one part in ten thousand. The certificates place RH within $3.9\%$ of optimal on KD and within $19.3\%$ on Newman1, or $4.6\%$ and $21.3\%$ at the $95\%$ level.

\begin{table}[t]
\TABLE{MineLib deposits at two prices ($200$ paths).\label{tab:minelib}}
{\small\begin{tabular}{@{}lrrrrcccr@{}}
\hline\up
 & & & & & & & Certified & Suboptimality\\
Deposit, price & Static & RH & PRH & Clairv. & RH $-$ static & PRH $-$ RH & gap of RH & of RH, at most\down\\\hline\up
Newman1, 1.00 & 155.319 & 156.020 & 156.001 & 158.481 & $0.700\pm0.327$ & $-0.019\pm0.015$ & $1.940\pm0.228$ & 1.2\%\\
Newman1, 0.61 & 8.956 & 13.575 & 13.526 & 20.201 & $4.619\pm0.576$ & $-0.049\pm0.038$ & $3.237\pm0.237$ & 19.3\%\\
KD, 1.00 & 30.520 & 30.542 & 30.538 & 30.552 & $0.022\pm0.012$ & $-0.004\pm0.002$ & $0.010\pm0.005$ & 0.03\%\\
KD, 0.45 & 3.388 & 3.629 & 3.630 & 3.910 & $0.241\pm0.046$ & $\phantom{-}0.001\pm0.012$ & $0.146\pm0.018$ & 3.9\%\down\\\hline
\end{tabular}}
{Values in units of $10^5$ (Newman1) and $10^7$ (KD). ``Static'' is the exact expected value of the static plan; the other values are that value plus the mean paired difference with the static plan, so the standard error of the value of RH is the one given for RH $-$ static. The bootstrap intervals of PRH $-$ RH are $[-0.05,0.01]$, $[-0.13,0.01]$, $[-0.010,-0.001]$, and $[-0.02,0.03]$. At the $95$th percentile of its joint bootstrap distribution, the last column becomes $1.5\%$, $21.3\%$, $0.06\%$, and $4.6\%$.}
\end{table}

\begin{figure}[t]
\FIGURE
{\includegraphics[width=\textwidth]{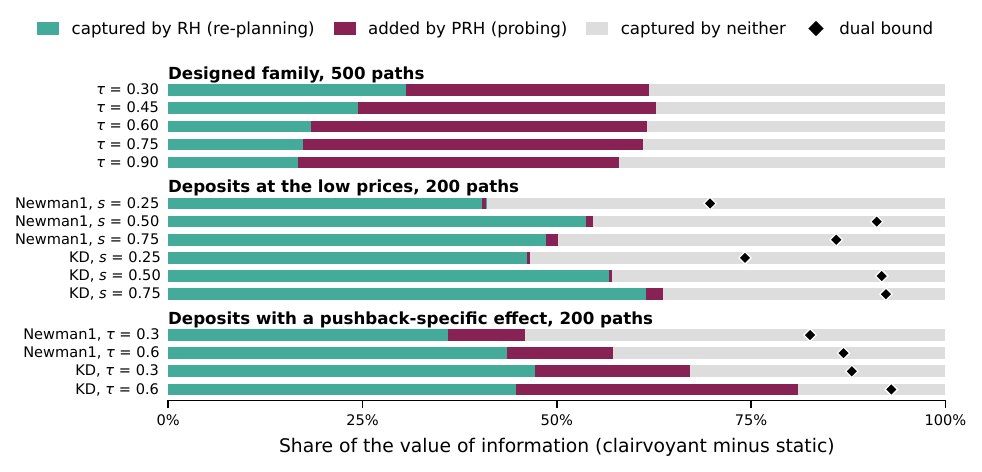}}
{How the value of information splits between passive and active learning.\label{fig:split}}
{Each bar is the difference between the clairvoyant and the static plan in one instance, normalized to one. It is split into the part captured by re-planning (RH minus static), the part added by probing (PRH minus RH) and the part that neither policy captures. A tick marks a share of PRH minus RH that is too small to show as a segment; it is negative, $-0.4\%$, for Newman1 at $s=0.25$. For the deposits at the low prices a marker shows the dual bound; what lies beyond it is out of reach of every policy. Rows: the designed family for the five values of $\tau$ of Table~\ref{tab:tau}, the two deposits at the low prices for the three values of $s$ of Table~\ref{tab:sweep}, and the two deposits with the pushback-specific effect of Table~\ref{tab:phase10}, with the certificates of its last two columns.}
\end{figure}

\paragraph{More uncertainty at a fixed prior value.}
Does probing start to pay on the real geometries when there is more to learn? As Table~\ref{tab:sweep} shows, raising the long-range standard deviation at the low prices doubles the value of information, the difference between the clairvoyant and the static plan, on Newman1 and multiplies it by $3.8$ on KD. Figure~\ref{fig:split} shows how it splits, next to the designed family. Re-planning captures between $41\%$ and $61\%$ of it. Probing adds at most about $2\%$ of it, in the two cells with $s=0.75$, where the gain is significant when the two deposits are pooled (one-sided $p=0.036$) but rests on a handful of paths; PRH never does significantly worse than RH. The certificates weaken as uncertainty grows, the bound on the suboptimality of RH rising to $30.4\%$ on Newman1 and $11.8\%$ on KD, but in every cell RH captures at least $57\%$ to $67\%$ of the value that any policy could add to the static plan ($48\%$ to $64\%$ at the $95\%$ level).

\paragraph{What separates the regimes.}
Why does probing pay in the designed family and not in the real geometries, although the outer pushbacks are marginal in both and, at $s=0.75$, highly uncertain in both? Either the pushbacks of the real geometries are less finely balanced at the prior, or the information about them arrives without probing. Proposition~\ref{prop:core} points to the second, since the gain from probing is governed by what the probe adds to the natural sequence, a quantity that can be read off the covariance of an instance. For each outer pushback, Table~\ref{tab:index} takes the tonnage-weighted mean log-grade of its ore, leaving aside its first bench-phase, which plays the role of the probe (the cap in the designed family), and reports the share of the variance of this level that is explained by the phases that any plan mines before the pushback, and the share that the probe adds once those phases are known. In the designed family the earlier phases explain at most $15\%$ and the cap adds $55\%$ to $95\%$. In the real geometries with a spatially continuous field it is the other way around: the earlier phases explain $58\%$ to $87\%$ of the variance, and the first bench-phase of the pushback adds between nothing and $7\%$. Re-planning may decide about a pushback before it has mined all of the earlier phases, but what it has revealed by then is still $48\%$ to $71\%$ of the variance. Mining the earlier phases reveals most of what the decisions about the later pushbacks need, and the rolling horizon collects that information at no cost.

\begin{table}[t]
\TABLE{Where the information about a pushback comes from: shares of the variance of its grade level.\label{tab:index}}
{\small\begin{tabular}{@{}lcccccc@{}}
\hline\up
 & \multicolumn{2}{c}{Explained by} & \multicolumn{2}{c}{Revealed by RH} & \multicolumn{2}{c}{Added by}\\
 & \multicolumn{2}{c}{earlier phases} & \multicolumn{2}{c}{when it decides} & \multicolumn{2}{c}{the probe}\\
Instance & Pushback 1 & Pushback 2 & Pushback 1 & Pushback 2 & Pushback 1 & Pushback 2\down\\\hline\up
Designed family, $\tau=0.30$ & 0.15 & 0.04 & 0.15 & 0.03 & 0.55 & 0.66\\
Designed family, $\tau=0.60$ & 0.05 & 0.01 & 0.05 & 0.01 & 0.84 & 0.89\\
Designed family, $\tau=0.90$ & 0.02 & 0.00 & 0.02 & 0.00 & 0.92 & 0.95\\
Newman1, $s=0.25$ & 0.69 & 0.75 & 0.65 & 0.53 & 0.00 & 0.01\\
Newman1, $s=0.75$ & 0.82 & 0.87 & 0.64 & 0.54 & 0.00 & 0.01\\
KD, $s=0.25$ & 0.58 & 0.58 & 0.56 & 0.48 & 0.06 & 0.00\\
KD, $s=0.75$ & 0.73 & 0.72 & 0.71 & 0.52 & 0.07 & 0.00\\
Newman1, pushback effect $0.3$ & 0.23 & 0.19 & 0.22 & 0.15 & 0.44 & 0.45\\
Newman1, pushback effect $0.6$ & 0.08 & 0.06 & 0.07 & 0.05 & 0.79 & 0.78\\
KD, pushback effect $0.3$ & 0.20 & 0.18 & 0.19 & 0.14 & 0.59 & 0.53\\
KD, pushback effect $0.6$ & 0.07 & 0.06 & 0.07 & 0.05 & 0.86 & 0.83\\
Newman1, rock-type effect $0.3$ & 0.86 & 0.91 & 0.80 & 0.76 & 0.00 & 0.00\\
Newman1, rock-type effect $0.6$ & 0.94 & 0.97 & 0.86 & 0.86 & 0.00 & 0.00\down\\\hline
\end{tabular}}
{The level of a pushback is the tonnage-weighted mean log-grade of its ore, excluding its first bench-phase, which is the probe. The first and last pairs of columns are computed from the covariance matrix of each instance, and the last pair is what the probe adds once the earlier phases are known. The middle pair conditions on the bench-phases that RH has started before the period in which it opens the pushback, or before its last period if it never does, averaged over the paths of Tables~\ref{tab:tau}, \ref{tab:sweep} and~\ref{tab:phase10}; since the field is Gaussian, the share depends only on the set of started bench-phases. Measured against that information, the probe adds what the last two columns show, to within $0.02$, except for the second pushback of KD, which RH opens on at most $1\%$ of the paths, where it adds $0.03$ and $0.06$.}
\end{table}

\paragraph{A pushback-specific effect on the real geometries.}
To separate the two explanations, we add to the two deposits, at the low prices and with the original field, an effect of the designed kind: a level $\tau Z_p$ that is shared by the ore of each outer pushback and is independent across pushbacks and of the spatial field, with the prior value of every composite held fixed. The geometry, the prices, the prior value of every phase, and the paths are those of Table~\ref{tab:minelib}; only the source of the uncertainty about the outer pushbacks changes. The rows of Table~\ref{tab:index} with a pushback effect show that the information about a pushback is then specific to it, as in the designed family.

Table~\ref{tab:phase10} shows that probing now pays on both deposits. With $\tau=0.3$ PRH improves on RH by $9.7\%$ on Newman1 and $4.3\%$ on KD, and with $\tau=0.6$ by $14.2\%$ and $11.3\%$. The four intervals exclude zero, but those of Newman1 are wide; on $500$ paths, of which these are the first $200$, its gains are $8.5\%$ ($3.1\%$ to $14.9\%$) and $18.1\%$ ($10.2\%$ to $29.3\%$). PRH closes $15\%$ and $24\%$ of the clairvoyant gap of RH on Newman1 and $38\%$ and $66\%$ on KD. The contrast with Table~\ref{tab:sweep} is the point of the experiment. At $s=0.75$ the clairvoyant earned more over the static plan ($22.1$ on Newman1 and $1.99$ on KD, against $13.7$ to $17.1$ and $0.81$ to $1.23$ here), and PRH added at most $2.2\%$ of that difference; here it adds between $10\%$ and $36\%$ of it. The amount of uncertainty about a pushback does not decide whether probing pays; how much of it only the pushback can resolve does.

\paragraph{An effect that the natural sequence reveals.}
The pushback-specific effect is aligned with the pushbacks by construction. The last two rows of Table~\ref{tab:phase10} attach an effect of the same kind to the three rock types of Newman1 instead: a level $\tau Z_r$ shared by the ore composites of rock type $r$, independent across rock types and of the spatial field, again with the prior value of every composite held fixed. The three rock types occur in the core and in both pushbacks, so mining the core reveals each level. Before running the policies we computed the index for these two cells, shown in the last rows of Table~\ref{tab:index}. The earlier phases explain $86\%$ to $97\%$ of the variance of the level of each pushback, more than without the effect, and the probe adds nothing, so the index predicts that probing does not pay, and it does not: PRH is within $0.3\%$ of RH in both cells, and both intervals contain zero. The value of information is as large as with the pushback-specific effect ($16.6$ and $22.9$ over the static plan, against $13.7$ and $17.1$), but re-planning captures it, gaining $88\%$ and $150\%$ over the static plan against $55\%$ and $83\%$ with the pushback-specific effect. An effect that is not aligned with the pushbacks but that the natural sequence reveals makes re-planning more valuable, not probing.

\begin{figure}[t]
\FIGURE
{\includegraphics[width=0.72\textwidth]{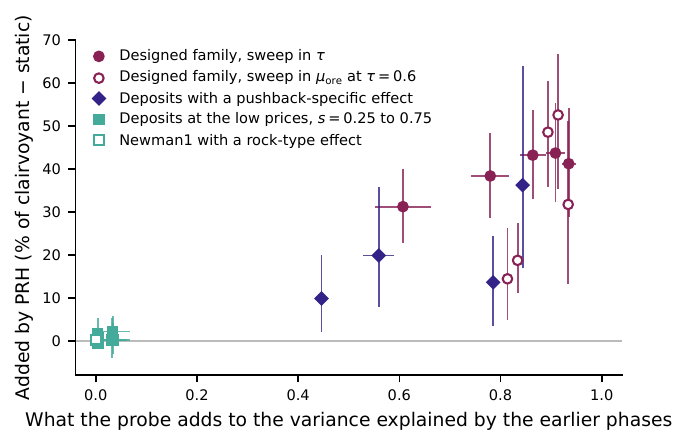}}
{Gain from probing against what the probe adds.\label{fig:dose}}
{Each point is a cell. Vertical axis: PRH $-$ RH as a share of the clairvoyant minus the static plan, with joint $95\%$ bootstrap intervals. Horizontal axis: the increase in the share of the variance of a pushback's grade level that is explained once its first bench-phase is added to the earlier phases, as in Table~\ref{tab:index}, averaged over the two outer pushbacks, with a bar between the two values. Cells: the value-preserving sweep in $\tau$ ($500$ paths, Table~\ref{tab:tau}); the sweep in $\mu_{\mathrm{ore}}$ at $\tau=0.6$ ($300$ or $500$ paths, Table~\ref{tab:muore}), whose cells share one index and are displaced horizontally for legibility; the deposits at the low prices with $s=0.25$, $0.5$, and $0.75$ ($200$ paths, Table~\ref{tab:sweep}); the deposits with a pushback-specific effect ($200$ paths, Table~\ref{tab:phase10}), from left to right Newman1 with $\tau=0.3$, KD with $0.3$, Newman1 with $0.6$, and KD with $0.6$; and Newman1 with the rock-type effect (the last two rows of the same table).}
\end{figure}

\paragraph{Gain against the index.}
Figure~\ref{fig:dose} puts these cells together and plots the share of the value of information that probing adds against what the probe adds to the variance explained by the earlier phases. The index separates the cells in which probing pays from those in which it does not. In the eight cells of the deposits without a pushback-specific effect, two of them with the rock-type effect, the index is below $0.1$ and probing adds between $-0.4\%$ and $2.2\%$ of the value of information, every interval containing zero; in the nine cells with an index above $0.4$ it adds between $10\%$ and $44\%$, every interval above zero. Within a family the gain grows with the index, from $31\%$ to $43\%$ in the designed family, where it levels off above an index of about $0.85$, and from $10\%$ to $14\%$ on Newman1 and from $20\%$ to $36\%$ on KD with the effect. Across families the index does not fix the size of the gain: at one and the same index, the cells of the sweep in $\mu_{\mathrm{ore}}$ range from $14\%$ to $53\%$, because the gain also depends on how marginal the pushbacks are at the prior, which is the wedge of Proposition~\ref{prop:wedge}. The index tells whether probing pays, and roughly how much within an instance; it does not replace running the policy.

\begin{table}[t]
\TABLE{MineLib deposits at the low prices with a pushback-specific effect of spread $\tau$ and, in the last two rows, Newman1 with an effect of spread $\tau$ attached to its rock types ($200$ paths, common with Table~\ref{tab:minelib}).\label{tab:phase10}}
{\small\begin{tabular}{@{}lrrrrcrcrr@{}}
\hline\up
 & & & & & & & Clairvoyant gap & \multicolumn{2}{c}{Suboptimality}\\
Deposit, $\tau$ & Static & RH & PRH & Clairv. & PRH $-$ RH & Relative & RH $\to$ PRH & RH $\le$ & PRH $\le$\down\\\hline\up
Newman1, 0 & 8.956 & 13.575 & 13.526 & 20.201 & $-0.049\pm0.038$ & $-0.4\%$ & $32.8\%\to33.0\%$ & $19.3\%$ & $19.5\%$\\
Newman1, 0.3 & 8.956 & 13.883 & 15.232 & 22.619 & $\phantom{-}1.349\pm0.622$ & $+9.7\%$ & $38.6\%\to32.7\%$ & $31.4\%$ & $24.9\%$\\
Newman1, 0.6 & 8.956 & 16.423 & 18.756 & 26.092 & $\phantom{-}2.333\pm0.926$ & $+14.2\%$ & $37.1\%\to28.1\%$ & $31.1\%$ & $21.9\%$\\
KD, 0 & 3.388 & 3.629 & 3.630 & 3.910 & $\phantom{-}0.001\pm0.012$ & $+0.0\%$ & $7.2\%\to7.1\%$ & $3.9\%$ & $3.9\%$\\
KD, 0.3 & 3.388 & 3.771 & 3.931 & 4.197 & $\phantom{-}0.161\pm0.053$ & $+4.3\%$ & $10.2\%\to6.3\%$ & $8.0\%$ & $4.2\%$\\
KD, 0.6 & 3.388 & 3.940 & 4.387 & 4.620 & $\phantom{-}0.447\pm0.140$ & $+11.3\%$ & $14.7\%\to5.0\%$ & $13.1\%$ & $3.7\%$\down\\\hline\up
Newman1, rock type 0.3 & 8.956 & 16.812 & 16.865 & 25.590 & $\phantom{-}0.053\pm0.085$ & $+0.3\%$ & $34.3\%\to34.1\%$ & -- & --\\
Newman1, rock type 0.6 & 8.956 & 22.363 & 22.421 & 31.900 & $\phantom{-}0.059\pm0.087$ & $+0.3\%$ & $29.9\%\to29.7\%$ & -- & --\down\\\hline
\end{tabular}}
{Values in units of $10^5$ (Newman1) and $10^7$ (KD); the rows with $\tau=0$ are the low-price rows of Table~\ref{tab:minelib}. ``Static'' is the exact expected value of the static plan, which the value-preserving effect leaves unchanged; the other values are that value plus the mean paired difference with the static plan. The joint bootstrap intervals of the relative gains are $[-1.0\%,0.1\%]$, $[2.1\%,21.3\%]$, $[3.6\%,27.8\%]$, $[-0.5\%,0.7\%]$, $[1.8\%,7.5\%]$, $[5.2\%,21.1\%]$, $[-0.6\%,1.4\%]$, and $[-0.4\%,1.1\%]$. The bootstrap intervals of PRH $-$ RH are $[-0.13,0.01]$, $[0.28,2.73]$, $[0.59,4.24]$, $[-0.02,0.03]$, $[0.07,0.28]$, $[0.22,0.77]$, $[-0.10,0.22]$, and $[-0.10,0.24]$. On the same paths, PRH $-$ RH grows from $\tau=0$ to $\tau=0.6$ by $2.38\pm0.93$ on Newman1 and by $0.45\pm0.14$ on KD. The clairvoyant gap of a policy is $(V^{\mathrm{PI}}-J)/V^{\mathrm{PI}}$. The last two columns bound $(V^\ast-J)/V^\ast$ with the certified gaps of start penalties fitted for each cell on $80$ training and $40$ validation paths and evaluated on these $200$ paths; at the $95\%$ level the bounds are $21.3\%$, $36.4\%$, $36.2\%$, $4.6\%$, $9.9\%$, and $18.5\%$ for RH and $21.5\%$, $28.4\%$, $25.2\%$, $4.6\%$, $4.9\%$, and $4.5\%$ for PRH. No certificate was fitted for the two rock-type cells.}
\end{table}

As in the designed family, the payoff of PRH over RH has the shape of an option. On more than half of the paths PRH starts an outer pushback that RH never starts and loses a little, the cost of the probe; on a few, the probe reveals a rich pushback that RH, reasoning from the earlier phases alone, has abandoned. The five best paths carry $60\%$ to $80\%$ of the gain, but without them the mean gain stays positive in all four cells, and pooling the two deposits, the one-sided $p$-value of a positive mean gain is $1.1\times10^{-4}$ at $\tau=0.3$ and $2.7\times10^{-5}$ at $\tau=0.6$.

The last two columns of Table~\ref{tab:phase10} certify the policies. On KD the effect barely moves the bound on PRH, $4.2\%$ and $3.7\%$ against $3.9\%$ without it, while the bound on RH rises to $8.0\%$ and $13.1\%$; with $\tau=0.6$ re-planning is between $10.2\%$ and $13.1\%$ below the optimal value ($5.5\%$ and $18.5\%$ at the $95\%$ level), and PRH recovers most of that loss. On Newman1 the penalties close only $23\%$ to $32\%$ of the clairvoyant gaps, and the bounds stay loose. Table~\ref{tab:effbase} shows that simpler rules that probe do as well as PRH in these cells. Blanket probing, which re-plans as RH does but starts in every period the accessible bench-phases of every pushback not yet opened, earns between nothing and $2\%$ more than PRH, significantly so only on KD with $\tau=0.6$ ($1.0\%$); the optimistic rolling horizon matches PRH on Newman1 and falls short of it by $3.6\%$ and $6.7\%$ on KD. Where pushbacks carry effects of their own, what matters is to open them early, and PRH arrives at this from the model. Blanket probing opens every pushback whether or not a probe can pay, yet it costs little where there is nothing to learn: without the effect it stays between $-2.9\%$ and $+1.3\%$ of RH, with minimum start fractions from $5\%$ to the whole bench-phase, and none of its losses is significant. On these deposits, then, a rule that knows where the pushbacks are and opens them all early is as good as PRH, which reaches the same values from the model alone. The designed family, in Table~\ref{tab:blanket}, shows where the rule falls short. PRH does better than it in eight of thirteen cells, by $1.3\%$ to $8.3\%$, and never significantly worse. Where the outer pushbacks are marginal at the prior, the rule recovers at least $74\%$ of the gain of PRH over RH; where the static plan already opens an outer pushback, it recovers at most $11\%$ of it, because opening pushbacks early then changes little and the probes that pay are of another kind. The gain of PRH also survives costlier probes: with a minimum start fraction of one half instead of $5\%$, the gain with $\tau=0.6$ is $10.4\%$ on KD and $8.8\%$ on Newman1, both with intervals that exclude zero.

Taken together, the experiments describe three regimes. When pushbacks are profitable at the prior there is nothing to learn, and any reasonable plan is near optimal. When they are marginal and the field is spatially continuous, learning is valuable but passive: re-planning captures about half or more of what any policy could capture, and probing has little to add. Probing pays when a marginal pushback carries an effect of its own, which the natural sequence does not reveal, and this holds on the real geometries as well as in the designed family, at the same prior values as in the second regime.

\subsection{The Fitted Penalties}\label{sec:penalties}

The share of the clairvoyant gap of RH that the start penalties close varies widely: $34\%$ to $54\%$ in the synthetic pits, about one half on the two deposits at the low prices with the original field, about one fifth when the long-range standard deviation is raised, and $6\%$ to $17\%$ in the designed family. This is a limitation of the family and not of the method. By Lemma~\ref{lem:undetect}, no start penalty gives a bound below the value of the best rule whose start periods are measurable with respect to the signals outside successor sets, and such a rule may still use all the signals for production after a start; on a finite grid of fractions, Proposition~\ref{prop:multipliers} shows that the best start penalty attains that value. PRH finds almost nothing to add in the cells where the bounds are widest, and Table~\ref{tab:index} shows that a probe would add little information there, which suggests that most of what remains between the bounds is looseness of the family. Small instances, on which the optimal value and the best bound of each family can be computed exactly, support this reading. In those of Section~\ref{sec:ec-exactstudy}, the features of Section~\ref{sec:setup} attain the best bound of the whole start family to within one point, and with $\eta=0.05$ the family closes $37\%$ to $97\%$ of $\VPI-V^\ast$. Charges that are affine in the fraction mined in the start period keep the relaxed problem a mixed-integer scheduling problem, and by Proposition~\ref{prop:unitchain} they make the family exact on chains in which one bench-phase starts per period, with the minimum fraction or in full; multiplying the same features by that fraction raises the share to $70\%$ to $100\%$. At scale the gain is small. On the same instances the penalty generated by the static value function, which pairs with lookahead in Theorem~\ref{thm:pair} and does not keep the relaxed problem a scheduling problem, closes $89\%$ to $100\%$ of the gap with no weights to fit. On the three cells of Table~\ref{tab:certdesigned}, Table~\ref{tab:frac} shows that these terms close three to five more points of the clairvoyant gap of RH, short of the rule that we had fixed before the run, at least ten more points in two of the three cells, so the other tables use the start terms alone. On larger pits, what the start family leaves unpriced appears to lie mostly in production after the start, which none of our terms price.

The fitted weights follow the regularities that the theory predicts, the penalty has zero mean along RH in every test we ran, and fitting on the pathwise gap rather than on the bound itself matters; Section~\ref{sec:ec-regularities} gives the evidence. On the deposits RH takes under one second per path and PRH $10$ to $30$ seconds, the upper end on KD with the pushback-specific effect; fitting a certificate takes $15$ to $42$ minutes per cell there, and between $20$ and $100$ minutes in the synthetic pits.

\section{Conclusions}\label{sec:conclusions}

We studied scheduling problems in which starting an item reveals a signal that is informative about other items, with open-pit mining as the leading application. Under precedence, what a policy cannot have seen is described by a few start indicators, so penalties that are centered given the signals outside a successor set are valid for every policy and every dependence structure. The resulting bounds are computed with the tools of deterministic scheduling, they are multipliers of explicit measurability requirements, and we know conditions under which they are exact. The same objects explain what re-planning does and does not do: it uses the information that arrives and never pays for information, and the premium it ignores is bounded by what a decision reveals beyond what has been observed.

For a planner, the findings translate into three statements. First, in pits whose pushbacks are profitable at current prices, a re-optimized plan is near optimal and can be certified as such; in our two deposits the perfect-information benchmark already shows it, and the penalties tighten the certificate only slightly. Second, when outer pushbacks are marginal and the geology is spatially continuous, adaptivity is worth a great deal, and re-planning captures about half or more of what any policy could capture, because mining the inner phases is informative about the outer ones; the certificates show it to be near optimal on KD, but on Newman1 they still allow a loss of about a fifth. Third, deliberate probing, such as stripping part of a cap earlier than any plan would or drilling it, is worth considering when the value of a marginal pushback hinges on something that only that pushback can reveal, such as a geological domain of its own. Probing then improves on re-planning by $12\%$ to $31\%$ in our designed instances, and by $4\%$ to $18\%$ on the two deposits once we add such an effect to them; there, a rule that simply opens every pushback early does as well as our probing policy, and it costs little even where there is nothing to learn, with probes up to a whole bench-phase. On these deposits the analysis explains where the gain comes from rather than finding a better probe. The probing policy is needed when the information that pays does not come from opening a pushback, as in the designed instances in which the static plan already opens one; there the simple rule recovers little of its gain. What a probe adds to the variance explained by the phases mined before it is a simple diagnostic, computable from the geostatistical model, for telling the cases in which probing pays from those in which re-planning is enough.

The study has limits that should be kept in mind. Grades are Gaussian in logarithms and the geological model is stylized, and the effect that makes probing pay on the real geometries is one that we add, aligned with the pushbacks, while an effect attached to rock types that the core also contains leaves nothing to probe; bench-phases are learned in full when they start, with a minimum start fraction standing in for the cost of a probe, although the gain of probing survives a minimum of one half; and blocks are aggregated into composites, with a single capacity per period, in the real geometries. The start penalties that keep the relaxed problem tractable close about half of the clairvoyant gap at moderate uncertainty and about a fifth at high uncertainty, so the certificates are tight where re-planning is nearly optimal and loose where much value is at stake. The guarantee of the probing policy is for exact scores and is relative to the static plan, and the policy we implement estimates its scores by simulation.

Several directions are open. On the dual side, the most useful would be structure-preserving penalties that also price production after a start; terms that are affine in the fraction mined at a start are exact on chains with one start per period and two start fractions, and they close most of the remaining gap on the other small instances, but only three to five more points of the clairvoyant gap on the designed family. A computable version of the lateral gap and hardness results for distributions in product form are also open. On the primal side, a probing policy with a dual certificate of its own, in the way that one-step lookahead is certified by the penalty generated from the same function, would close the loop between the two halves of the paper; the duality-driven scheme of \citet{chen2024}, which improves dual value functions iteratively and extracts a policy from the last one, points in that direction. The model also extends to other problems in which acting on an item is the only way to observe it, and it would be interesting to see which of them have a natural sequence that makes probing unnecessary.

\section*{Code and Data Disclosure}
The code that generates the instances, runs the policies, and fits the certificates, the notebooks used for the runs, the per-path result files, and the scripts that produce every table and figure from those files will be placed in a public repository with a README; until then they are available from the authors upon request. The two deposits are the Newman1 and KD instances of the public MineLib library \citep{espinoza2013minelib}; the designed family and the synthetic pits are generated by the code. Integer programs were solved with Gurobi, which requires a license, and linear programs with HiGHS.

\bibliographystyle{plainnat}
\bibliography{refs_paper}

\ECSwitch

\ECHead{E-Companion: Proofs, Additional Results, and Details of the Computational Study}

\section{Notation}\label{sec:ec-notation}

Tables~\ref{tab:notation1} and~\ref{tab:notation2} collect the notation of the paper.

\begin{table}[h]
\TABLE{Notation: model and duality.\label{tab:notation1}}
{\small\begin{tabular}{@{}lp{0.74\textwidth}@{}}
\hline\up
Symbol & Meaning\down\\\hline\up
$\C$, $\Pred(c)$, $\R(c)$ & items; immediate predecessors of $c$; $c$ and all its successors (principal filter)\\
$G_c$, $Y$, $G_B$, $G_{-A}$ & signal of item $c$; all signals; signals of the items in $B$; signals outside $A$\\
$x_t$, $\cD_t(x_{t-1})$, $d$, $\X$ & state after period $t$; feasible states; schedule $(x_1,\dots,x_T)$; set of schedules\\
$S(x)$, $S_t(d)$, $N_t(d)$ & items started in state $x$; by the end of period $t$; in period $t$\\
$z_{ct}$, $\Delta z_{ct}$ & start indicator $\ind\{c\in S_t(d)\}$; its increment\\
$r_t$, $r(d,y)$, $\bar R$ & reward of period $t$; reward of a schedule; integrable envelope\\
$\pi$, $\Pi$, $d^\pi$, $\F^\pi_t$ & policy; admissible policies; schedule generated by $\pi$; information of $\pi$ after period $t$\\
$J(\pi)$, $V^\ast$, $\Vstat$, $\VPI$ & value of a policy; optimal, static, and perfect-information values\\
$V_c$, $w_{ct}$, $\delta_t$ & value of item $c$; completed fraction; discount factor (linear case)\\
$q_c$, $K_t$, $\eta$, $\B_c$ & tonnage; capacity; minimum start fraction; blocks of bench-phase $c$ (mine)\\
$\Phi$, $U(\Phi)$ & penalty; dual bound $\E[\sup_d\{r-\Phi\}]$\\
$\cE_Bf$ & conditional expectation of $f(d,Y)$ given $G_B$, with the schedule held fixed\\
$\cN_t(B)$, $\cN(B)$ & functions of $(d_{1:t},y)$, or of $y$, that are centered given $G_B$\\
$\Lgen$, $\Lpr$, $\Lown$, $\Lst$, $\Lx$ & general, principal, own-start, start, and cross-start families of penalties\\
$\Lfr$ & start family with terms affine in the fraction mined at the start (Section~\ref{sec:ec-chain})\\
$Q_t$, $\cV_t$, $F_t$, $\Phi^\ast$ & state--decision values; optimal value functions; $r_t+\cV_{t+1}$; ideal penalty\\
$\mu$, $v(\mu)$, $\cM^{\cdot}$ & anticipative rule; its value; classes of rules dual to the families\\
$\psi_{ck}$, $\theta$, $\Phi_\theta$, $U(\theta)$ & centered features; weights; start penalty; its bound\\
$\varepsilon_{cc'}$ & innovation $V_{c'}-\E[V_{c'}\mid G_{\C\setminus\R(c)}]$\\
$g_{tc}$, $\varepsilon^{\mathrm{own}}_{tc}$, $\Lambda_{tc}$ & reward-to-go after $c$ is revealed; own innovation; lateral term\down\\\hline
\end{tabular}}
{}
\end{table}

\begin{table}[h]
\TABLE{Notation: policies and computational study.\label{tab:notation2}}
{\small\begin{tabular}{@{}lp{0.74\textwidth}@{}}
\hline\up
Symbol & Meaning\down\\\hline\up
$m(S,y)$ & conditional means of the item values given the signals of $S$\\
$W_t(x;v)$, $\Wbar_t$ & value of the deterministic continuation problem with values $v$; the same at the current means\\
$\bar r_t$, $b_t$ & conditional expected reward of period $t$; information premium of a decision\\
$\pi^{\RH}$, $\pi^{\LA}$, PRH & rolling horizon; one-step lookahead; probing rolling horizon (Algorithm~\ref{alg:prh})\\
$\Bop$, $\Phi^f$, $R^f$ & one-step operator; penalty generated by $f$; residual of a subsolution\\
$V^{(\ell)}$ & value of the best policy that adapts for $\ell$ periods and then commits\\
$I_t(x_t;S^\circ)$, $\Upsilon_t(x_t;S^\circ)$ & incremental information of a decision beyond $S^\circ$; value of $x_t$ followed by one re-plan with $S^\circ$\\
$\varsigma_t(p)$ & score of a probe\\
$M_c$, $\bar V_c$, $e(c)$ & $\E[V_c\mid G_{\C\setminus\R(c)}]$; $\E V_c$; earliest start period of $c$\\
$\Psi(m,s)$, $\Ncdf$, $\phi$ & $\E[(m+sZ)^+]$; standard normal distribution function and density\\
$g(\theta,y)$ & pathwise gap of a benchmark policy\\
$\mu_{\mathrm{ore}}$, $\tau$, $s$ & mean log-grade of the ore and pushback-specific spread (designed family); long-range standard deviation (MineLib)\\
$n_1$, $n_2$, $\gamma$, $\lambda$ & screening and confirmation samples and gate of PRH; bonus of the optimistic rolling horizon\down\\\hline
\end{tabular}}
{}
\end{table}

\section{Which Property Each Result Uses}\label{sec:ec-scope}

The results of Sections~\ref{sec:duality} and~\ref{sec:structure} are stated for the general model of Section~\ref{sec:general}. They use its four properties as follows. Under (G2) and (G3): Lemma~\ref{lem:blind}, Theorem~\ref{thm:filter}, with the indicator $\ind\{S_{t-1}(d)\cap A=\emptyset\}$ for an arbitrary set $A$, Corollary~\ref{cor:nobias}, Theorem~\ref{thm:strongcont}, inequality~\eqref{eq:approx}, Proposition~\ref{prop:multipliers} and Theorem~\ref{thm:pair}; where these results refer to the family $\Lgen$, it is then indexed by arbitrary sets $A$ instead of filters. Under (G1) in addition: identity~\eqref{eq:indicator}, so that the penalty attached to a principal filter is switched on by a single start indicator. Under (G1)--(G4): Lemma~\ref{lem:decomp}, Theorem~\ref{thm:exact}(a) and Theorem~\ref{thm:gap}; and Theorem~\ref{thm:exact}(b) if the set of states is finite.

The reasons are these. The blind lemma compares the histories that a policy generates on two signal vectors that agree outside $A$. It needs that a history consists of past decisions and of the signals of started items, which is (G2), and that the policy remains feasible when it is fed the modified vector, which is (G3). Theorem~\ref{thm:filter} and Corollary~\ref{cor:nobias} follow from the lemma by disintegration of the law of $Y$. The dynamic program and the telescoping argument of the strong duality theorem use (G3) once more, since the next state is chosen and not drawn. Identity~\eqref{eq:indicator} uses only that started sets are closed. In Lemma~\ref{lem:decomp}, closure gives $\Pred(c)\subseteq S^{c-}_t$ and $S^{c-}_t\cap\R(c)=\emptyset$, and (G4) gives that $F_t$ depends on $y$ only through $y_{S_t}$; Theorems~\ref{thm:exact}(a) and~\ref{thm:gap} build on that lemma. The proof of Theorem~\ref{thm:exact}(b) approximates one function for each pair of consecutive states, and therefore needs finitely many states.

Two groups of results are specific to the linear case or to the mine. Corollary~\ref{cor:start} is a statement about the deterministic problem: it is useful whenever the start indicators are variables of a tractable deterministic formulation. Section~\ref{sec:policies} uses the linear form of the reward, and Propositions~\ref{prop:adaptivity}, \ref{prop:wedge}, \ref{prop:forfeit} and~\ref{prop:core}, as well as the complexity results of Section~\ref{sec:complexity}, are stated for the mine. Theorem~\ref{thm:filter} does not involve the feasible sets and extends to feasible sets that depend on the signals already revealed; we have not examined the other results in that case.

\section{Proofs and Additional Results for Section~\ref{sec:duality}}\label{sec:ec-duality}

\subsection{Conditional Expectations and Centered Functions}\label{sec:ec-prelim}

Throughout, $Y$ takes values in the product $\mathcal{Y}$ of the signal spaces. A policy is a sequence of Borel maps $\pi_t$ from histories to decisions, and it is admissible if the schedule it generates lies in $\X$ for every realization of $Y$. Changing a policy on a null set of histories does not change its value. A randomized policy may also depend on a random element $\xi$ that is independent of $Y$.

Decisions in our penalties are functions of the signals, so conditional expectations have to be handled through kernels. For $B\subseteq\C$ let $\kappa'_B$ be a regular conditional distribution of $G_{-B}$ given $G_B$, and let $\kappa_B(y_B,\cdot)=\delta_{y_B}\otimes\kappa'_B(y_B,\cdot)$, which is a conditional distribution of $Y$ given $G_B=y_B$ that is concentrated on vectors whose $B$-coordinates equal $y_B$. For a jointly measurable $f:\X\times\mathcal{Y}\to\mathbb{R}$ we set
\[
(\cE_Bf)(d,y)=\int f(d,y')\,\kappa_B(y_B,dy')
\]
when the integral is finite, and $(\cE_Bf)(d,y)=0$ otherwise. For each fixed $d$, $(\cE_Bf)(d,Y)$ is a version of $\E[f(d,Y)\mid G_B]$; it depends on $y$ only through $y_B$; and $\cE_\emptyset f=\E f(d,Y)$, $\cE_{\C}f=f$. Conditional distributions are almost surely unique and the Borel $\sigma$-field is countably generated, so there is a $\mathbb{P}$-null set outside of which the composition identity $\int\kappa_{B'}(y'_{B'},\cdot)\,\kappa_B(y_B,dy')=\kappa_B(y_B,\cdot)$ holds as an identity of measures for all $B\subseteq B'$. Consequently, for every integrable envelope $\bar f$ there is a null set outside of which $\cE_B\cE_{B'}f=\cE_Bf$ for all $B\subseteq B'$ and all $f$ with $\sup_d|f(d,\cdot)|\le\bar f$.

\begin{definition}\label{def:centered}
For $t\in\T$ and $B\subseteq\C$, $\cN_t(B)$ is the set of jointly measurable functions $\varepsilon:\X\times\mathcal{Y}\to\mathbb{R}$ that depend on $d$ only through $d_{1:t}$, satisfy $\sup_{d}|\varepsilon(d,y)|\le\bar\varepsilon(y)$ for some $\bar\varepsilon$ with $\E\bar\varepsilon(Y)<\infty$, and satisfy $(\cE_B\varepsilon)(d,y)=0$ for every $d$ and every $y$ outside a null set that does not depend on $d$. We write $\cN(B)$ for the functions in $\cN_t(B)$ that do not depend on $d$.
\end{definition}

Two facts are used repeatedly. If $f$ depends on $d$ only through $d_{1:t}$ and has an integrable envelope, then $f-\cE_Bf\in\cN_t(B)$. And $\cN_t(B')\subseteq\cN_t(B)$ whenever $B\subseteq B'$, by the tower property. A further remark on \eqref{eq:indicator}: replacing a set $A$ by the filter $\langle A\rangle=\bigcup_{a\in A}\R(a)$ that it generates leaves the indicator unchanged under (G1) and enlarges the set of centered functions, since $\cN_t(\C\setminus A)\subseteq\cN_t(\C\setminus\langle A\rangle)$; this is why \eqref{eq:genpen} is indexed by filters. In the principal family \eqref{eq:filterpen}, a bounded factor that depends on $d_{1:t}$ and on the signals outside $\R(c)$ can always be absorbed into $\varepsilon_{tc}$.

\subsection{Filter Penalties and the Information of a Policy}\label{sec:ec-filter}

\begin{proof}{Proof of Theorem~\ref{thm:filter}.}
Fix $t$, $A$ and a deterministic $\pi$, let $E$ and $\tilde d_{1:t}$ be as in Lemma~\ref{lem:blind}, and write $\tilde D=\tilde d(Y_{-A})$. On $E$ we have $\varepsilon_{tA}(d^\pi(Y),Y)=\varepsilon_{tA}(\tilde D,Y)$, which is integrable because of the envelope. Disintegrating the law of $Y$ with respect to $G_{-A}$ gives
\begin{align*}
&\E\bigl[\ind_E\,\varepsilon_{tA}(\tilde D,Y)\bigr]\\
&\qquad=\E\bigl[\ind_E\,(\cE_{\C\setminus A}\,\varepsilon_{tA})(\tilde D,Y)\bigr],
\end{align*}
because $\kappa_{\C\setminus A}(y_{-A},\cdot)$ leaves the coordinates $y_{-A}$, and hence $\tilde d(y_{-A})$ and $\ind_E$, fixed. The right-hand side vanishes: $(\cE_{\C\setminus A}\varepsilon_{tA})(d,y)=0$ for all $d$ outside a null set of $y$ that does not depend on $d$, so we may substitute $d=\tilde d(y_{-A})$. Summing over $t$ and $A$ proves the claim for deterministic policies. A randomized policy is a deterministic admissible policy for each value of $\xi$; since $\xi$ is independent of $Y$, the claim follows by conditioning on $\xi$ and Fubini's theorem. \Halmos
\end{proof}

\begin{proof}{Proof of Corollary~\ref{cor:nobias}.}
The right-hand side is a function of $d^\pi_{1:t}$ and of the observed signals, hence $\F^\pi_{t-1}$-measurable. Let $H$ be a bounded function of the history $h_{t-1}$ and let $S\subseteq\C$. By Lemma~\ref{lem:blind} with $A=\C\setminus S$, on $\{S_{t-1}(d^\pi)=S\}$ the history is a function of $Y_S$, so $\ind\{S_{t-1}(d^\pi)=S\}H=\ind\{S_{t-1}(d^\pi)\cap A=\emptyset\}\tilde H(Y_S)$ for a bounded measurable $\tilde H$. The function $\varepsilon(d,y)=\tilde H(y_S)\ind\{S_{t-1}(d)=S\}(f-\cE_Sf)(d,y)$ belongs to $\cN_t(S)$, and Theorem~\ref{thm:filter} gives $\E[\ind\{S_{t-1}(d^\pi)=S\}H\,(f-\cE_Sf)(d^\pi,Y)]=0$. Summing over $S$ proves the claim. \Halmos
\end{proof}

\subsection{The Dynamic Program and Strong Duality}\label{sec:ec-dp}

We first fix an envelope. Let $h_{T+1}=0$ and, for $t=T,\dots,1$, let $h_t(y)=\max_S\int(\bar R+h_{t+1})(y')\,\kappa_S(y_S,dy')$, where the maximum is over the closed sets. Each $h_t$ is integrable, and so is $H=\bar R+\sum_th_t$. For a closed set $S$ let $\Omega_S$ be the set of vectors $y$ such that $H$ is integrable with respect to $\kappa_S(y_S,\cdot)$; it has probability one and is determined by $y_S$. In this subsection, $(\cE_Sf)(d,y)$ is set to zero for $y\notin\Omega_S$ whenever $|f|\le H$. With this convention, $Q_t$ and $\cV_t$ are defined by \eqref{eq:Q} and \eqref{eq:bellman}.

\begin{lemma}\label{lem:dpcont}
For every $t$ the following hold.
\begin{itemize}
\item[(i)] $Q_t$ and $\cV_t$ are jointly Borel measurable, they depend on $y$ only through $y_{S(x_{t-1})}$, and $|\cV_t(x_{t-1},y)|\le h_t(y)$.
\item[(ii)] For every $y$, $Q_t(\cdot,\cdot,y)$ is upper semicontinuous on the graph of $\cD_t$, $\cV_t(\cdot,y)$ is upper semicontinuous, and the supremum in \eqref{eq:bellman} is attained.
\item[(iii)] There is a Borel map $x^\ast_t(x_{t-1},y)\in\cD_t(x_{t-1})$ that attains the supremum and depends on $y$ only through $y_{S(x_{t-1})}$. The policy $\pi^\ast$ that applies these maps is admissible and optimal, and $\cV_1(x_0,\cdot)=V^\ast$.
\end{itemize}
\end{lemma}

\begin{proof}{Proof.}
We argue by backward induction; the claims are trivial for $t=T+1$. Suppose they hold for $t+1$ and fix a closed set $S$. Because $S(\cdot)$ is locally constant, the states with $S(x_{t-1})=S$ form a closed set, and it suffices to consider them. The integrand $f=r_t+\cV_{t+1}$ in \eqref{eq:Q} is jointly Borel, satisfies $|f|\le\bar R+h_{t+1}\le H$, and for every $y'$ it is upper semicontinuous in $(x_{t-1},x_t)$. Hence $Q_t$ is jointly Borel, depends on $y$ through $y_S$, and satisfies $|Q_t|\le h_t$. For $y\in\Omega_S$ the integrand is dominated by a function that is integrable with respect to $\kappa_S(y_S,\cdot)$, and the reverse Fatou lemma shows that $Q_t(\cdot,\cdot,y)$ is upper semicontinuous; for $y\notin\Omega_S$ it vanishes. Since $\cD_t(x_{t-1})$ is compact, the supremum in \eqref{eq:bellman} is attained and $|\cV_t|\le h_t$. Let $x^n_{t-1}\to x_{t-1}$ with $S(x^n_{t-1})=S$, and let $x^n_t$ be maximizers. Along a subsequence that realizes the upper limit of $\cV_t(x^n_{t-1},y)$ and along which $x^n_t$ converges, the limit $x_t$ belongs to $\cD_t(x_{t-1})$ because the graph is closed, and
\begin{align*}
&\limsup_n\cV_t(x^n_{t-1},y)\\
&\qquad=\limsup_nQ_t(x^n_{t-1},x^n_t,y)\\
&\qquad\le Q_t(x_{t-1},x_t,y)\le \cV_t(x_{t-1},y).
\end{align*}
This proves (ii). For (i) and (iii), regard $Q_t$ as a Borel function on the closed set of triples $(x_{t-1},y_S,x_t)$ with $S(x_{t-1})=S$ and $x_t\in\cD_t(x_{t-1})$. Its sections in $x_t$ are upper semicontinuous on compact sets, so the supremum over $x_t$ is a Borel function of $(x_{t-1},y_S)$ and is attained by a Borel selector \citep[Corollary~1]{brownpurves1973}; see also \citet{rieder1978}. There are finitely many closed sets $S$, which gives the measurability of $\cV_t$ and the maps $x^\ast_t$.

Let $\pi$ be an admissible policy with states $x^\pi_t$. The function $r_t+\cV_{t+1}$ is jointly measurable, depends on the schedule through $d_{1:t}$ and has the envelope $H$, so Corollary~\ref{cor:nobias} gives $\E[r_t+\cV_{t+1}(x^\pi_t,Y)\mid\F^\pi_{t-1}]=Q_t(x^\pi_{t-1},x^\pi_t,Y)\le \cV_t(x^\pi_{t-1},Y)$ almost surely, with equality for $\pi^\ast$. By backward induction, the expected reward of $\pi$ from period $t$ on, given $\F^\pi_{t-1}$, is at most $\cV_t(x^\pi_{t-1},Y)$, with equality for $\pi^\ast$. Hence $J(\pi)\le \cV_1(x_0,\cdot)=J(\pi^\ast)$. \Halmos
\end{proof}

\begin{proof}{Proof of Theorem~\ref{thm:strongcont}.}
By Lemma~\ref{lem:dpcont}, the function $F_t$ is jointly Borel, depends on $d$ through $d_{1:t}$ and has the envelope $H$. For a closed set $S\ne\C$ let $A=\C\setminus S$, which is a filter, and $\varepsilon_{tA}(d,y)=\ind\{S_{t-1}(d)=S\}(F_t-\cE_SF_t)(d,y)$. This function is centered given $G_S$ for every $d$ and every $y\in\Omega_S$, because $\kappa_S(y_S,\cdot)$ is concentrated on vectors with the same coordinates in $S$ and $(\cE_SF_t)(d,\cdot)$ depends on those coordinates only; hence $\varepsilon_{tA}\in\cN_t(S)$. Since $\ind\{S_{t-1}(d)\cap A=\emptyset\}\ind\{S_{t-1}(d)=S\}=\ind\{S_{t-1}(d)=S\}$, and since $F_t-\cE_{\C}F_t=0$ when every item has been started, $\Phi^\ast$ is of the form \eqref{eq:genpen}. Next, $r_t-(F_t-\cE_{S_{t-1}}F_t)=Q_t(x_{t-1},x_t,y)-\cV_{t+1}(x_t,y)$, and $Q_t(x_{t-1},x_t,y)\le\cV_t(x_{t-1},y)$ by \eqref{eq:bellman}. Summing over $t$,
\begin{align*}
r-\Phi^\ast&\le\sum_{t\in\T}\bigl[\cV_t(x_{t-1},y)-\cV_{t+1}(x_t,y)\bigr]\\
&=\cV_1(x_0,y)=V^\ast
\end{align*}
for every $y$ in the intersection of the sets $\Omega_S$ and every schedule, with equality when every $x_t$ attains the supremum in \eqref{eq:bellman}, which is the case along $\pi^\ast$. Therefore $U(\Phi^\ast)\le V^\ast$, and weak duality (Proposition~\ref{prop:weak} and Theorem~\ref{thm:filter}) gives $U(\Phi)\ge V^\ast$ for every $\Phi\in\Lgen$. \Halmos
\end{proof}

\begin{remark}[The relaxed value is measurable]\label{rem:measurable}
For a jointly measurable penalty, $y\mapsto\sup_{d\in\X}\{r(d,y)-\Phi(d,y)\}$ is the supremum of a jointly Borel function over a compact set. Such a function is universally measurable \citep[Proposition~7.47]{bertsekasshreve1978}, so $U(\Phi)$ is well defined as an integral with respect to the completion of the law of $Y$, and weak duality is unaffected. For start and cross-start penalties the relaxed objective is continuous in the fractions and the question does not arise.
\end{remark}

In the mine, strong duality does not need a grid of production levels, and a grid should not be read as an approximation device either. The value functions jump when a bench-phase is completed, and the fractions that allow a bench-phase to be completed in a given period are dictated by the capacities. The value under a fine grid therefore need not converge to the value with continuous fractions unless the grid contains those fractions.

\subsection{Undetectable Rules and the Proof of Proposition~\ref{prop:multipliers}}\label{sec:ec-multipliers}

\begin{lemma}[Undetectable rules]\label{lem:undetect}
Let $\Phi(d,y)=\sum_{j=1}^J\ind_{H_j}(d)\,e_j(y)$, where the $H_j$ are measurable sets of schedules and $e_j\in\cN(B_j)$ for sets $B_j\subseteq\C$. If $\mu$ is an anticipative rule such that $\mu_Y(H_j)$ is almost surely equal to a function of $G_{B_j}$ for every $j$, then $\E\int\Phi(d,Y)\,\mu_Y(dd)=0$ and $v(\mu)\le U(\Phi)$.
\end{lemma}

\begin{proof}{Proof.}
Since $\mu_Y(H_j)$ is bounded and measurable with respect to $G_{B_j}$, $\E[\mu_Y(H_j)\,e_j(Y)]=\E[\mu_Y(H_j)\,\E[e_j(Y)\mid G_{B_j}]]=0$. Summing over $j$ gives the first claim, and then $v(\mu)=\E\int(r-\Phi)(d,Y)\,\mu_Y(dd)\le\E[\sup_{d\in\X}(r-\Phi)(d,Y)]=U(\Phi)$. \Halmos
\end{proof}

The lemma does not require a finite set of schedules. Under Assumption~\ref{ass:grid} its inequality is tight, which is the content of Proposition~\ref{prop:multipliers}.

When $\X$ is finite, $\cM^{\mathrm{gen}}$ is the set of randomized nonanticipative policies. A randomized policy chooses $d_t$ with a probability that depends on the prefix $\hat d_{1:t-1}$ and on the signals observed along it, so the probability that it produces a prefix $\hat d_{1:t}$ is a product of functions of $G_{S_{t-1}(\hat d)}$, and the policy belongs to $\cM^{\mathrm{gen}}$. Conversely, given $\mu\in\cM^{\mathrm{gen}}$, let a policy that has produced $\hat d_{1:t-1}$ choose $\hat d_t$ with probability $\mu_Y(H(\hat d_{1:t}))/\mu_Y(H(\hat d_{1:t-1}))$, and a fixed feasible continuation when the denominator vanishes. The numerator is a function of $G_{S_{t-1}(\hat d)}$ and the denominator of $G_{S_{t-2}(\hat d)}$, with $S_{t-2}(\hat d)\subseteq S_{t-1}(\hat d)$, so the policy uses only what it has observed; the probabilities telescope, so it produces each schedule $d$ with probability $\mu_Y(\{d\})$ almost surely, and it induces the same joint law of schedule and signals as $\mu$.

\begin{proof}{Proof of Proposition~\ref{prop:multipliers}.}
\emph{The families as spaces of multipliers.} For a function $a$ on $\X$ and a rule $\mu$ write $\mu_y(a)=\sum_{d\in\X}a(d)\,\mu_y(d)$, so that $\mu_y(\ind_H)=\mu_y(H)$. With finitely many schedules, each of the four families consists, up to modifications on null sets of signal vectors, of the penalties
\begin{equation}\label{eq:multform}
\Phi_e(d,y)=\sum_{j=1}^{J}a_j(d)\,e_j(y),
\end{equation}
where the functions $a_j$ on $\X$ and the sets $B_j\subseteq\C$ are fixed and $e=(e_1,\dots,e_J)$ ranges over $E=E_1\times\dots\times E_J$, with $E_j=\cN(B_j)$. For $\Lst$ the index is $j=(t,c)$, with $a_j=\ind_{H_{tc}}$ and $B_j=\C\setminus\R(c)$. For $\Lown$ and $\Lpr$ it is $j=(t,c,\hat d_{1:t})$, where the prefix ranges over those named in the definitions of $\cM^{\mathrm{own}}$ and $\cM^{\mathrm{pr}}$, with $a_j=\ind_{H(\hat d_{1:t})}$ and $B_j=\C\setminus\R(c)$, because a function of $(d_{1:t},y)$ is a sum of products of indicators of prefixes and functions of $y$. For $\Lgen$ it is $j=(t,\hat d_{1:t})$, with $a_j=\ind_{H(\hat d_{1:t})}$ and $B_j=S_{t-1}(\hat d)$: the terms of \eqref{eq:genpen} that are active on a prefix are centered given $G_{\C\setminus A}$ for filters $A$ disjoint from $S_{t-1}(\hat d)$, each of these spaces is contained in $\cN(S_{t-1}(\hat d))$, and $\cN(S_{t-1}(\hat d))$ itself is obtained for $A=\C\setminus S_{t-1}(\hat d)$, which is a filter because started sets are closed, by letting $\varepsilon_{tA}$ vanish on the prefixes whose started set is a proper subset of $S_{t-1}(\hat d)$; when $S_{t-1}(\hat d)=\C$ there is no such filter, and $\cN(\C)$ contains only functions that vanish almost surely. In each case the class $\cM$ paired with the family is the set of rules such that $\mu_Y(a_j)$ is a function of $G_{B_j}$ for every $j$.

\emph{The Lagrangian.} Let $\cM^{0}$ be the set of all anticipative rules, two rules being identified if they agree for almost every $y$. For $\mu\in\cM^{0}$ and $e\in E$ let
\begin{align*}
\Xi(\mu,e)&=\E\Bigl[\sum_{d\in\X}\mu_Y(d)\,(r-\Phi_e)(d,Y)\Bigr]\\
&=v(\mu)-\sum_{j=1}^{J}\E\bigl[\mu_Y(a_j)\,e_j(Y)\bigr],
\end{align*}
which is finite because $\X$ is finite and the rewards and the functions $e_j$ are integrable. For every $e\in E$,
\begin{equation}\label{eq:Umax}
U(\Phi_e)=\max_{\mu\in\cM^{0}}\Xi(\mu,e),
\end{equation}
because $\sum_d\mu_y(d)\,(r-\Phi_e)(d,y)\le\max_{d\in\X}(r-\Phi_e)(d,y)$ for every rule, with equality for the rule that puts mass one on the first maximizer in a fixed enumeration of $\X$, which is a measurable function of $y$.

\emph{Minimax.} A rule is a measurable map from signal vectors to the unit simplex of $\mathbb{R}^{\X}$, so $\cM^{0}$ is a convex subset of the unit ball of $L^\infty(\mathbb{P}_Y;\mathbb{R}^{\X})$, the dual of $L^1(\mathbb{P}_Y;\mathbb{R}^{\X})$, where $\mathbb{P}_Y$ is the law of $Y$. It is closed in the weak-star topology, because it is defined by the conditions $\E[h(Y)\,\mu_Y(d)]\ge0$ and $\E[h(Y)\,(\sum_{d'}\mu_Y(d')-1)]=0$ for $d\in\X$ and integrable $h\ge0$, and it is therefore weak-star compact by the Banach--Alaoglu theorem. For fixed $e$, the function $\Xi(\cdot,e)$ is affine and weak-star continuous on $\cM^{0}$, because $(r-\Phi_e)(d,\cdot)$ is integrable for each $d$. For fixed $\mu$, the function $\Xi(\mu,\cdot)$ is affine on the linear space $E$ and continuous for the $L^1$ norm, because the functions $\mu_Y(a_j)$ are bounded. The minimax theorem of \citet{sion1958} applies to two convex sets, one of which is compact, and to a function that is quasi-concave and upper semicontinuous in the variable of the supremum and quasi-convex and lower semicontinuous in the variable of the infimum. With the supremum taken over $\cM^{0}$ it gives
\begin{equation}\label{eq:minimax}
\inf_{e\in E}\,\max_{\mu\in\cM^{0}}\Xi(\mu,e)=\max_{\mu\in\cM^{0}}\,\inf_{e\in E}\Xi(\mu,e),
\end{equation}
where the maximum on the right is attained because $\mu\mapsto\inf_{e}\Xi(\mu,e)$ is an infimum of weak-star continuous functions, hence upper semicontinuous, on a compact set.

\emph{The inner infimum.} Fix $\mu\in\cM^{0}$. Since each $E_j$ is a linear space, $\inf_{e\in E}\Xi(\mu,e)$ equals $v(\mu)$ if
\begin{equation}\label{eq:orth}
\E\bigl[\mu_Y(a_j)\,e_j(Y)\bigr]=0\quad\text{for all $j$ and all $e_j\in E_j$,}
\end{equation}
and $-\infty$ otherwise. Now let $g$ be a bounded measurable function of $y$ and $B\subseteq\C$. If $g(Y)$ is a function of $G_B$, then $\E[g(Y)\,e(Y)]=\E[g(Y)\,\E[e(Y)\mid G_B]]=0$ for every $e\in\cN(B)$. Conversely, $e=g-\cE_Bg$ is bounded and belongs to $\cN(B)$, and $\E[g(Y)\,e(Y)]=\E[(g(Y)-\E[g(Y)\mid G_B])^2]$, which vanishes only if $g(Y)$ is a function of $G_B$. With $E_j=\cN(B_j)$, condition \eqref{eq:orth} therefore holds if and only if $\mu\in\cM$, and \eqref{eq:Umax} and \eqref{eq:minimax} give
\[
\inf_{\Phi\in\cL}U(\Phi)=\inf_{e\in E}\,\max_{\mu\in\cM^{0}}\Xi(\mu,e)=\max_{\mu\in\cM}v(\mu),
\]
with the maximum attained. The value is finite, since $\cM$ contains the rules that produce a fixed schedule.

\emph{Attainment of the infimum.} For $\Lgen$ the infimum is attained by $\Phi^\ast$ and the common value is $V^\ast$, by Theorem~\ref{thm:strongcont}, while the maximum is attained by the optimal policy $\pi^\ast$; what the proposition adds in this case is that no randomized nonanticipative rule earns more than $V^\ast$. If $Y$ has finite support, then $E$ has finite dimension and $e\mapsto U(\Phi_e)$ is a polyhedral convex function, bounded below by the identity just proved, so it attains its infimum, as a linear program with a finite value does.

\emph{Other families.} The argument uses only the form \eqref{eq:multform}, with bounded functions $a_j$ and linear spaces $E_j\subseteq\cN(B_j)$: in general, $\inf_{e\in E}U(\Phi_e)$ is the maximum of $v(\mu)$ over the rules that satisfy \eqref{eq:orth}. For the finite-dimensional families \eqref{eq:featpen} and \eqref{eq:startpen} of Section~\ref{sec:start}, $a_j=\ind_{H_{tc}}$ and $E_j$ is spanned by the features $\psi_{ck}$ or by the innovations $\varepsilon_{cc'}$; the dual class, which we denote by $\cM^{\theta}$, requires only $\E[\mu_Y(H_{tc})\,\psi_{ck}(Y)]=0$ for all $t$, $c$, and $k$. For the start family with fraction terms $\Lfr$ of Section~\ref{sec:ec-chain}, the functions $a_j$ are $\ind_{H_{tc}}$ and $w_{ct}\ind_{H_{tc}}$, and the dual class requires that both $\mu_Y(H_{tc})$ and $\mu_Y(w_{ct}\ind_{H_{tc}})$ be functions of $G_{\C\setminus\R(c)}$. \Halmos
\end{proof}

\section{Proofs and Additional Results for Section~\ref{sec:structure}}\label{sec:ec-structure}

\subsection{Decomposition and Exactness}\label{sec:ec-exact}

In the definition of $S^{c}_t(d)$ and $S^{c-}_t(d)$, both sets are closed, and $S^{c-}_t(d)$ contains $\Pred(c)$ and is disjoint from $\R(c)$; this is shown in the first lines of the next proof.

\begin{proof}{Proof of Lemma~\ref{lem:decomp}.}
List $N_t(d)=\{c_1,\dots,c_k\}$ in increasing $\preceq^\ast$-order. The predecessors of $c_i$ lie in the closed set $S_t(d)$ and precede $c_i$ in $\preceq^\ast$, so they lie in $S^{c_i-}_t$; hence the sets $S^{c_i}_t$ are closed, $S^{c_i-}_t=S^{c_{i-1}}_t$ for $i\ge2$, $S^{c_1-}_t=S_{t-1}$, and $c_i\notin S^{c_i-}_t$ implies $S^{c_i-}_t\cap\R(c_i)=\emptyset$. The function $F_t$ depends on $y$ only through $y_{S_t}$, by (G4), so $g_{tc_k}=F_t$, and $\cE_{S^{c_i-}_t}g_{tc_i}=g_{tc_{i-1}}$ by the tower property, with $g_{tc_0}=\cE_{S_{t-1}}F_t$. Therefore $F_t-\cE_{S_{t-1}}F_t=\sum_{i=1}^k(g_{tc_i}-\cE_{S^{c_i-}_t}g_{tc_i})$, and each summand equals $\varepsilon^{\mathrm{own}}_{tc_i}+\Lambda_{tc_i}$. If $N_t(d)=\emptyset$, then $F_t$ depends only on observed signals and $F_t-\cE_{S_{t-1}}F_t=0$. Finally $\varepsilon^{\mathrm{own}}_{tc}\in\cN_t(\C\setminus\R(c))$ by the first fact after Definition~\ref{def:centered}. \Halmos
\end{proof}

\begin{proposition}\label{prop:LMcases}
The lateral Markov property holds in each of the following cases: (i) the precedence order is a chain, for any distribution of the signals; (ii) $\C$ is a disjoint union of sets with no precedence relations between them, the signals of different sets are independent, and each set has the property; (iii) every item has at most one immediate predecessor and the signals satisfy the global Markov property with respect to the resulting forest.
\end{proposition}

\begin{proof}{Proof.}
(i) In a chain, a closed set $S$ is an initial segment and $c$ is its successor, so $\C\setminus(S\cup\R(c))$ is empty. (ii) Let $c$ belong to the set $\C_1$. The signals of $\C\setminus\C_1$ are independent of those of $\C_1$, so conditioning on them changes neither the conditional law of $G_c$ given $G_{S\cap\C_1}$ nor the conditional independence within $\C_1$. (iii) $\R(c)$ is the subtree rooted at $c$, and every path from $c$ to an item outside $\R(c)$ passes through the immediate predecessor of $c$, which belongs to $S$; if $c$ has no predecessor, no such path exists. Thus $S$ separates $c$ from $\C\setminus(S\cup\R(c))$. \Halmos
\end{proof}

In the next lemma, $\cH(B)$ denotes the set of square-integrable functions $f$ of $Y$ with $\E[f\mid G_B]=0$. Its key step, that a function of $G_{B_1}$ that is also a function of $G_{B_2}$ is a function of $G_{B_1\cap B_2}$, is an instance of the intersection property of conditional independence, which holds for strictly positive densities; \citet{peters2015} gives necessary and sufficient conditions for continuous densities. We include the short proof for completeness.

\begin{lemma}\label{lem:intersection}
Suppose the signals are blockwise positive, let $B_1,\dots,B_k\subseteq\C$ and $B=\bigcap_iB_i$. Then $\cH(B)$ is the closure of $\cH(B_1)+\dots+\cH(B_k)$ in $L^2$.
\end{lemma}

\begin{proof}{Proof.}
$\cH(B_i)$ is the orthogonal complement of the space $L^2(G_{B_i})$ of square-integrable functions of $G_{B_i}$. The orthogonal complement of the sum is therefore $\bigcap_iL^2(G_{B_i})$, and it suffices to show that this intersection equals $L^2(G_B)$; by induction we may take $k=2$. Let $f=f_1(G_{B_1})=f_2(G_{B_2})$ almost surely. By equivalence, $f_1(y_{B_1})=f_2(y_{B_2})$ for $\nu$-almost every $y$, where $\nu=\bigotimes_c\nu_c$. By Fubini's theorem there is a value $y^0$ of the coordinates in $B_2\setminus B_1$ such that $f_1(y_{B_1})=f_2(y_B,y^0)$ for almost every $y_{B_1}$. Hence $f$ coincides almost surely with a function of $G_B$. \Halmos
\end{proof}

\begin{proof}{Proof of Theorem~\ref{thm:exact}.}
(a) Let $S$ be closed and $c\notin S$ with $\Pred(c)\subseteq S$. Under the lateral Markov property the conditional laws of $G_c$ given $G_{\C\setminus\R(c)}$ and given $G_S$ coincide almost surely, so $\cE_{\C\setminus\R(c)}g=\cE_Sg$ outside a null set for every $g$ that depends on $y$ through $(y_S,y_c)$. Applying this to $g_{tc}$ and $S=S^{c-}_t(d)$, which ranges over finitely many sets, gives $\Lambda_{tc}=0$, and Lemma~\ref{lem:decomp} gives $\Phi^\ast=\Phi^{\mathrm{own}}$. The conclusion follows from Theorem~\ref{thm:strongcont} and $\Lown\subseteq\Lpr\subseteq\Lgen$.

(b) Fix $\epsilon'>0$, a period $t$ and a pair of states $(x_{t-1},x_t)$ with $x_t\in\cD_t(x_{t-1})$, and let $S=S(x_{t-1})$. The function $F_t$ depends on the schedule only through this pair. If $S=\C$, the corresponding term of $\Phi^\ast$ vanishes. Otherwise let $c_1,\dots,c_k$ be the minimal elements of $\C\setminus S$; every item outside $S$ lies in some $\R(c_i)$ and none in $S$ does, so $\bigcap_i(\C\setminus\R(c_i))=S$. The function $\Delta=F_t-\cE_SF_t$, evaluated at the pair, is square integrable, because $|F_t|\le H$ for the envelope $H$ of Section~\ref{sec:ec-dp}, which is square integrable when $\bar R$ is, and it belongs to $\cH(S)$. By Lemma~\ref{lem:intersection} there are $e_i\in\cH(\C\setminus\R(c_i))$ with $\|\Delta-\sum_ie_i\|_2\le\epsilon'$. Let $\varepsilon_{tc_i}(d,y)=e_i(y)$ when the schedule $d$ passes through the given pair in periods $t-1$ and $t$. Doing this for all periods and all pairs, of which there are finitely many by Assumption~\ref{ass:grid}, defines a penalty $\Phi^{\epsilon'}=\sum_{t,c}(1-z_{c,t-1})\varepsilon_{tc}\in\Lpr$; the indicator equals one on the terms that are present, because each $c_i$ is unstarted in $x_{t-1}$. Hence $\E\sup_{d}|\Phi^\ast(d,Y)-\Phi^{\epsilon'}(d,Y)|$ is at most the sum of $\|\Delta-\sum_ie_i\|_1\le\epsilon'$ over periods and pairs, and \eqref{eq:approx} gives $U(\Phi^{\epsilon'})\le V^\ast+n\epsilon'$, where $n$ is the number of periods times the number of pairs. \Halmos
\end{proof}

\begin{example}[Positivity cannot be dropped]\label{ex:degenerate}
Consider a mine with two bench-phases $a$ and $b$ without precedence relations, with $G_a=G_b$ almost surely and $V_a=V_b$ equal to $3/2$ or $-1$ with probability $1/2$ each. Let $T=2$, $\eta=1$, $\delta_1=\delta_2=1$, and let capacity allow one bench-phase per period. The optimal policy mines $a$ and then mines $b$ if $V_a>0$, so $V^\ast=1/4+3/4=1$. Every function that is centered given $G_b$ vanishes almost surely, because $Y$ is a function of $G_b$, and likewise for $G_a$. Every penalty in $\Lpr$ is therefore null and $\inf_{\Phi\in\Lpr}U(\Phi)=\VPI=3/2$. The filter $\{a,b\}$, which is not principal, restores exactness through Theorem~\ref{thm:strongcont}.
\end{example}

\begin{remark}[What precedence buys]\label{rem:conditioning}
Under blockwise positivity the argument of Theorem~\ref{thm:exact}(b) works for any collection of sets whose complements intersect in the started set, so positivity alone already makes many families dense. The value of principal filters lies in economy and conditioning. Under the lateral Markov property one term per started item suffices and no approximation is involved. Without it, the lateral terms must be split among the filters of other unstarted items, and the split deteriorates as lateral correlations grow. For two parallel items with standard bivariate normal signals and correlation $\rho$,
\[
G_a=\frac{G_a-\rho G_b}{1-\rho^2}+\frac{\rho\,(G_b-\rho G_a)}{1-\rho^2},
\]
where the first term is centered given $G_b$ and the second given $G_a$; more generally, since the $n$th Hermite polynomial satisfies $\E[\mathit{He}_n(G_a)\mid G_b]=\rho^n\mathit{He}_n(G_b)$, the same computation splits the $n$th component of the Hermite expansion of a function of $G_a$ with coefficients $(1-\rho^{2n})^{-1}$ and $\rho^n(1-\rho^{2n})^{-1}$. Both coefficients diverge as $|\rho|\to1$, which is the regime of Example~\ref{ex:degenerate}.
\end{remark}

\subsection{Chains with One Start per Period}\label{sec:ec-chain}

In the mine, the \emph{start family with fraction terms} $\Lfr$ consists of the penalties
\begin{equation}\label{eq:fracpen}
\Phi(d,y)=\sum_{t\in\T}\sum_{c\in\C}\Delta z_{ct}\,\bigl[\psi_{tc}(y)+w_{ct}\,\tilde\psi_{tc}(y)\bigr]
\end{equation}
with $\psi_{tc},\tilde\psi_{tc}\in\cN(\C\setminus\R(c))$. The charge for starting bench-phase $c$ in period $t$ is affine in $w_{ct}$, which in that period is the fraction mined at the start. For a fixed schedule the charge is centered given $G_{\C\setminus\R(c)}$, and it depends on the schedule through $d_{1:t}$ only, so $\Lst\subseteq\Lfr\subseteq\Lown$ and Theorem~\ref{thm:filter} applies. Because $\Delta z_{ct}$ is binary, the product $\Delta z_{ct}w_{ct}$ equals the variable $u_{ct}\ge0$ defined by $u_{ct}\le\Delta z_{ct}$, $u_{ct}\le w_{ct}$, and $u_{ct}\ge w_{ct}-1+\Delta z_{ct}$, so the relaxed problem is the deterministic problem with start costs and one more continuous variable for each bench-phase and period. Tables~\ref{tab:exact} and~\ref{tab:frac} use this family, with $\psi_{tc}$ and $\tilde\psi_{tc}$ unrestricted or spanned by the features of \eqref{eq:featpen}.

\begin{proposition}[Chains with one start per period]\label{prop:unitchain}
In the mine, suppose that the precedence order is a chain $1\prec2\prec\dots\prec n$ and that capacity allows at most one bench-phase to start in each period. For $w\in[\eta,1]$ let $x^{c,w}$ be the state in which bench-phases $1,\dots,c-1$ are complete, a fraction $w$ of bench-phase $c$ has been mined and its successors have not been started, and let
\begin{align*}
g^{w}_{tc}(y)&=\delta_t\,w\,V_c(y)+\cV_{t+1}(x^{c,w},y),\\
\psi^{w}_{tc}&=g^{w}_{tc}-\cE_{\{1,\dots,c-1\}}\,g^{w}_{tc}.
\end{align*}
\begin{itemize}
\item[(a)] $\Phi^\ast=\sum_{t,c}\Delta z_{ct}\,\psi^{w_{ct}}_{tc}$ almost surely for all schedules, where a term with $\Delta z_{ct}=0$ is zero.
\item[(b)] If $\eta=1$, then $\Phi^\ast=\sum_{t,c}\Delta z_{ct}\,\psi^{1}_{tc}$ is a start penalty, and $\min_{\Phi\in\Lst}U(\Phi)=V^\ast$.
\item[(c)] If $\eta<1$ and the fractions take values in $\Gamma=\{0,\eta,1\}$, then $\Phi^\ast$ is the penalty \eqref{eq:fracpen} with
\[
\psi_{tc}=\frac{\psi^{\eta}_{tc}-\eta\,\psi^{1}_{tc}}{1-\eta},\qquad
\tilde\psi_{tc}=\frac{\psi^{1}_{tc}-\psi^{\eta}_{tc}}{1-\eta},
\]
almost surely for all schedules, and $\min_{\Phi\in\Lfr}U(\Phi)=V^\ast$.
\end{itemize}
\end{proposition}

\begin{proof}{Proof.}
The closed sets of a chain are the sets $\{1,\dots,k\}$, and $\C\setminus\R(c)=\{1,\dots,c-1\}$. By \eqref{eq:pi}, the predecessor of a started bench-phase is complete. Fix a schedule and a period $t$, and let $S_{t-1}(d)=\{1,\dots,c-1\}$. If nothing starts in period $t$, then $F_t$ depends on $y$ only through $y_{S_{t-1}}$, by (G4) and because $\cV_{t+1}(x_t,\cdot)$ depends on the observed signals only, and $F_t-\cE_{S_{t-1}}F_t=0$. Otherwise bench-phase $c$ starts and no other does. In $x_{t-1}$ the bench-phases $1,\dots,c-2$ are complete, and \eqref{eq:pi} requires bench-phase $c-1$ to be complete by the end of period $t$, so $x_t=x^{c,w_{ct}}$ and the reward of the period is that of finishing bench-phase $c-1$ and of the fraction $w_{ct}$ of $c$:
\[
F_t=\delta_t\,(1-w_{c-1,t-1})\,V_{c-1}+g^{w_{ct}}_{tc},
\]
where the first term is absent if $c=1$. That term is a function of $G_{c-1}$, which has been observed, so it cancels in $F_t-\cE_{S_{t-1}}F_t$, which equals $\psi^{w_{ct}}_{tc}$. These identities hold for every schedule and every $y$ in the intersection of the sets $\Omega_S$ of Section~\ref{sec:ec-dp}, because $\kappa_S(y_S,\cdot)$ is concentrated on vectors with the same coordinates in $S$; summing over $t$ gives (a). Each $\psi^{w}_{tc}$ belongs to $\cN(\C\setminus\R(c))$ by the first fact after Definition~\ref{def:centered}. If $\eta=1$, a bench-phase is mined in full in the period in which it starts, by \eqref{eq:start}, so $w_{ct}=1$ in every term of (a) and $\Phi^\ast$ coincides with a penalty in $\Lst$. If $\Gamma=\{0,\eta,1\}$ and $\eta<1$, then $w_{ct}\in\{\eta,1\}$ in every term of (a), and $\psi^{w}_{tc}=\psi_{tc}+w\,\tilde\psi_{tc}$ for $w=\eta$ and for $w=1$, with the functions of the statement, which belong to the linear space $\cN(\C\setminus\R(c))$; hence $\Phi^\ast$ coincides with a penalty in $\Lfr$. In both cases the bound of that penalty is $U(\Phi^\ast)=V^\ast$ by Theorem~\ref{thm:strongcont}, and no penalty in $\Lgen$ has a smaller bound. \Halmos
\end{proof}

In part (c) the slope $\tilde\psi_{tc}$ is the innovation, given the bench-phases above $c$, of $\delta_tV_c+[\cV_{t+1}(x^{c,1},\cdot)-\cV_{t+1}(x^{c,\eta},\cdot)]/(1-\eta)$, the value of one more unit of the fraction of $c$ mined in its start period. Part (a) does not depend on the grid, and it shows why two start fractions are special: an affine function reproduces any charge on two points, whereas $w\mapsto\psi^{w}_{tc}$ is not affine in general, because the continuation value is a maximum over continuations and jumps at the fractions from which the next bench-phase can be started or completed one period earlier. With more start fractions the ideal penalty needs one charge for each of them, and $\Lfr$ need not be exact. An example is the first chain of Table~\ref{tab:exact} when the ore bench has tonnage $1/4$ and value $0.2+0.8Z+0.5E$ and the fractions take values in $\{0,0.05,0.25,0.5,0.75,1\}$: the ore bench can be completed in the period after the cap starts only if at least a quarter of the cap is mined at the start, the charge of the cap bends at that fraction, and $\Lfr$ closes $96\%$ of the gap between $\VPI$ and $V^\ast$. One start per period cannot be dropped either. When $c$ and $c+1$ start in the same period, the own innovation of $c$ in Lemma~\ref{lem:decomp} is that of $\cE_{\{1,\dots,c\}}F_t$, which depends on the fraction of $c+1$ mined in that period, so the charge of $c$ is not a function of $t$ and $w_{ct}$ alone. The own-start family is still exact, by Theorem~\ref{thm:exact}(a), but in the chain of Table~\ref{tab:exact} in which two bench-phases fit in a period $\Lfr$ closes $82\%$ of the gap between $\VPI$ and $V^\ast$.

\subsection{The Lateral Gap and Lateral Screening}\label{sec:ec-gap}

\begin{proof}{Proof of Theorem~\ref{thm:gap}.}
(i) follows from inequality~\eqref{eq:approx} and Lemma~\ref{lem:decomp}, since $\Phi^\ast-\Phi^{\mathrm{own}}$ is the sum of the lateral terms. For (ii), let $h=\cE_{\C\setminus\R(c)}g_{tc}$. Since $S^{c-}_t\subseteq\C\setminus\R(c)$, the tower property gives $\cE_{S^{c-}_t}h=\cE_{S^{c-}_t}g_{tc}$, so $\Lambda_{tc}=h-\cE_{S^{c-}_t}h$ is centered given $G_{S^{c-}_t}$ and orthogonal to $\cE_{S^{c-}_t}h$, which gives the identity. (iii) is the argument used for Theorem~\ref{thm:exact}(a). \Halmos
\end{proof}

For Gaussian signals the lateral terms are controlled by how much the unobserved lateral signals would sharpen the prediction of the item that starts. Let $\Sigma_{c\mid B}$ denote the conditional covariance matrix of $G_c$ given $G_B$, and let $\|\cdot\|$ be the Euclidean norm for vectors and the operator norm for matrices. The next two results are stated in the linear case.

\begin{lemma}\label{lem:lipschitz}
Let $Y$ be a nondegenerate Gaussian vector, let the discount factors be nonincreasing, and suppose that each $V_{c'}$ is Lipschitz in $G_{c'}$ with constant $\ell_{c'}$. Fix a schedule $d$, a period $t$, an item $c\in N_t(d)$ and $S=S^{c-}_t(d)$. For $c'\notin S$ let $A_{c'c}$ be the matrix of regression coefficients of $G_{c'}$ on $G_c$ given $G_S$, with $A_{cc}$ the identity. Then $g_{tc}$ is Lipschitz in $y_c$ with constant
\[
L_{tc}\le\delta_t\sum_{c'\notin S}\ell_{c'}\,\|A_{c'c}\|.
\]
\end{lemma}

\begin{proof}{Proof.}
By Lemma~\ref{lem:dpcont} and Corollary~\ref{cor:nobias}, $g_{tc}(y_S,y_c)$ is the supremum, over the admissible policies $\pi$ that follow $d$ through period $t$, of the conditional expected reward $g^\pi(y_c)$ from period $t$ on given $(G_S,G_c)=(y_S,y_c)$. Given these values, the remaining signals are Gaussian with a mean that is affine in $y_c$, with linear part $A_{c'c}\,y_c$ in the coordinates of $c'$, and with a covariance that does not depend on $y_c$. Fix $y_c$ and $y'_c$, and let $\tau$ be the map on signal vectors that leaves the coordinates in $S$ unchanged, replaces $y_c$ by $y'_c$, and adds $A_{c'c}(y'_c-y_c)$ to the coordinates of every other $c'$. It carries the conditional law given $(y_S,y_c)$ to the conditional law given $(y_S,y'_c)$, and it acts block by block, so the policy $\pi'$ that applies $\pi$ to the observed signals after undoing the shift is admissible. On the vector $\tau(y)$ the policy $\pi'$ produces the schedule that $\pi$ produces on $y$. The two rewards differ only through the values of the items outside $S$, by at most $\ell_{c'}\|A_{c'c}(y'_c-y_c)\|$ for each $c'$, and such an item is extracted in periods $t$ and later, with total discount weight at most $\delta_t$. Hence $|g^{\pi'}(y'_c)-g^{\pi}(y_c)|\le\delta_t\sum_{c'\notin S}\ell_{c'}\|A_{c'c}\|\,\|y'_c-y_c\|$, and by symmetry the suprema differ by at most this amount. \Halmos
\end{proof}

\begin{proposition}[Lateral screening]\label{prop:screening}
Under the assumptions of Lemma~\ref{lem:lipschitz},
\[
\E\bigl[\Lambda_{tc}^2\mid G_S\bigr]\le L_{tc}^2\,\bigl\|\Sigma_{c\mid S}-\Sigma_{c\mid\C\setminus\R(c)}\bigr\|
\]
almost surely. In particular $\Lambda_{tc}=0$ when the lateral signals do not reduce the conditional covariance of $G_c$.
\end{proposition}

\begin{proof}{Proof.}
The function $g_{tc}$ depends on $y$ through $(y_S,y_c)$. Given $G_{\C\setminus\R(c)}$, the vector $G_c$ is Gaussian with a mean $m_1$ that is affine in the conditioning signals and with covariance $\Sigma_1=\Sigma_{c\mid\C\setminus\R(c)}$. Hence $\cE_{\C\setminus\R(c)}g_{tc}=\varphi(y_S,m_1)$, where $\varphi(y_S,m)=\int g_{tc}(y_S,m+\Sigma_1^{1/2}\xi)\,\gamma(d\xi)$ and $\gamma$ is the standard Gaussian measure; $\varphi$ is Lipschitz in $m$ with constant $L_{tc}$. Given $G_S$, the vector $m_1$ is Gaussian with covariance $D=\Sigma_{c\mid S}-\Sigma_1$, by the decomposition of the conditional covariance. Since $\Lambda_{tc}=\varphi(y_S,m_1)-\E[\varphi(y_S,m_1)\mid G_S]$, the Gaussian Poincar\'e inequality \citep[Theorem~3.20]{boucheron2013} gives $\E[\Lambda_{tc}^2\mid G_S]\le\E[\|D^{1/2}\nabla\varphi\|^2\mid G_S]\le L_{tc}^2\|D\|$. \Halmos
\end{proof}

The matrix $\Sigma_{c\mid S}-\Sigma_{c\mid\C\setminus\R(c)}$ is what lateral information adds to what has been observed. In the four synthetic pits with $32$ bench-phases of Section~\ref{sec:computational}, when a bench-phase starts with only its ancestors observed, the unobserved lateral grades would remove on average $4\%$ to $8\%$ of the remaining variance of its log-grades ($7\%$ to $12\%$ for their mean), and the partial correlation between the mean log-grades of lateral neighbors, given the ancestors of both, is $0.20$ to $0.26$ on average and never above $0.33$. The block values in those instances are not Lipschitz in the log-grades, so the proposition applies only as an indication, but the order of magnitude is clear: the lateral term has between one fifth and one third of the standard deviation of the own innovation. Removing it can improve the bound by only a fraction of what the own terms achieve, an amount comparable to the standard errors of our estimates, and a single cross weight per period, shared by all lateral pairs, does not detect it. Proposition~\ref{prop:strict} gives a direct test: cross terms can lower the bound to first order only if, in the relaxed schedules, the events ``$c$ starts while $c'$ is unstarted'' are correlated with the innovations attached to the pair.

\subsection{Two Examples and Their Certificates}\label{sec:ec-certificates}

The two examples of Section~\ref{sec:families} are the following.

\begin{example}[Linear innovations are not enough]\label{ex:linear}
Consider a mine with a chain $1\prec2$, $T=2$, $\eta=1$, $\delta_1=\delta_2=1$ and one bench-phase per period. Bench-phase 1 is waste with $V_1=-1/4$, and its grade $G_1=s$ is $+1$ or $-1$ with probability $1/2$. The grade of bench-phase 2 is its value, $G_2=V_2=s+\xi$, where $\xi=\pm2$ with probability $1/2$ independently of $s$. Then $\Vstat=0$, $V^\ast=-1/4+\E[s^+]=1/4$, and $\VPI=7/8$. In \eqref{eq:startpen} the innovations are $\varepsilon_{11}=0$, $\varepsilon_{12}=V_2$, and $\varepsilon_{22}=\xi$. The optimal policy mines bench-phase 1 and stops when $s=-1$; for the bound to be tight this schedule would have to be optimal in the relaxed problem whenever $s=-1$, in particular it would have to beat idling, that is, $-1/4-\theta_{112}V_2\ge0$ for $V_2\in\{1,-3\}$, which is impossible. In fact $\min_\theta U(\theta)=1/3$. In contrast, the start penalty with $\psi_{11}=s/2$, $\psi_{22}=\xi$, and $\psi_{21}=0$ has relaxed value $1/4$ on every path. The missing ingredient is the innovation $s^+-\E[s^+]$ of the option to continue, which is not a linear function of $V_2$. Example~\ref{ex:certificates} certifies these values.
\end{example}

\begin{example}[Two parallel bench-phases]\label{ex:parallel}
Let $a$ and $b$ have no precedence relations, $T=2$, $\eta=1$, $\delta_1=\delta_2=1$, and one bench-phase per period. Each grade is high or low with probability $1/2$, the two grades agree with probability $3/4$, and a bench-phase is worth $1$ if its grade is high and $-2$ otherwise. Then $\E V_a=-1/2$ and $\E[V_b\mid G_a\ \text{high}]=1/4$, so mining one bench-phase to learn about the other does not pay: $V^\ast=\Vstat=0$, whereas $\VPI=1$. The anticipative rule that starts $a$ in period 1 if and only if $G_b$ is high, and never starts $b$, earns $1/8$. Its decisions are functions of the grades outside $\R(a)$, so it belongs to $\cM^{\mathrm{own}}$ and no penalty in $\Lown$ detects it. The rule that starts $a$ in period 1 if $G_b$ is high and $b$ in period 2 if $G_a$ is high earns $1/4$ and belongs to $\cM^{\mathrm{st}}$. Both bounds are attained: the minimum of $U$ is $1/4$ over $\Lst$, $1/8$ over $\Lown$, and $0=V^\ast$ over $\Lx$. The own-start gap of $1/8$ is exactly the value of using the lateral grade $G_b$ to decide on $a$, and cross terms remove it. Example~\ref{ex:certificates} certifies these values as well.
\end{example}

\begin{example}[Certificates for Examples~\ref{ex:linear} and~\ref{ex:parallel}]\label{ex:certificates}
The values quoted in the two examples are certified by a penalty and an undetectable rule with the same value.

\emph{Example~\ref{ex:linear}.} Take $\theta_{112}=1/12$, $\theta_{222}=1$ and $\theta_{212}=0$ in \eqref{eq:startpen}. Starting bench-phase 1 in period 1 then costs $V_2/12$ and starting bench-phase 2 costs $\xi$, so the relaxed value of stripping alone is $-1/4-V_2/12$ and that of stripping and mining is $-1/4+11V_2/12-\xi$. For $(s,\xi)=(1,2)$, $(1,-2)$, $(-1,2)$ and $(-1,-2)$ the best relaxed values are $1/2$, $5/6$, $0$ and $0$, and $U(\theta)=(1/2+5/6)/4=1/3$. Conversely, consider the rule that strips and mines when $s=1$, idles when $(s,\xi)=(-1,2)$, and strips with probability $2/3$, without mining, when $(s,\xi)=(-1,-2)$. It earns $[(11/4)-(5/4)-(1/6)]/4=1/3$, and it belongs to $\cM^\theta$: $\E[\mu_Y(H_{11})V_2]=[3-1-(2/3)\,3]/4=0$ and $\E[\mu_Y(H_{22})\,\xi]=(2-2)/4=0$. Hence $\min_\theta U(\theta)=1/3$.

\emph{Example~\ref{ex:parallel}.} Write $s_c=1$ if the grade of $c$ is high and $s_c=-1$ otherwise, so that $V_c=(3s_c-1)/2$, $\E[s_c\mid G_{c'}]=s_{c'}/2$ for $c'\ne c$, and the innovation of the value of $c$ given the other grade is $\varepsilon_c=\tfrac32(s_c-s_{c'}/2)$.

\emph{Start family.} Let $\psi_{tc}=\varepsilon_c$ in both periods. A bench-phase that is mined then pays $\E[V_c\mid G_{c'}]$, which is $1/4$ if the other grade is high and $-5/4$ if it is low. The relaxed value is $1/2$ when both grades are high, $1/4$ when exactly one is high, and $0$ when both are low, so $U=(3/8)(1/2)+(2/8)(1/4)=1/4$. The rule of Example~\ref{ex:parallel} that earns $1/4$ belongs to $\cM^{\mathrm{st}}$.

\emph{Own-start family.} Charge $\tfrac89\varepsilon_c$ when $c$ is the first bench-phase to start and $\tfrac43\varepsilon_c$ when it starts after the other one. A single start is then worth $1/3$ if both grades are high and at most $0$ otherwise, and the same is true of two starts: starting $c$ and then $c'$ is worth $1/3$, $0$, $-2$ or $-7/3$ according to whether $(s_c,s_{c'})$ is $(1,1)$, $(1,-1)$, $(-1,1)$ or $(-1,-1)$. The relaxed value is $1/3$ when both grades are high and $0$ otherwise, so $U=(3/8)(1/3)=1/8$. The rule that earns $1/8$ belongs to $\cM^{\mathrm{own}}$.

\emph{Cross-start family.} Charge $\kappa_ts_c$ when $c$ is the first bench-phase to start and does so in period $t$, with $\kappa_1=13/8$ and $\kappa_2=3/2$, and charge $\varepsilon_c$ when $c$ starts after the other one. A single start in period 1 is worth $V_c-\tfrac{13}{8}s_c$, that is, $-5/8$ or $-3/8$; a single start in period 2 is worth $-1/2$; and starting $c$ and then $c'$ is worth $-1+\tfrac58s_c$, that is, $-3/8$ or $-13/8$. Idling is optimal for every outcome and $U=0=V^\ast$. This penalty is the ideal penalty $\Phi^\ast$, and it belongs to $\Lx$ with $\psi_{tc}=\varepsilon_c$ and $\chi_{tcc'}=\kappa_ts_c-\varepsilon_c$, because
\[
s_c=\tfrac43\bigl(s_c-\tfrac12s_{c'}\bigr)+\tfrac23\bigl(s_{c'}-\tfrac12s_c\bigr),
\]
where the first term is centered given $G_{c'}$ and the second given $G_c$. This is the decomposition of Remark~\ref{rem:conditioning} with $\rho=1/2$.
\end{example}

\subsection{Comparison with Clairvoyant Bounds}\label{sec:ec-comparison}

Let $D^{\mathrm{PI}}(y)$ be the set of schedules that are optimal for a clairvoyant who faces the signals $y$.

\begin{proposition}\label{prop:strict}
In the mine, let $U(\theta)$ be the bound of the start penalties \eqref{eq:startpen}. Then $\inf_\theta U(\theta)<\VPI$ if and only if there is a direction $h$ such that $\E[\min_{d\in D^{\mathrm{PI}}(Y)}\Phi_h(d,Y)]>0$. In particular, if the start times of the clairvoyant schedule $d^{\mathrm{PI}}(Y)$ are almost surely unique, then $\inf_\theta U(\theta)<\VPI$ if and only if $\E[\Delta z^{\mathrm{PI}}_{ct}\,\varepsilon_{cc'}]\ne0$ for some $t\in\T$, $c\in\C$, and $c'\in\R(c)$.
\end{proposition}

\begin{proof}{Proof.}
Let $u(\theta,y)=\max_{d\in\X}\{r(d,y)-\Phi_\theta(d,y)\}$. The set $\X$ is compact and the objective is continuous in $d$ and affine in $\theta$, so by Danskin's theorem $u(\cdot,y)$ has the directional derivative $u'(0;h)=\max_{d\in D^{\mathrm{PI}}(y)}\{-\Phi_h(d,y)\}$ at $\theta=0$. The difference quotients of a convex function decrease to the directional derivative and are bounded by $\sup_d|\Phi_h(d,y)|$, which is integrable, so $U'(0;h)=-\E[\min_{d\in D^{\mathrm{PI}}(Y)}\Phi_h(d,Y)]$ by monotone convergence. Since $U$ is convex and $U(0)=\VPI$, there is $\theta$ with $U(\theta)<U(0)$ if and only if $U'(0;h)<0$ for some $h$. Under uniqueness, $\Phi_h(d,Y)$ takes a single value on $D^{\mathrm{PI}}(Y)$, the map $h\mapsto U'(0;h)$ is linear with coefficients $-\E[\Delta z^{\mathrm{PI}}_{ct}\varepsilon_{cc'}]$, and it takes a negative value unless all coefficients vanish. \Halmos
\end{proof}

\begin{proposition}\label{prop:cluster}
Let $\C\setminus\R(c)\subseteq B(c)\subseteq\C\setminus\{c\}$ for every $c$, and let $\mathcal{L}^{B}$ be the set of penalties $\sum_{t,c}\Delta z_{ct}\,\varepsilon_{tc}$ with $\varepsilon_{tc}\in\cN_t(B(c))$. Then $\mathcal{L}^{B}\subseteq\Lown$, and hence $\inf_{\Phi\in\Lown}U(\Phi)\le\inf_{\Phi\in\mathcal{L}^{B}}U(\Phi)$.
\end{proposition}

\begin{proof}{Proof.}
$\cN_t(B(c))\subseteq\cN_t(\C\setminus\R(c))$ by the tower property. \Halmos
\end{proof}

\section{Proofs for Section~\ref{sec:complexity}}\label{sec:ec-complexity}

\begin{proof}{Proof of Proposition~\ref{prop:hard}.}
We reduce from \textsc{Set Cover} \citep{karp1972}: given subsets $A_1,\dots,A_m$ that cover $\{1,\dots,n\}$ and an integer $k$, is there a cover with at most $k$ subsets? The instance has a \emph{prize} $0$ and \emph{tests} $1,\dots,m$, all with unit tonnage, two periods with capacity $m+1$, and scenarios $\omega_0,\dots,\omega_n$ with probability $1/(n+1)$ each. The grade of test $i$ is $1$ in the scenarios $\omega_j$ with $j\in A_i$ and $0$ in the others, and its value is $-1$ in every scenario. The grade of the prize is $1$ in $\omega_0$ and $0$ otherwise, and its value is $(n+1)(k+\tfrac12)$ if the grade is $1$ and $-(n+1)(k+1)$ if it is $0$.

Every test has mean value $-1$ and the prize has mean value $(k+\tfrac12)-n(k+1)<0$, so $\Vstat=0$. Consider an adaptive policy. Mining the prize in period 1 earns a negative mean, and what it reveals could only be used on tests, which are never worth mining; mining a test in period 2 loses one unit. An optimal policy therefore mines a set $J$ of tests in period 1 and mines the prize in period 2 exactly when its conditional mean is positive. If a test in $J$ returns $1$, the scenario is not $\omega_0$ and the prize has a negative value. If all tests in $J$ return $0$, the scenario is $\omega_0$ or one of the $u$ scenarios $\omega_j$ that $J$ leaves uncovered, and the conditional mean of the prize is proportional to $(k+\tfrac12)-u(k+1)$, which is positive if and only if $u=0$. The value of $J$ is thus $-|J|+(k+\tfrac12)$ if $J$ is a cover and $-|J|$ otherwise, and
\[
V^\ast=\max\bigl\{0,\ k+\tfrac12-k_{\min}\bigr\},
\]
where $k_{\min}$ is the size of a smallest cover. Hence $V^\ast>0$ if and only if there is a cover with at most $k$ subsets, and in that case $V^\ast\ge1/2$. All the numbers in the instance are bounded by a polynomial in $n$ and $m$, and \textsc{Set Cover} is strongly NP-hard. An algorithm with a multiplicative guarantee would return a positive number exactly when $V^\ast>0$. Finally, without precedence relations and binding capacities the relaxed problem of a start penalty separates by bench-phase and period. \Halmos
\end{proof}

\begin{proof}{Proof of Proposition~\ref{prop:width}.}
(a) By Lemma~\ref{lem:dpcont} there is an optimal deterministic policy. A certificate consists of the start indicators that such a policy produces in each scenario. Two scenarios are indistinguishable in period 1; they are indistinguishable in period $t+1$ if they are indistinguishable in period $t$ and agree on the grades of the bench-phases started in period $t$. The verifier checks that indistinguishable scenarios have the same indicators and solves the linear program in the fractions $w$ of all scenarios, with the constraints \eqref{eq:mono}--\eqref{eq:cap} for the given indicators and equal fractions in period $t$ for scenarios that are indistinguishable in period $t$. The optimal value of this program is the best value of an admissible policy with these start decisions, and $V^\ast\ge v$ if and only if some certificate reaches $v$.

(b) With $\eta=1$ the state is the set $S$ of started bench-phases. By the theorem of \citet{dilworth1950}, $\C$ is the union of $\alpha$ chains, and a closed set meets each chain in an initial segment, so there are at most $(|\C|+1)^\alpha$ closed sets. The information of the planner in state $S$ is the class of scenarios that agree with the true one on $G_S$, and there are at most $m$ such classes. The dynamic program \eqref{eq:Q}--\eqref{eq:bellman} over periods, closed sets and classes has polynomially many states and transitions. \Halmos
\end{proof}

\section{Proofs and Additional Results for Section~\ref{sec:policies}}\label{sec:ec-policies}

\subsection{The Value of Adaptivity}\label{sec:ec-adaptivity}

In the mine, let the discount factors be nonincreasing, with $\delta_{T+1}=0$. For $c\in\C$ let $e(c)$ be the earliest period in which $c$ can start in a feasible schedule, $\bar V_c=\E V_c$, and $M_c=\E[V_c\mid G_{\C\setminus\R(c)}]$, the best prediction of the value of $c$ from everything that could conceivably be observed before $c$ starts.

\begin{proposition}[Value of adaptivity]\label{prop:adaptivity}
In the mine,
\begin{align*}
V^\ast-\Vstat&\le\sum_{c\in\C}\delta_{e(c)}\,\E\bigl[(M_c-\bar V_c)^+\bigr]\\
&\quad+(1-\eta)\sum_{c\in\C}\delta_{e(c)+1}\,\E\bigl[(V_c-\bar V_c)^+\bigr].
\end{align*}
If $\E V_c^2<\infty$ for all $c$, the right-hand side is at most $\frac12\sum_{c}\{\delta_{e(c)}\,\sd(M_c)+(1-\eta)\,\delta_{e(c)+1}\,\sd(V_c)\}$.
\end{proposition}

The proof splits the reward of an arbitrary policy into the reward of a plan at the prior means, an own-start penalty, which has zero mean by Theorem~\ref{thm:filter}, and two terms that are bounded path by path. The first sum of the bound is the value of learning about $c$ before committing to it; it is driven by how well the grades outside $\R(c)$ predict the value of $c$, and it is discounted by $\delta_{e(c)}$, so deep bench-phases contribute little. The second is the value of abandoning a bench-phase after its own grades disappoint, and it disappears when bench-phases must be mined within one period.

\begin{proof}{Proof.}
Let $\pi$ be admissible and let $\tau_c$ be the period in which $c$ starts, if it does. On $\{\tau_c\le T\}$ the reward $\sum_{t}\delta_tV_c\,\Delta w_{ct}$ collected from $c$ is the sum of the four terms
\begin{align*}
&\bar V_c\sum_{t}\delta_t\,\Delta w_{ct},\qquad\delta_{\tau_c}w_{c\tau_c}(V_c-M_c),\\
&\delta_{\tau_c}w_{c\tau_c}(M_c-\bar V_c),\qquad\sum_{t>\tau_c}\delta_t\,\Delta w_{ct}\,(V_c-\bar V_c).
\end{align*}
Summed over $c$, the first term is the value of a feasible schedule in the problem with coefficients $\bar V_c$, which is at most $\Vstat$ on every sample path. The second term equals $\sum_t\Delta z_{ct}\,\delta_tw_{ct}(V_c-M_c)$, a penalty in $\Lown$, so its expectation is zero by Theorem~\ref{thm:filter}. Since $\tau_c\ge e(c)$ and $w_{c\tau_c}\le1$, the third term is at most $\delta_{e(c)}(M_c-\bar V_c)^+$. Since at least the fraction $\eta$ is mined in period $\tau_c$, the fourth term is at most $(1-\eta)\delta_{e(c)+1}(V_c-\bar V_c)^+$. Taking expectations and the supremum over $\pi$ gives the first claim. The second follows from $\E X^+=\frac12\E|X|\le\frac12\mathrm{sd}(X)$ for a centered random variable $X$. \Halmos
\end{proof}

\begin{corollary}\label{cor:noadapt}
If the grades of different bench-phases are independent and $\eta=1$, then $V^\ast=\Vstat$.
\end{corollary}

\begin{proof}{Proof.}
Independence gives $M_c=\bar V_c$, and $\eta=1$ removes the second sum in Proposition~\ref{prop:adaptivity}. \Halmos
\end{proof}

\begin{proposition}\label{prop:loose}
For every $\epsilon\in(0,1]$ and every $n\ge1$ there is an instance with $2n$ bench-phases in which $\Vstat=0$ and $0<V^\ast=\epsilon\,\VPI$.
\end{proposition}

\begin{proof}{Proof.}
Take $n$ independent copies of Example~\ref{ex:module} with $k=\mu=0$, $\beta=1$ and $\rho=\epsilon$, unit tonnages, and capacity $n$ in each period. Every top bench-phase has the constant value $0$ and every bottom bench-phase has mean $0$, so $\Vstat=0$. For the bottom bench-phase of a copy, $M_c=\sigma\rho G_1$ by independence across copies, and Proposition~\ref{prop:adaptivity} with $\eta=1$ gives $V^\ast\le n\,\E[(\sigma\rho G_1)^+]=n\epsilon\sigma/\sqrt{2\pi}$. Mining every top bench-phase in period 1 and every bottom bench-phase with $\rho G_1>0$ in period 2 attains this value, and a clairvoyant earns $n\,\E[(\sigma G_2)^+]=n\sigma/\sqrt{2\pi}$. \Halmos
\end{proof}

\begin{remark}[Independent sectors and index policies]\label{rem:gittins}
Suppose $\C$ is a disjoint union of chains with independent grades, $\eta=1$, one bench-phase can be mined per period, $\delta_t=\beta^t$ and $T\ge|\C|$. Each chain is then an arm of a multiarmed bandit whose state is the list of grades observed along it, and idling is an arm that pays zero. By the index theorem of \citet{gittins1979}, it is optimal to mine the next bench-phase of the chain with the largest index and to stop for good once all indices are nonpositive; the horizon does not bind because this policy never idles before it stops. This is also a case in which Theorem~\ref{thm:exact}(a) applies, by Proposition~\ref{prop:LMcases}(ii).
\end{remark}

\subsection{The Premium, the Operator and Primal--Dual Pairs}\label{sec:ec-pairs}

\begin{proof}{Proof of Lemma~\ref{lem:premium}.}
(i) $W_t(x_{t-1};\cdot)$ is a maximum of linear functions. (ii) Let $S=S(x_{t-1})$ and $S'=S(x_t)\supseteq S$. By the tower property $\cE_S[m(S',\cdot)]=m(S,\cdot)$, and Jensen's inequality for the convex function $W_{t+1}(x_t;\cdot)$ gives $\cE_S[W_{t+1}(x_t;m(S',\cdot))]\ge W_{t+1}(x_t;m(S,\cdot))$, with equality when $S'=S$. (iii) By the principle of optimality for the deterministic problem, $W_t(x_{t-1};v)=\max_{x_t}\{\delta_t\sum_cv_c(w_{ct}-w_{c,t-1})+W_{t+1}(x_t;v)\}$. Take $v=m(S,y)$ and add the premium, which is nonnegative. \Halmos
\end{proof}

The operator $\Bop$ of Section~\ref{sec:pairs} acts on families $f=(f_t)_{t=1}^{T+1}$ of jointly measurable functions $f_t(x_{t-1},y)$ that depend on $y$ through $y_{S(x_{t-1})}$, are upper semicontinuous in the state, satisfy $|f_t|\le h_t$ for the envelope $h_t$ of Section~\ref{sec:ec-dp}, and have $f_{T+1}=0$. By the argument of Lemma~\ref{lem:dpcont}, the maximum in the definition of $(\Bop f)_t$ is attained by a Borel selector and $\Bop f$ is again a family of this kind; $\cV$ and $\Wbar$ are such families, the latter because $|\Wbar_t|\le\cE_{S(x_{t-1})}\bar R\le h_t$.

\begin{proof}{Proof of Theorem~\ref{thm:pair}.}
Let $J_t$ denote the expected reward of $\pi_f$ from period $t$ on, given $\F^{\pi_f}_{t-1}$, as a function of the state and the observed grades, with $J_{T+1}=0$. If $J_{t+1}\ge(\Bop f)_{t+1}\ge f_{t+1}$, then by Corollary~\ref{cor:nobias}, with $x_t$ the decision of $\pi_f$,
\begin{align*}
J_t&=\cE_{S_{t-1}}\bigl[r_t+J_{t+1}(x_t,\cdot)\bigr]\\
&\ge\cE_{S_{t-1}}\bigl[r_t+f_{t+1}(x_t,\cdot)\bigr]=(\Bop f)_t\ge f_t,
\end{align*}
which proves the claim on $\pi_f$ by backward induction and the first inequality of the chain. The second holds because $\pi_f$ is admissible. As in Theorem~\ref{thm:strongcont}, $\Phi^f\in\Lgen$, which gives the third by weak duality. For every schedule, $r_t-(F^f_t-\cE_{S_{t-1}}F^f_t)=\cE_{S_{t-1}}F^f_t-f_{t+1}(x_t,y)\le(\Bop f)_t(x_{t-1},y)-f_{t+1}(x_t,y)$, and summing over $t$,
\begin{align*}
r-\Phi^f&\le\sum_{t\in\T}\bigl[(\Bop f)_t(x_{t-1},y)-f_{t+1}(x_t,y)\bigr]\\
&=(\Bop f)_1(x_0)+\sum_{t=2}^{T}\bigl((\Bop f)_t-f_t\bigr)(x_{t-1},y),
\end{align*}
because $f_{T+1}=0$. Taking the supremum over schedules and expectations gives the last inequality. \Halmos
\end{proof}

\begin{remark}[Where the slack comes from]\label{rem:slack}
The residual $R^f$ is a crude measure of the slack of $U(\Phi^f)$, and the slack itself has an exact expression. Let $D=\cV-f$ be the error of $f$, let $\xi^f_t(d,y)=D_{t+1}(x_t,y)-(\cE_{S_{t-1}}D_{t+1}(x_t,\cdot))(y)$ be its innovation along a schedule, and let $\mathrm{reg}_t(d,y)=\cV_t(x_{t-1},y)-Q_t(x_{t-1},x_t,y)\ge0$ be the regret of the decision of period $t$. Then $\Phi^f=\Phi^\ast-\sum_t\xi^f_t$, and the telescoping sum in the proof of Theorem~\ref{thm:strongcont} gives $r-\Phi^f=V^\ast-\sum_t\mathrm{reg}_t+\sum_t\xi^f_t$ for every schedule. Hence
\[
U(\Phi^f)-V^\ast=\E\Bigl[\sup_{d\in\X}\sum_{t\in\T}\bigl(\xi^f_t-\mathrm{reg}_t\bigr)(d,Y)\Bigr].
\]
The bound is loose only to the extent that a clairvoyant can collect more innovation of the error than it pays in regret. Since $\sum_t\xi^f_t$ has mean zero along an optimal policy, the bound is tight if and only if the schedule of every optimal policy attains the supremum on almost every path. This can happen when $f$ is far from $\cV$: in an instance with finitely many schedules and scenarios in which the optimal decision is unique in every state, every other schedule costs a regret that is bounded away from zero, and the bound is tight as soon as the innovations of the error are smaller than that. With continuous fractions there are deviations of arbitrarily small regret, and some slack is to be expected.
\end{remark}

\begin{proof}{Proof of Corollary~\ref{cor:lookahead}.}
(a) $\Wbar$ is a subsolution and $\Bop$ is monotone, so $\Bop^{\ell}\Wbar$ increases with $\ell$. In the last period a plan and a policy coincide, so $\Wbar_T=\cV_T$, and by induction $(\Bop^\ell\Wbar)_t=\cV_t$ for $t\ge T-\ell$. (b) The statements on lookahead follow from Theorem~\ref{thm:pair} applied to the subsolutions $\Bop^{\ell-1}\Wbar$. For the rolling horizon, let $J_t$ be its expected reward from period $t$ on and suppose $J_{t+1}\ge\Wbar_{t+1}$. With $x_t$ its decision and $S=S(x_{t-1})$,
\begin{align*}
J_t&=\bar r_t+\cE_S\bigl[J_{t+1}(x_t,\cdot)\bigr]\\
&\ge\bar r_t+\cE_S\bigl[\Wbar_{t+1}(x_t,\cdot)\bigr]\\
&\ge\bar r_t+W_{t+1}\bigl(x_t;m(S,\cdot)\bigr)=\Wbar_t,
\end{align*}
where the second inequality is Lemma~\ref{lem:premium}(ii) and the last equality holds because $x_t$ is the first decision of an optimal plan. (c) $V^\ast=\max_{x_1}\E[r_1+\cV_2(x_1,Y)]$ and $V^{(1)}=\max_{x_1}\E[r_1+\Wbar_2(x_1,Y)]$, so $V^\ast-V^{(1)}\le\max_{x_1}\E[(\cV_2-\Wbar_2)(x_1,Y)]$, and $J(\pi^{\LA})\ge V^{(1)}$. (d) By Lemma~\ref{lem:premium}, $(\Bop\Wbar)_t-\Wbar_t\le\max_xb_t(x_{t-1},x,\cdot)$; apply Theorem~\ref{thm:pair}. \Halmos
\end{proof}

\paragraph{The residual of lookahead.}
In the mine, the right-hand side of Corollary~\ref{cor:lookahead}(c) obeys the bound of Proposition~\ref{prop:adaptivity}, applied to the continuation problem under the conditional law of the grades. With nonincreasing discount factors, for almost every $y$ and every state $x_1$, with $S=S(x_1)$ and $m_c=m_c(S,\cdot)$,
\begin{align*}
&\cV_2-\Wbar_2\le\sum_{c\notin S}\delta_{e'(c)}\,\cE_S\bigl[(M_c-m_c)^+\bigr]\\
&\quad+(1-\eta)\sum_{c\notin S}\delta_{e'(c)+1}\,\cE_S\bigl[(V_c-m_c)^+\bigr],
\end{align*}
where both sides are evaluated at $(x_1,y)$ and $e'(c)\ge2$ is the earliest period in which $c$ can start from $x_1$. The proof is that of Proposition~\ref{prop:adaptivity}: bench-phases in $S$ have known values and contribute only to the first term of the decomposition, and for $c\notin S$ the conditional expectation of $V_c$ given the grades outside $\R(c)$ is still $M_c$, because $S\subseteq\C\setminus\R(c)$.

\subsection{The Wedge and Total Loss}\label{sec:ec-wedge}

\begin{proof}{Proof of Proposition~\ref{prop:wedge}.}
With two periods, lookahead is optimal by Corollary~\ref{cor:lookahead}(a) and (b), since $V^{(1)}=V^\ast$. In period 1 the plan that strips and mines has conditional expected value $\beta\mu-k$, so the rolling horizon strips if and only if $\beta\mu>k$. If it strips, it mines bench-phase 2 in period 2 exactly when $\mu+\sigma\rho G_1>0$, which is the optimal continuation, and it earns $\beta\,\Psi(\mu,|\rho|\sigma)-k>0$. After stripping, the static value of the state is $\beta(\mu+\sigma\rho G_1)^+$, whose mean is $\beta\,\Psi(\mu,|\rho|\sigma)$, and the value of the continuation at the prior mean is $\beta\mu^+$. \Halmos
\end{proof}

\begin{proof}{Proof of Proposition~\ref{prop:forfeit}.}
Take $n$ independent copies of Example~\ref{ex:module} with $\mu=0$ and $0<k<\beta|\rho|\sigma/\sqrt{2\pi}$, unit tonnages, capacity $n$ in each of $T$ periods, and $\delta_t=\beta^{t-1}$. By independence nothing learned in one copy changes the conditional means in another, and the copies interact only through the capacity, which will not bind in what follows. In every period and state, a copy that has not been stripped has a top bench-phase worth $-k$ and a bottom bench-phase with conditional mean $0$; no plan gains from stripping it, so the rolling horizon never strips and $J(\pi^{\RH})=\Vstat=0$. For a single copy, the only information is the grade of the top bench-phase, so the best policy strips in some period $s$ and mines in period $s+1$ when the conditional mean is positive. This is worth $\beta^{s-1}(\beta|\rho|\sigma/\sqrt{2\pi}-k)$, which is largest for $s=1$. Applying it to every copy uses at most $n$ units of capacity per period, so $V^\ast=n(\beta|\rho|\sigma/\sqrt{2\pi}-k)$. In period 1 the lookahead objective is additive over copies: a copy that is stripped contributes $-k+\beta\,\E[(\sigma\rho G_1)^+]>0$, and a copy that is not contributes its static value, which is zero. Lookahead therefore strips every copy in period 1, mines in period 2 the bottom bench-phases with positive conditional mean, and earns $V^\ast$. \Halmos
\end{proof}

\paragraph{Lookahead can do worse than re-planning.}
One-step lookahead prices only the information that the next decision reveals, and it can give up a plan whose value comes from information that the plan would collect later on its own. Take $T=3$, one bench-phase per period, $\delta=(1,0.9,0.81)$, and two independent groups of bench-phases. In the first, $a$ and $b$ have no precedence relation and share a fair binary signal; $a$ is worth $-0.05$, and $b$ is worth $1$ or $-1.6$ according to the signal. In the second, $c\prec d\prec e$, the value of $c$ is $0$, that of $d$ is $0.01$, and $d$ and $e$ share a fair binary signal that makes $e$ worth $2$ or $-2.2$. The rolling horizon starts $c$, then $d$, which is worth mining at its mean, and then $e$ if the signal is favorable; it earns $0.819=V^\ast$. Lookahead credits the start of $a$, which reveals the first signal, with $0.404$, and the start of $c$, which reveals nothing, with the value $0.009$ of mining $d$; it starts $a$ and earns $0.404$, half of the optimal value. The probing policy of Section~\ref{sec:commit} is guaranteed the best score of its candidates rather than $J(\pi^{\RH})$, so the instance also shows that the difference matters when probes are short: with one-period probes the policy behaves like lookahead, while the two-period probe that starts $c$ and then $d$ has score $0.819$.

\subsection{Incremental Information}\label{sec:ec-increment}

\begin{proof}{Proof of Proposition~\ref{prop:increment}.}
Write $W=W_{t+1}(x_t;\cdot)$, and let $\mathcal{A}$ be the set of vectors $a$ with components $a_c=\sum_{s>t}\delta_s(w_{cs}-w_{c,s-1})$ generated by the feasible continuations from $x_t$, so that $W(v)=\max_{a\in\mathcal{A}}a^\top v$. Every $a\in\mathcal{A}$ satisfies $0\le a_c\le\delta_{t+1}(1-w_{ct})$, because the fractions are nondecreasing and the discount factors nonincreasing. Hence, for any two vectors $v$ and $v'$,
\begin{equation}\label{eq:lipW}
\begin{aligned}
W(v')&\le W(v)+\max_{a\in\mathcal{A}}a^\top(v'-v)\\
&\le W(v)+\delta_{t+1}\sum_{c\in\C}(1-w_{ct})\,(v'_c-v_c)^+.
\end{aligned}
\end{equation}
Let $S^\circ\supseteq S$ be closed and $S'=S(x_t)\cup S^\circ$, which is closed. By the tower property, $\cE_{S(x_t)}[m(S',\cdot)]=m(S(x_t),\cdot)$, so Jensen's inequality for the convex function $W$ gives $W(m(S(x_t),\cdot))\le\cE_{S(x_t)}[W(m(S',\cdot))]$, and, since $S\subseteq S(x_t)$,
\begin{equation}\label{eq:jensenW}
\cE_S\bigl[W(m(S(x_t),\cdot))\bigr]\le\cE_S\bigl[W(m(S',\cdot))\bigr].
\end{equation}
Apply \eqref{eq:lipW} with $v=m(S^\circ,\cdot)$ and $v'=m(S',\cdot)$. The components $c\in S^\circ$ of the two vectors coincide, since both equal $V_c$, so
\begin{equation}\label{eq:incW}
\begin{aligned}
\cE_S\bigl[W(m(S',\cdot))\bigr]&\le\cE_S\bigl[W(m(S^\circ,\cdot))\bigr]\\
&\quad+I_t(x_t;S^\circ).
\end{aligned}
\end{equation}
(i) Take $S^\circ=S$. The vector $m(S,\cdot)$ is a function of the observed signals, so $\cE_S[W(m(S,\cdot))]=W(m(S,\cdot))$, and \eqref{eq:jensenW} and \eqref{eq:incW} give $b_t=\cE_S[W(m(S(x_t),\cdot))]-W(m(S,\cdot))\le I_t(x_t;S)$. (ii) Take $S^\circ=S^{\RH}$, which is determined by the observed signals. Adding $\bar r_t$ to \eqref{eq:jensenW} and \eqref{eq:incW} gives $\Upsilon_t(x_t;S(x_t))\le\Upsilon_t(x_t;S^{\RH})+I_t(x_t;S^{\RH})$, and the claim follows by subtracting $\Upsilon_t(x^{\RH}_t;S^{\RH})$. (iii) By the tower property $\cE_{S^\circ}\Delta_c=0$, hence $\cE_S\Delta_c=0$ and $\cE_S[\Delta_c^+]=\frac12\cE_S|\Delta_c|\le\frac12(\cE_S[\Delta_c^2])^{1/2}$, and $\cE_{S^\circ}[\Delta_c^2]=\Var(V_c\mid G_{S^\circ})-\cE_{S^\circ}[\Var(V_c\mid G_{S'})]$ by the decomposition of the conditional variance. If the values are affine functions of jointly Gaussian signals, then, given $G_{S^\circ}$, $\Delta_c$ is a centered Gaussian variable whose variance $\Var(V_c\mid G_{S^\circ})-\Var(V_c\mid G_{S'})$ does not depend on the conditioning values, and the expectation of the positive part of a centered Gaussian variable is $\phi(0)$ times its standard deviation. \Halmos
\end{proof}

\begin{proof}{Proof of Proposition~\ref{prop:core}.}
\emph{The core is mined first.} Let $\pi$ be an admissible policy, and let $\pi'$ mine the core in period 1 and otherwise act as $\pi$ does, ignoring $G_0$ until $\pi$ would have observed it. The core fits within the capacity next to any feasible decision about bench-phases 1 and 2, so $\pi'$ is admissible; it collects $v_0$ in period 1 instead of later or never, and the same rewards otherwise. We may therefore restrict attention to policies that mine the core in period 1. The rolling horizon does so as well: since $v_0>0$, $\beta<1$ and the core does not compete for capacity, every optimal plan, at any means, extracts the core at once.

\emph{Conditional laws.} Let $m_{01}=\E[V_2\mid G_0,G_1]$. Given $G_0$, $m_{01}$ is normal with mean $m_0$ and standard deviation $s_{\mathrm{inc}}$, by the decomposition of the variance of $m_{01}$, and $m_0$ is normal with mean $\mu$ and standard deviation $s_0$. Hence $\E[m_{01}^+\mid G_0]=\Psi(m_0,s_{\mathrm{inc}})$ and $\E[\Psi(m_0,s_{\mathrm{inc}})]=\E[m_{01}^+]=\Psi(\mu,s_{01})$.

\emph{The optimal value.} After period 1 the signal of the core is known. If the cap is stripped in period 1, both $G_0$ and $G_1$ are known in period 2, nothing more can be learned, and the ore is mined in period 2 exactly when $m_{01}>0$; the pushback contributes $-k+\beta\,\E[m_{01}^+]=\E X$. If the cap is not stripped in period 1, the only way to earn anything from the pushback is to strip in period 2 and to mine in period 3 when $m_{01}>0$, since stripping in period 3 leaves no time to mine. Given $G_0$ this is worth $\beta(\beta\,\Psi(m_0,s_{\mathrm{inc}})-k)=\beta X$ and is chosen when $X>0$, so the pushback contributes $\beta\,\E X^+$. Therefore $V^\ast-v_0=\max\{\E X,\beta\,\E X^+\}$.

\emph{The rolling horizon.} In period 1 the best plan for the pushback at the prior means either strips in period 1 and mines in period 2, which is worth $\beta\mu-k$, or does nothing; a plan that strips later is worth $\beta(\beta\mu-k)$, which is never better. With $\beta\mu\le k$ and ties broken in favor of idling, the rolling horizon does not strip. In period 2 the means are those given $G_0$, and the best plan strips at once and mines in period 3, which is worth $\beta(\beta m_0-k)$; the rolling horizon strips if and only if $\beta m_0>k$, and in period 3 it mines if and only if $m_{01}>0$. Writing $A=\{\beta m_0>k\}$, its value is $J(\pi^{\RH})-v_0=\beta\,\E[\ind_A(\beta\,\Psi(m_0,s_{\mathrm{inc}})-k)]=\beta\,\E[\ind_AX]$.

\emph{The bound.} We use two properties of $\Psi$: $\Psi(m,s)\ge m^+$, and $\Psi(m,s)-m^+\le\phi(0)\,s$. For the second, $\Psi(m,s)-m^+=s\,h(|m|/s)$ with $h(u)=\phi(u)-u\,\Ncdf(-u)$, and $h$ is decreasing on $[0,\infty)$ because $h'(u)=-\Ncdf(-u)$, so $h\le h(0)=\phi(0)$. On $A$ we have $X\ge\beta m_0-k>0$. On the complement $A^c$ we have $k\ge\beta m_0$ and $k\ge0$, hence $k\ge\beta m_0^+$ and
\[
X\le\beta\bigl(\Psi(m_0,s_{\mathrm{inc}})-m_0^+\bigr)\le\beta\,\phi(0)\,s_{\mathrm{inc}}.
\]
Write $\iota=\beta\,\phi(0)\,s_{\mathrm{inc}}\,\mathbb{P}(A^c)$. Then
\begin{align*}
&\beta\,\E X^+-\beta\,\E[\ind_AX]=\beta\,\E[\ind_{A^c}X^+]\le\beta\,\iota,\\
&\E X-\beta\,\E[\ind_AX]\\
&\qquad=\E[\ind_{A^c}X]+(1-\beta)\,\E[\ind_AX]\\
&\qquad\le\iota+(1-\beta)\,\E[\ind_AX].
\end{align*}
The larger of the two left-hand sides is $V^\ast-J(\pi^{\RH})$, both right-hand sides are at most $\iota+(1-\beta)\,\E[\ind_AX]$, and $\E[\ind_AX]=(J(\pi^{\RH})-v_0)/\beta$. \Halmos
\end{proof}

The closed forms of Proposition~\ref{prop:core} were checked against a dynamic program over all feasible decisions and an enumerative implementation of the rolling horizon, both evaluated by numerical quadrature, on randomly generated instances. When $\beta\mu>k$ the rolling horizon strips at once, as in Proposition~\ref{prop:wedge}, and earns $v_0+\E X$; what it can lose then is the option to wait for the signal of the core, $(\beta\,\E X^+-\E X)^+$, which is a matter of timing and not of probing.

\subsection{Probing with Commitment}\label{sec:ec-commit}

\begin{proof}{Proof of Proposition~\ref{prop:commit}.}
Let $J_t$ be the expected reward of the policy from period $t$ on, given its information, which includes the probe inherited from period $t-1$. In period $T$ every probe is a decision and $J_T$ is the score of the selected one. Let $t<T$, suppose that $J_{t+1}\ge\max_{p\in P_{t+1}}\varsigma_{t+1}(p)$, let $p=(x_t,\dots,x_u)$ be the probe selected in period $t$, and let $S=S(x_{t-1})$. By Corollary~\ref{cor:nobias}, $J_t=\cE_S[r_t+J_{t+1}]$. If $u>t$, the remaining part $p'=(x_{t+1},\dots,x_u)$ belongs to $P_{t+1}$, so $J_{t+1}\ge\varsigma_{t+1}(p')$, and $\cE_S[r_t+\varsigma_{t+1}(p')]=\varsigma_t(p)$ by the tower property, because $S\subseteq S(x_t)$. If $u=t$, the set $P_{t+1}$ contains the rolling-horizon decision, whose score is at least $\Wbar_{t+1}(x_t,\cdot)$ by Lemma~\ref{lem:premium}(ii), so $J_{t+1}\ge\Wbar_{t+1}(x_t,\cdot)$ and $\cE_S[r_t+\Wbar_{t+1}(x_t,\cdot)]=\varsigma_t(p)$. In both cases $J_t\ge\varsigma_t(p)=\max_{p\in P_t}\varsigma_t(p)$, and this maximum is at least the score of the rolling-horizon decision, which is at least $\Wbar_t$. \Halmos
\end{proof}

For an example in which commitment is necessary, take a chain $1\prec2\prec3$ with $T=3$, $\eta=1$, one bench-phase per period, and $\delta_t=\beta^{t-1}$, where bench-phase 1 is overburden with $V_1=-k<0$ and an uninformative grade, $V_2=0$, $V_3=\sigma G_3$, and $(G_2,G_3)$ is standard bivariate normal with correlation $\rho$. Stripping reveals nothing, so neither the rolling horizon nor lookahead ever strips and both earn $\Vstat=0$. The probe that strips and then mines bench-phase 2 has score $\beta^2|\rho|\sigma/\sqrt{2\pi}-k$, which is $V^\ast$ when it is positive.

\paragraph{The probing rolling horizon.} Algorithm~\ref{alg:prh} gives the steps of the policy of Section~\ref{sec:commit} that we implement; the parameters used in the experiments are in Section~\ref{sec:setup}.

\renewcommand{\thealgo}{EC.\arabic{algo}}
\begin{figure}[htbp]
\refstepcounter{algo}\label{alg:prh}
\begin{center}
\begin{minipage}{0.97\textwidth}
\hrule\vspace{4pt}
{\sffamily\bfseries Algorithm \thealgo.}\ \ Probing rolling horizon (PRH) in period $t$, with $n_1$ screening samples, gate $\gamma$, and $n_2$ confirmation samples.
\vspace{4pt}\hrule\vspace{6pt}
\small
\begin{enumerate}
\item Compute the conditional means $m$ of the item values given the observed signals. Solve the deterministic problem at $m$ from the current state; let $p_0$ be its decision for period $t$.
\item Form the candidate set: $p_0$; the remaining part of the probe selected in period $t-1$, if any; and, for each unstarted item $c$ within a fixed number of layers of the started set that $p_0$ does not start, the plan obtained by re-solving the deterministic problem at $m$ with the start of $c$ imposed, cut at the period in which $c$ starts.
\item Draw $n_1$ signal vectors from the conditional law given the observed signals, common to all candidates. For each candidate and each draw, update the means with the signals that the candidate would reveal, and score the candidate by its reward at $m$ plus the value of the linear relaxation of the continuation problem at the updated means.
\item Starting from $p_0$, replace the incumbent by a candidate whenever the mean of the paired score differences exceeds $\gamma$ times their standard error.
\item If the incumbent is not $p_0$, score both on $n_2$ fresh draws with the continuation problem solved to integrality, and return to $p_0$ unless the advantage again exceeds $\gamma$ standard errors.
\item Implement the first decision of the incumbent and observe the signals of the items it starts.
\end{enumerate}
\vspace{2pt}\hrule
\end{minipage}
\end{center}
\end{figure}

\section{Fitting and Reading the Penalties}\label{sec:ec-practice}

\subsection{Fitting Penalties with a Control Variate}\label{sec:ec-control}

Let $\Phi_\theta=\sum_{k=1}^p\theta_k\varphi_k$, where each $\varphi_k$ belongs to $\Lgen$ and $\sup_d|\varphi_k(d,\cdot)|$ is integrable, and write $u(\theta,y)=\sup_{d\in\X}\{r(d,y)-\Phi_\theta(d,y)\}$, so that $U(\theta)=\E u(\theta,Y)$. Let $\pi$ be an admissible benchmark policy, in practice the rolling horizon, with schedule $d^\pi(y)$. The \emph{pathwise gap} is
\begin{align*}
g(\theta,y)=u(\theta,y)&-r\bigl(d^\pi(y),y\bigr)\\
&+\Phi_\theta\bigl(d^\pi(y),y\bigr).
\end{align*}
Given a sample $Y_1,\dots,Y_N$, let $\widehat U_N(\theta)$ and $\widehat G_N(\theta)$ be the sample averages of $u(\theta,Y_n)$ and $g(\theta,Y_n)$, and let $\bar r^{\pi}_N$ and $\bar\varphi_N$ be the sample averages of the reward and of the vector $(\varphi_k)_k$ along the benchmark policy.

\begin{proposition}[Pathwise gap]\label{prop:control}
\begin{itemize}
\item[(a)] $g(\theta,y)\ge0$ for all $\theta$ and $y$, and $g(\cdot,y)$ is convex.
\item[(b)] $\E g(\theta,Y)=U(\theta)-J(\pi)\ge V^\ast-J(\pi)$ for all $\theta$.
\item[(c)] $\widehat U_N(\theta)=\widehat G_N(\theta)+\bar r^{\pi}_N-\theta^\top\bar\varphi_N$, where $\E\bar\varphi_N=0$.
\item[(d)] Let $\Theta$ be a compact convex set and $\hat\theta_N\in\arg\min_{\Theta}\widehat G_N$. Then $U(\hat\theta_N)\to\min_\Theta U$ almost surely, and the same holds for the minimizers of $\widehat U_N$.
\item[(e)] If $\hat\theta$ is computed from data independent of $Y'_1,\dots,Y'_M$, then $\E[\frac1M\sum_mg(\hat\theta,Y'_m)\mid\hat\theta]=U(\hat\theta)-J(\pi)$.
\item[(f)] If $\pi$ is optimal and $\Phi_{\theta^\ast}=\Phi^\ast$ for some $\theta^\ast$, then $g(\theta^\ast,Y)=0$ almost surely.
\end{itemize}
\end{proposition}

\begin{proof}{Proof.}
(a) The schedule $d^\pi(y)$ is feasible in the supremum that defines $u$, and $u(\cdot,y)$ is a supremum of affine functions. (b) $\E[\Phi_\theta(d^\pi,Y)]=0$ by Theorem~\ref{thm:filter}, and $U(\theta)\ge V^\ast$ by weak duality. (c) This is the definition of $g$. (d) The functions $g(\cdot,y)$ are convex and finite with integrable values, so by the strong law on a countable dense set and convexity, $\widehat G_N\to U-J(\pi)$ uniformly on $\Theta$ almost surely \citep[Theorem~10.8]{rockafellar1970}, and the values at the minimizers converge; the argument for $\widehat U_N$ is the same. (e) Condition on $\hat\theta$ and apply (b). (f) By Theorem~\ref{thm:strongcont}, $u(\theta^\ast,Y)=V^\ast$ almost surely. The random variable $r(d^{\pi},Y)-\Phi^\ast(d^{\pi},Y)$ is at most $V^\ast$ and has mean $J(\pi)=V^\ast$, so it equals $V^\ast$ almost surely. \Halmos
\end{proof}

Parts (b) and (e) say that the pathwise gap, evaluated on fresh paths, is an unbiased estimate of the distance between a valid upper bound and the benchmark policy; it is what we report. It is nonnegative on every path, which makes weak duality a check on the implementation, and in our instances its standard error is three to four times smaller than that of the bound itself, because the reward of the policy and the relaxed value move together across paths.

Part (c) explains why the weights should be fitted on $\widehat G_N$ and not on $\widehat U_N$, as in the pathwise optimization of \citet{desai2012}. The two objectives have the same expectation up to a constant and the same limit, but in a finite sample they differ by the linear function $\theta^\top\bar\varphi_N$, whose slope is pure noise: it is the sample mean of a vector that has mean zero under every admissible policy. Minimizing $\widehat U_N$ rewards weights that make the sampled penalties of the benchmark schedules negative, and with a few dozen weights and a few dozen paths this spurious gain is of the order of the true one. The controlled objective removes the term exactly, and it cannot fall below zero on any sample, whereas $\min_\theta\widehat U_N$ can fall below the sampled reward of an admissible policy. In the pit with ore at depth, the uncontrolled fit lowers the training bound further than the controlled fit and returns weights whose bound, on fresh paths, is above the clairvoyant bound (Table~\ref{tab:families}).

The ingredients are standard. Penalties are known to be useful control variates when the value of a policy is estimated \citep{bss2010,brownsmith2022}; the instability of penalties fitted by sample averages is documented for optimal stopping, where it has been addressed by penalizing the empirical variance \citep{belomestny2013} or by randomization \citep{belomestny2023}; and estimating a bound and a policy on common paths goes back to \citet{andersen2004}. We are not aware of a previous use of the penalty of a benchmark policy inside the fitting objective.

\subsection{Features and Numerical Details}\label{sec:ec-features}

The features of a bench-phase $c$ are the innovation $V_c-M_c$ of its own value; two option features, the centered positive part of the updated mean log-grade, in excess of the break-even grade, of its immediate successors and of all its successors; and the continuation-value feature \eqref{eq:qown}, computed with the linear relaxation and centered with four independent draws of $G_c$ given the signals outside $R(c)$. The draws are generated from the signals outside $R(c)$ alone and no policy observes them, so the feature still has conditional mean zero given those signals and the penalty is dual feasible by the argument of Theorem~\ref{thm:filter}; given the signals, the sampled centering differs from the exact one by a term of mean zero, so by Jensen's inequality it can only raise the bound obtained with the same weights. One cross-start term per period, shared by all pairs of lateral neighbors, completes the family. Fitting on the pathwise gap \eqref{eq:pgap}, and not on the bound, removes from the objective a term whose slope in $\theta$ is pure sampling noise (Section~\ref{sec:ec-control}).

The certified gap and the relative bound are point estimates. Since the mean of $g$ bounds $V^\ast-J(\pi)$ from above, the certified gap plus $1.645$ standard errors is a one-sided upper confidence limit at the $95\%$ level for $V^\ast-J(\pi)$ itself; the relative bound involves the estimate of $J(\pi)$ as well, which is why its bound at the $95\%$ level is a percentile of the joint bootstrap distribution. The relaxed problems are solved to a relative optimality gap of $10^{-6}$ and the value of the incumbent solution is stored, so $u(\theta,y)$ may be underestimated by at most $10^{-6}|u(\theta,y)|$ on each path. Adding this amount to every path changes no figure reported in the paper except one share in Table~\ref{tab:families}, $40.5\%$ for the higher-variance pit with all features, which becomes $40.4\%$; adding it also to the clairvoyant values, which are solved to the same tolerance, changes none. On the deposits at the low prices the control variate of Section~\ref{sec:setup} divides the standard error of the value of RH by two to seven, and it keeps the sampling error of the static plan, which is large there, out of every ratio. The cells of one instance family share their paths, so the differences between rows of a table are measured on the same paths, and the rows are not independent replications. Because the gain from probing has the payoff of an option, we report besides its mean the share of the total gain that comes from the five best paths and the mean without the best path or without the best five (Tables~\ref{tab:tau} and~\ref{tab:payoff}).

\subsection{What the Theory Says about the Fitted Weights}\label{sec:ec-regularities}

\paragraph{The time profile of the own weights.}
The ideal penalty loads on the own-value innovation with a coefficient that is the discount factor times a function of the remaining horizon.

\begin{proposition}[Time shift]\label{prop:timeshift}
Suppose that $\delta_t=\beta^{t-1}$ and that the capacities $K_t$ do not depend on $t$, and write $\cV^{[n]}_1(x,y)$ for the optimal value of the $n$-period problem started in state $x$ with observed grades $y_{S(x)}$. Then, in the $T$-period problem and with $n=T-t+1$, $\cV_t(x_{t-1},y)=\beta^{t-1}\,\cV^{[n]}_1(x_{t-1},y)$, and the terms of the ideal penalty satisfy
\begin{align*}
&\bigl(F_t-\cE_{S_{t-1}}F_t\bigr)(d,y)\\
&\qquad=\beta^{t-1}\bigl(F^{[n]}_1-\cE_{S(x_{t-1})}F^{[n]}_1\bigr)(x_{t-1},x_t,y),
\end{align*}
where $F^{[n]}_1$ is the function $F_1$ of the $n$-period problem started in $x_{t-1}$. The same scaling holds for the own innovations and the lateral terms of \eqref{eq:ownlat}. Moreover, if $c$ is the only bench-phase started in the last period, then $\varepsilon^{\mathrm{own}}_{Tc}=\delta_T\,w_{cT}\,(V_c-M_c)$.
\end{proposition}

\begin{proof}{Proof.}
With constant capacities the sets $\cD_t$ do not depend on $t$, and $r_t=\beta^{t-1}r_1$. The continuation problem from period $t$ in state $x_{t-1}$ is therefore the $(T-t+1)$-period problem started in $x_{t-1}$, with all rewards multiplied by $\beta^{t-1}$; this gives the first identity by backward induction and the others by linearity of the conditional expectations. In the last period $\cV_{T+1}=0$, so $F_T=r_T$, and if $N_T(d)=\{c\}$ the only term of $r_T$ that is not a function of the grades in $S_{T-1}$ is $\delta_Tw_{cT}V_c$. \Halmos
\end{proof}

For an earlier period, the own innovation is $\delta_tw_{ct}(V_c-M_c)$ plus the innovation of the continuation value, which contains the value of the part of $c$ that is still in the ground and the update of the beliefs about the bench-phases below it. If $c$ is sure to be completed, the first two pieces add up to a loading $\sum_{s\ge t}\delta_s(w_{cs}-w_{c,s-1})\le\delta_t$ on $V_c-M_c$, whatever fraction is mined in the start period; the option to abandon $c$ lowers it. The prediction is that the fitted loading on the own-value innovation, divided by $\delta_t$, is nearly constant in $t$ and at most one. In the four pits with $32$ bench-phases the ratio ranges over $0.66$--$0.74$, $0.80$--$1.00$, $0.75$--$0.85$, and $0.51$--$0.61$ across the eight periods; it rises slightly over the first periods and is flat afterward.

\paragraph{Cross-start weights.}
The fitted cross-start weights are indistinguishable from zero, below $0.02$ in absolute value in every fit. With one weight per period shared by all lateral pairs, this says that the lateral term has no common component that such a weight could price, not that the lateral term is negligible.

\paragraph{Why the charge is attached to the start.}
The penalty $\sum_{t,c}\delta_t(1-z_{c,t-1})(w_{ct}-w_{c,t-1})(V_c-M_c)$ belongs to $\Lown$, it is the second term in the proof of Proposition~\ref{prop:adaptivity}, and its relaxed problem is linear after the products are replaced by variables. It charges only what is mined in the start period, so a clairvoyant starts a rich bench-phase with the minimum fraction and mines the rest later at full value, while it collects the subsidy on the poor bench-phases that must be mined anyway. On $100$ test paths of two of the synthetic pits this penalty moved the bound away from $V^\ast$: the share of the clairvoyant gap of the rolling horizon that it closed was $-49.6\%\pm9.0\%$ and $-72.5\%\pm11.9\%$ with half the loading, and $-197.7\%\pm22.8\%$ and $-303.8\%\pm32.2\%$ with the full loading $\delta_t$. In the ideal penalty the missing piece is supplied by the innovation of the continuation value; a start penalty supplies it by charging the whole bench-phase at once. On a chain, Proposition~\ref{prop:unitchain}(c) says exactly what is missing: the penalty above is the member of $\Lfr$ with slope $\delta_t(V_c-M_c)$ and no intercept, whereas the ideal slope and intercept also carry the innovations of the continuation values at the two start fractions.

\paragraph{Features, fitting objective and checks.}
Among the features, the continuation-value feature alone closes $9\%$ to $24\%$ of the clairvoyant gap of the rolling horizon in the four pits of $32$ bench-phases, and adding it to the own-value and option features changes the share closed by at most seven points in either direction (Table~\ref{tab:families}). The last column of that table shows what the control variate of Section~\ref{sec:ec-control} is worth: fitted on the bound itself, the same features close $28.7\%$ instead of $40.0\%$ in the pit with central ore, and in the pit with ore at depth the fitted weights make the bound worse than the perfect-information bound on fresh paths ($-27.7\%$ against $53.6\%$). The penalty has zero mean along the rolling horizon in every test we ran: over $32$ components and $300$ independent paths in the pit with central ore the chi-square statistic per degree of freedom is $0.99$, and on the deposits the mean of the penalty along the rolling horizon is within $2.2$ standard errors of zero in every cell, with opposite signs in the two deposits. Its variance along a policy is large, so the raw sample mean of the penalized bound is too noisy to be used directly, and certified gaps are computed path by path. Fitting a certificate took between $20$ and $100$ minutes in the synthetic pits, the longest for the pit with $72$ bench-phases and $12$ periods.

\paragraph{How much start penalties can close.}
By Lemma~\ref{lem:undetect}, every start penalty gives a bound at least as large as the value of the best rule that meets one requirement only, that start periods be measurable with respect to the signals outside successor sets, and on a finite grid of fractions the best start penalty attains that value (Proposition~\ref{prop:multipliers}). Three advantages of the clairvoyant survive the requirement: production after a start may use all the signals, starts may use lateral signals, and a finite-dimensional family constrains only the correlations of the start indicators with a few features. The share of the gap closed by start penalties is therefore a property of the instance and of the features, not of the method, and it need not approach one. What the duality guarantees is that the bound is valid for every weight vector, and Theorem~\ref{thm:pair} says where the remaining slack comes from when the policy and the penalty are generated by the same function.

\subsection{An Exact Study on Small Instances}\label{sec:ec-exactstudy}

On instances with a few bench-phases, fractions in $\{0,\eta,1\}$ and signals on a finite support, every quantity of Sections~\ref{sec:policies} and~\ref{sec:computational} can be computed without sampling: the optimal value by a dynamic program over information classes, the values of the policies by enumeration, and the best bound of a family of penalties as the optimal value of the linear program of Proposition~\ref{prop:multipliers}. Table~\ref{tab:exact} reports nine such instances. Every signal is built from independent standard variables on the three-point support $\{-\sqrt3,0,\sqrt3\}$, with probabilities $1/6$, $2/3$, and $1/6$, which matches the first five moments of the normal law; tonnages are one, the discount factor is $0.9$ per period, and capacity allows one bench-phase per period unless stated otherwise. In a \emph{chain}, a waste cap of value $-0.3$, which reveals the level $Z$ of its pushback, lies over one to three ore benches of value $0.1+0.8Z+0.5E_b$; in one variant a bench of value $0.5$, which reveals nothing about the pushback, must be mined first. In the instance with \emph{two pushbacks}, each a cap over one ore bench of value $0.2+0.8Z_p+0.6E_p$, the levels of the two pushbacks have correlation $0.6$, there are three periods, and two bench-phases fit in a period. The \emph{mini pit} has two phases and two benches with the precedence of a pit: the two benches of a core, of value $0.4+0.2L$ each, reveal a deposit-wide level $L$; a cap of value $-0.3$ reveals the level $Z$ of the pushback; and the ore below the cap, of value $0.1+0.2L+0.6Z+0.5E$, requires both the cap and the lower bench of the core. It has four periods and a capacity of $1.5$. The script that computes the table is part of the code provided with the paper.

The features of Section~\ref{sec:setup}, with their best period-specific weights, close the same share of $\VPI-V^\ast$ as the best start penalty, to within one point in every instance, so the looseness of the start bounds in these instances is that of the family and not of the features. With $\eta=0.05$ the start family closes between $37\%$ and $97\%$; less the deeper the pushback and the more that can be mined in a period, and all of it with $\eta=1$ in the chain, as Proposition~\ref{prop:unitchain}(b) predicts. The family $\Lfr$ of Section~\ref{sec:ec-chain}, whose charges are affine in the fraction mined in the start period, closes the whole gap in the five chains with $\eta<1$ in which one bench-phase starts per period, as part (c) of that proposition predicts, and also in the mini pit; it closes $82\%$ and $94\%$ in the two instances in which two bench-phases fit in a period. Multiplying each feature by that fraction closes between $70\%$ and $100\%$. The last column evaluates the primal--dual pair of Theorem~\ref{thm:pair} with $f=\Wbar$, computed exactly; on every instance the penalty has mean zero under every randomized nonanticipative policy, by the linear program of Proposition~\ref{prop:multipliers} with the penalty as objective. This single penalty, with no weights to fit, closes between $89\%$ and $100\%$ of the gap, and $95\%$ or more in eight of the nine instances. The best start penalty is tighter only in the mini pit, and the best penalty of $\Lfr$ is at least as tight in seven instances and less tight in the two in which two bench-phases fit in a period. Together with lookahead, its greedy policy, it brackets $V^\ast$ within $11\%$ of the bound in every instance and within $2.2\%$ in seven. What the scheduling structure of the relaxed problem costs is thus large for start penalties without fraction terms, up to $60$ points of the gap, and small for $\Lfr$ except where two bench-phases start in a period. The generated penalty has no such structure: it charges every period through a conditional expectation given the started set of the schedule, so at the scale of the deposits it cannot be evaluated by solving one scheduling problem per path. The instances are built around the wedge, so the rolling horizon earns no more than the static plan except in the mini pit. One-step lookahead comes within $11\%$ of the optimal value in every instance and attains it in five of the nine, and PRH with exact scores, which restricts lookahead to a few candidates, comes within the same margin and attains it in four.

\begin{table}[h]
\TABLE{Exact values and bounds on small instances.\label{tab:exact}}
{\footnotesize\begin{tabular}{@{}lrrrrrrcccc@{}}
\hline\up
 & & & & & & & \multicolumn{4}{c}{Dual bounds (share of $\VPI-V^\ast$ closed)}\\
 & & & & & & & Start & Start family & Features with & Penalty\\
Instance & Static & RH & LA & PRH & $V^\ast$ & $\VPI$ & family & with fractions & fractions & of $\Wbar$\down\\\hline\up
Chain, cap over 1 ore bench, $T=3$ & 0.000 & 0.000 & 0.144 & 0.144 & 0.144 & 0.236 & 0.160 (82\%) & 0.144 (100\%) & 0.144 (100\%) & 0.144 (100\%)\\
Chain, cap over 2 ore benches, $T=4$ & 0.000 & 0.000 & 0.325 & 0.325 & 0.364 & 0.500 & 0.412 (65\%) & 0.364 (100\%) & 0.364 (100\%) & 0.366 (99\%)\\
Chain, cap over 3 ore benches, $T=5$ & 0.000 & 0.000 & 0.595 & 0.595 & 0.595 & 0.738 & 0.665 (51\%) & 0.595 (100\%) & 0.598 (98\%) & 0.603 (95\%)\\
\quad two benches per period, $T=4$ & 0.000 & 0.000 & 0.666 & 0.621 & 0.666 & 0.864 & 0.791 (37\%) & 0.701 (82\%) & 0.726 (70\%) & 0.671 (97\%)\\
\quad $\eta=0.5$ & 0.000 & 0.000 & 0.515 & 0.523 & 0.523 & 0.738 & 0.560 (83\%) & 0.523 (100\%) & 0.523 (100\%) & 0.527 (98\%)\\
\quad $\eta=1$ & 0.000 & 0.000 & 0.467 & 0.467 & 0.467 & 0.738 & 0.467 (100\%) & 0.467 (100\%) & 0.467 (100\%) & 0.467 (100\%)\\
Core, then cap over 2 ore benches, $T=5$ & 0.500 & 0.500 & 0.793 & 0.793 & 0.828 & 0.950 & 0.870 (65\%) & 0.828 (100\%) & 0.828 (100\%) & 0.829 (99\%)\\
Two pushbacks, correlation $0.6$ & 0.000 & 0.000 & 0.365 & 0.342 & 0.365 & 0.623 & 0.444 (69\%) & 0.379 (94\%) & 0.387 (91\%) & 0.371 (98\%)\\
Mini pit, two phases by two benches & 0.762 & 0.794 & 0.864 & 0.864 & 0.866 & 0.921 & 0.867 (97\%) & 0.866 (100\%) & 0.866 (100\%) & 0.872 (89\%)\down\\\hline
\end{tabular}}
{All values are exact. LA is one-step lookahead and PRH the probing rolling horizon with exact scores. ``Start family'' is the best bound of the family of start penalties and ``Start family with fractions'' the best bound of the family $\Lfr$ of Section~\ref{sec:ec-chain}, both computed as the optimal values of the linear programs of Proposition~\ref{prop:multipliers}. ``Features with fractions'' uses the features of Section~\ref{sec:setup}, each also multiplied by that fraction, with their best period-specific weights. ``Penalty of $\Wbar$'' is $U(\Phi^{\Wbar})$ of Theorem~\ref{thm:pair}, generated by the static value at the conditional means. The minimum start fraction is $\eta=0.05$ unless stated otherwise.}
\end{table}

\section{Instances}\label{sec:ec-instances}

In all instances a block, or composite, with log-grade $y$ and tonnage $q$ has value $q\,[\max(a\,e^{y}-b,0)-c]$: it is processed when the revenue $a\,e^{y}$ per ton exceeds the processing cost $b$, and $c$ is the mining cost per ton. The capacity of every period is $0.9$ times the total tonnage divided by the number of periods, and the minimum start fraction is $\eta=0.05$ unless stated otherwise.

\paragraph{Designed family.}
The pit has three phases and six benches, with six blocks per bench-phase and tonnages $1$, $3$, and $5$ per bench-phase in phases 0, 1, and 2. There are six periods, the discount rate is $10\%$ per period, $a=b=1$, and $c=0.2$. Blocks of phase 0 have mean log-grade $0.5$. In phases 1 and 2 the top bench is a cap with mean log-grade $\mu_{\mathrm{cap}}=-1.2$ and the five benches below form the ore zone, with mean log-grade $\mu_{\mathrm{ore}}$. The covariance between two blocks is $0.25\exp(-\text{distance})$, plus $\tau^2$ if both belong to the same outer phase, cap included; in the variant with a barren cap the term $\tau^2$ applies to the ore zone only. In the sweep of Table~\ref{tab:muore}, $\tau=0.6$ and $\mu_{\mathrm{ore}}$ varies. In the sweep of Table~\ref{tab:tau}, $\mu_{\mathrm{ore}}$ and $\mu_{\mathrm{cap}}$ are adjusted so that the prior expected values per ton of the ore and of the cap are those of the base case $\tau=0.6$, $\mu_{\mathrm{ore}}=-0.5$, which gives $(\mu_{\mathrm{ore}},\mu_{\mathrm{cap}})=(-0.227,-0.798)$, $(-0.345,-0.976)$, $(-0.687,-1.460)$, and $(-0.901,-1.749)$ for $\tau=0.30$, $0.45$, $0.75$, and $0.90$.

\paragraph{Synthetic pits.}
The pits have six blocks per bench-phase, $a=b=1$, $c=0.2$, a discount rate of $10\%$ per period, and a Gaussian log-grade field with covariance $\sigma^2\exp(-\text{distance}/\ell)$ and $\sigma=0.8$. In the pit with central ore (four phases, eight benches, eight periods, $\ell=1.5$) the mean log-grade decreases with the distance to the axis. In the pit with ore at depth (same size, $\ell=2$) a low-grade cover lies over richer benches; its variants have $\ell=3$ and $\sigma=1.1$. The two larger pits have the profile with ore at depth, $\ell=2$, and $5\times10$ and $6\times12$ bench-phases with $10$ and $12$ periods. Certificates use $80$ training, $40$ validation, and $200$ test paths, and $40$, $20$, and $100$ for the two larger pits.

\paragraph{MineLib deposits.}
Table~\ref{tab:deposits} describes the two instances. The block model, the precedence relations, the block tonnages, and the discount rate are those of the library. The capacities are not: the library limits each period by resource constraints over two destinations, which on Newman1 are $2.0$ million tons of material mined and $1.1$ million tons processed, and we replace them by the single tonnage limit stated at the beginning of this section ($0.84$ million tons per period on Newman1), with no processing limit and no stockpile; the destination of a composite is chosen after its grade is seen. The value of a block in the library is the better of a waste value and a processing value; we write the processing margin per ton as an affine function of the block grade for each rock type, which is exact on Newman1. On KD the fit explains $97.1\%$ of the variance of the margin, and we use the grade-equivalent that reproduces the margin of each processed block exactly; it differs from the reported grade by $2.1\%$ at the median. In both deposits the block values of the library are reproduced to machine precision. Phases are built from nested pits: we compute the ultimate pit for a grid of revenue factors, by maximum closure, and choose the two factors whose pits are closest to one third and two thirds of the tonnage of the final pit. A bench groups two block levels, and a bench-phase is the part of a bench in a phase; bench-phases with fewer than four blocks are merged with the next one of the same phase, and precedence among bench-phases is inherited from the blocks. Within a bench-phase, the blocks that can be processed are grouped by location into at most four composites, and the remaining blocks form a waste composite. A composite has the tonnage, costs, and revenue at the mean grade of its blocks, and its log-grade deviates from the mean by a Gaussian field with covariance $0.25^2\exp(-\text{distance}/2)+s^2\exp(-\text{distance}/\ell)$ between composite centroids, in block units, where $\ell$ is $0.45$ times the horizontal extent of the pit and $s=0.25$ in the base case. The mean of the log-grade is corrected so that the expected grade is the grade of the library. Newman1 has six periods; for KD we use eight of the twelve periods of the library. The low price multiplies revenues by the factor that delimits the second nested pit, $0.61$ for Newman1 and $0.445$, rounded to $0.45$, for KD.

\begin{table}[h]
\TABLE{The two MineLib instances.\label{tab:deposits}}
{\small\begin{tabular}{@{}lrrrrrccc@{}}
\hline\up
 & & Bench- & Compo- & & Discount & Revenue factors & \multicolumn{2}{c}{Prior values of phases 0, 1, 2}\\
Deposit & Blocks & phases & sites & $T$ & rate & of the phases & library price & low price\down\\\hline\up
Newman1 & 1,060 & 27 & 115 & 6 & 8\% & 0.575, 0.61, 1 & 81.2, 119.8, 63.3 & 8.0, 7.0, 2.8\\
KD & 14,153 & 25 & 100 & 8 & 15\% & 0.365, 0.445, 1 & 30.2, 16.9, 10.0 & 4.5, 1.1, $-2.2$\down\\\hline
\end{tabular}}
{Prior values are sums of the prior expected values of the bench-phases of each phase, in units of $10^5$ (Newman1) and $10^7$ (KD). The low prices are $0.61$ and $0.45$.}
\end{table}

\paragraph{Value-preserving spreads.}
When the long-range standard deviation $s$ is raised, or when a pushback-specific or rock-type effect is added, the mean log-grade of each composite that can be processed is shifted so that its prior expected value, $\E[\max(a\,e^{Y}-b,0)]$ per ton, is the one it has in the base case. The prior values of Table~\ref{tab:deposits} are therefore the same in every cell of Table~\ref{tab:sweep}. If the mean grade were held fixed instead, the prior values of the three phases at $s=0.75$ would rise to $29.1$, $47.1$, and $25.5$ on Newman1 and to $6.3$, $2.4$, and $-1.2$ on KD at the low prices, because the option to send a composite to waste makes its value convex in the grade.

\paragraph{The rock-type effect.}
Each composite of Newman1 is assigned the rock type of the majority of its blocks, and the effect $\tau Z_r$ is added to the log-grade of every ore composite of rock type $r$; waste composites are left alone. The ore composites of the three rock types are spread over the core and the two pushbacks: $13$, $26$, and $33$ for FROR, $8$, $6$, and $4$ for FRWS, and $3$, $4$, and $11$ for OXOR. The index of the last rows of Table~\ref{tab:index} was computed before the policies were run, and a rule for judging its prediction was fixed in advance: the prediction that probing does not pay would count as confirmed if, in both cells, PRH added less than $3\%$ of the value of information with an interval reaching zero. PRH adds $0.3\%$ in both cells, with joint $95\%$ intervals of $-0.6\%$ to $1.4\%$ and $-0.4\%$ to $1.1\%$, and it deviates from RH on $34\%$ and $23\%$ of the paths, against $97\%$ with the pushback-specific effect of spread $0.6$.

\paragraph{The index of Table~\ref{tab:index}.}
For an outer pushback $p$, let $L_p$ be the tonnage-weighted mean log-grade of the blocks, or composites, of its ore, excluding those of its first bench-phase. For a set $B$ of bench-phases, $R^2(B)=1-\Var(L_p\mid G_B)/\Var(L_p)$, which is computed from the covariance matrix. ``Explained by earlier phases'' is $R^2(B)$ for the set $B$ of all bench-phases of phases $0,\dots,p-1$, and ``added by the probe'' is the increase of $R^2$ when the first bench-phase of pushback $p$ is added to $B$.

\paragraph{Other ranges.}
Table~\ref{tab:range} recomputes the index for the deposits with shorter horizontal ranges of the long-range component of the field and with anisotropic versions of it, of the form $s^2\exp(-\{(h/\ell_h)^2+(v/\ell_v)^2\}^{1/2})$ for horizontal and vertical separations $h$ and $v$; the short-range component is unchanged. Shortening the range lowers the share of the variance of a pushback's level that the earlier phases explain, to between $0.02$ and $0.25$ at a twentieth of the extent, which is as low as in the deposits with a pushback-specific effect. Yet the first bench-phase of the pushback never adds more than $0.08$, against $0.44$ to $0.86$ with that effect. The statistic that separates the regimes is therefore what the probe adds, not what the earlier phases explain. The policies were run with the base range only, so the table shows that the conditions of the second regime persist over these ranges, not what the policies earn under them.

\begin{table}[h]
\TABLE{The index of Table~\ref{tab:index} for other ranges of the long-range component of the field.\label{tab:range}}
{\small\begin{tabular}{@{}lccccccc@{}}
\hline\up
 & & \multicolumn{2}{c}{Range, as a fraction of the extent} & \multicolumn{2}{c}{Pushback 1} & \multicolumn{2}{c}{Pushback 2}\\
Deposit & $s$ & horizontal & vertical & earlier phases & probe adds & earlier phases & probe adds\down\\\hline\up
Newman1 & 0.25 & 0.45 & isotropic & 0.69 & 0.00 & 0.75 & 0.01\\
Newman1 & 0.25 & 0.20 & isotropic & 0.53 & 0.00 & 0.57 & 0.01\\
Newman1 & 0.25 & 0.10 & isotropic & 0.34 & 0.00 & 0.38 & 0.00\\
Newman1 & 0.25 & 0.05 & isotropic & 0.22 & 0.00 & 0.25 & 0.00\\
Newman1 & 0.25 & 0.10 & $0.45$ & 0.47 & 0.00 & 0.52 & 0.01\\
Newman1 & 0.25 & 0.05 & $0.45$ & 0.33 & 0.00 & 0.40 & 0.01\\
Newman1 & 0.25 & 0.10 & $\infty$ & 0.58 & 0.00 & 0.58 & 0.02\\
Newman1 & 0.25 & 0.45 & $2$ & 0.55 & 0.00 & 0.60 & 0.00\\
Newman1 & 0.75 & 0.45 & isotropic & 0.82 & 0.00 & 0.87 & 0.01\\
Newman1 & 0.75 & 0.20 & isotropic & 0.63 & 0.00 & 0.68 & 0.01\\
Newman1 & 0.75 & 0.10 & isotropic & 0.36 & 0.00 & 0.40 & 0.00\\
Newman1 & 0.75 & 0.05 & isotropic & 0.12 & 0.00 & 0.14 & 0.00\\
Newman1 & 0.75 & 0.10 & $0.45$ & 0.58 & 0.00 & 0.63 & 0.03\\
Newman1 & 0.75 & 0.05 & $0.45$ & 0.38 & 0.00 & 0.46 & 0.01\\
Newman1 & 0.75 & 0.10 & $\infty$ & 0.78 & 0.00 & 0.73 & 0.03\\
Newman1 & 0.75 & 0.45 & $2$ & 0.69 & 0.00 & 0.78 & 0.00\\
KD & 0.25 & 0.45 & isotropic & 0.58 & 0.06 & 0.58 & 0.00\\
KD & 0.25 & 0.20 & isotropic & 0.36 & 0.06 & 0.35 & 0.00\\
KD & 0.25 & 0.10 & isotropic & 0.15 & 0.03 & 0.13 & 0.00\\
KD & 0.25 & 0.05 & isotropic & 0.05 & 0.01 & 0.02 & 0.00\\
KD & 0.25 & 0.10 & $0.45$ & 0.15 & 0.04 & 0.14 & 0.00\\
KD & 0.25 & 0.05 & $0.45$ & 0.06 & 0.01 & 0.03 & 0.00\\
KD & 0.25 & 0.10 & $\infty$ & 0.15 & 0.04 & 0.14 & 0.00\\
KD & 0.25 & 0.45 & $2$ & 0.49 & 0.00 & 0.45 & 0.00\\
KD & 0.75 & 0.45 & isotropic & 0.73 & 0.07 & 0.72 & 0.00\\
KD & 0.75 & 0.20 & isotropic & 0.48 & 0.08 & 0.47 & 0.00\\
KD & 0.75 & 0.10 & isotropic & 0.23 & 0.05 & 0.20 & 0.00\\
KD & 0.75 & 0.05 & isotropic & 0.07 & 0.01 & 0.03 & 0.00\\
KD & 0.75 & 0.10 & $0.45$ & 0.22 & 0.07 & 0.21 & 0.00\\
KD & 0.75 & 0.05 & $0.45$ & 0.08 & 0.02 & 0.05 & 0.00\\
KD & 0.75 & 0.10 & $\infty$ & 0.23 & 0.07 & 0.21 & 0.00\\
KD & 0.75 & 0.45 & $2$ & 0.73 & 0.00 & 0.71 & 0.00\down\\\hline
\end{tabular}}
{``Earlier phases'' and ``probe adds'' are the first and last columns of Table~\ref{tab:index}. The vertical range is the horizontal one (isotropic), $0.45$ times the extent, infinite, or $2$ block units, the height of a bench. The rows with horizontal range $0.45$ and an isotropic field are the geology of Tables~\ref{tab:sweep} and~\ref{tab:index}. The short-range component is unchanged; no policy was run with these fields.}
\end{table}

\section{Further Experiments}\label{sec:ec-effect}

This section reports the experiments behind the last paragraphs of Sections~\ref{sec:real} and~\ref{sec:penalties}. All of them use the paths of the corresponding cells of Section~\ref{sec:computational}, the exact expected value of the static plan as a control variate for the levels, and joint bootstrap intervals for the ratios.

\paragraph{Fraction terms in the designed family.}
To each start term of the certificates of Table~\ref{tab:certdesigned} we add the same feature multiplied by the fraction of the bench-phase mined in its start period, with a weight of its own for each feature and period, which gives a penalty of the family $\Lfr$ of Section~\ref{sec:ec-chain}. The $54$ weights are fitted on the same $80$ training and $40$ validation paths, starting from the weights of Table~\ref{tab:certdesigned} with the new ones at zero, and evaluated on the same $200$ test paths. Table~\ref{tab:frac} shows the result. Every change in the certified gaps is negative and its interval excludes zero, but the gains are a few points of the clairvoyant gap. Before the run we had set the rule that these terms would replace the start terms in the other tables if they closed at least ten more points of the clairvoyant gap of RH in two of the three cells; the gains are $5.0$, $3.2$, and $5.0$ points.

\begin{table}[h]
\TABLE{Designed family, certificates with and without fraction terms ($200$ test paths of Table~\ref{tab:certdesigned}).\label{tab:frac}}
{\small\begin{tabular}{@{}lccccc@{}}
\hline\up
 & Certified gap of RH & Change & Share of the clairvoyant & RH $\le$ & PRH $\le$\\
$\mu_{\mathrm{ore}}$ & start $\to$ with fraction & (95\% interval) & gap closed, RH; PRH & start $\to$ with fraction & start $\to$ with fraction\down\\\hline\up
$-0.35$ & $1.507\to1.416$ & $[-0.119,-0.065]$ & $17.3\%\to22.3\%$; $27.5\%\to38.3\%$ & $20.2\%\to19.2\%$ & $9.0\%\to7.8\%$\\
$-0.50$ & $2.120\to2.045$ & $[-0.109,-0.048]$ & $8.4\%\to11.6\%$; $16.5\%\to23.0\%$ & $33.6\%\to32.8\%$ & $14.9\%\to13.9\%$\\
$-0.65$ & $1.489\to1.410$ & $[-0.131,-0.035]$ & $6.2\%\to11.2\%$; $13.4\%\to22.5\%$ & $27.7\%\to26.6\%$ & $12.9\%\to11.7\%$\down\\\hline
\end{tabular}}
{At the $95\%$ level the bounds with the fraction terms are $25.2\%$, $38.3\%$, and $32.3\%$ for RH and $9.7\%$, $18.5\%$, and $15.9\%$ for PRH. The certified gap of PRH falls by $0.101$, $0.074$, and $0.072$, with intervals that exclude zero.}
\end{table}

\paragraph{Baselines on the deposits at the low prices.}
Table~\ref{tab:effbase} compares PRH with two simpler policies on the paths of Tables~\ref{tab:minelib}, \ref{tab:sweep} and~\ref{tab:phase10}. The optimistic rolling horizon values every unstarted bench-phase at its conditional mean plus $\lambda$ conditional standard deviations, estimated from $30$ samples, with $\lambda\in\{0,0.1,0.2,0.35,0.5,1\}$ chosen on $100$ validation paths of a separate seed. Blanket probing re-plans as RH does but imposes, in every period but the last, the start of each bench-phase of a pushback not yet opened whose predecessors are complete, dropping imposed starts from the end of the list when capacity does not allow all of them; it imposes $2.7$ to $3.0$ starts per path. Each takes at most about one second per path. In the cells with the effect, blanket probing matches PRH or does slightly better, and the optimistic rolling horizon matches PRH on Newman1 but not on KD. Without the effect there is nothing to gain from probing, and a probe that commits $5\%$ of a bench-phase costs little: blanket probing stays between $-0.6\%$ and $+1.3\%$ of RH, and its only significant difference with RH is a gain of $0.6\%$ on KD at the base standard deviation, where PRH earns $0.6\%$ less than it. With $\lambda=0$ chosen on the validation paths, the optimistic rolling horizon coincides with RH in the two cells at the base standard deviation.

\begin{table}[h]
\TABLE{Deposits at the low prices: baselines ($200$ paths of Tables~\ref{tab:minelib}, \ref{tab:sweep} and~\ref{tab:phase10}).\label{tab:effbase}}
{\small\begin{tabular}{@{}lccccc@{}}
\hline\up
Deposit, $\tau$, $s$ & $\lambda$ & Optimistic vs RH & PRH vs optimistic & Blanket vs RH & PRH vs blanket\down\\\hline\up
Newman1, 0, 0.25 & 0 & $0$ & $-0.4\%$ $[-1.0,0.1]$ & $-0.6\%$ $[-1.9,0.5]$ & $+0.3\%$ $[-0.8,1.5]$\\
Newman1, 0, 0.75 & 0.2 & $+4.8\%$ $[-4.4,18.9]$ & $-2.9\%$ $[-13.6,5.8]$ & $+1.3\%$ $[-1.2,4.3]$ & $+0.5\%$ $[-3.0,4.8]$\\
Newman1, 0.3, 0.25 & 0.35 & $+9.9\%$ $[0.1,23.8]$ & $-0.1\%$ $[-6.5,5.7]$ & $+12.1\%$ $[2.7,25.2]$ & $-2.1\%$ $[-6.6,2.9]$\\
Newman1, 0.6, 0.25 & 0.35 & $+13.6\%$ $[2.8,28.5]$ & $+0.5\%$ $[-6.9,7.0]$ & $+16.7\%$ $[5.9,30.7]$ & $-2.1\%$ $[-5.0,1.1]$\\
KD, 0, 0.25 & 0 & $0$ & $+0.0\%$ $[-0.5,0.7]$ & $+0.6\%$ $[0.2,1.2]$ & $-0.6\%$ $[-1.1,-0.0]$\\
KD, 0, 0.75 & 0.5 & $-1.3\%$ $[-2.9,0.6]$ & $+2.2\%$ $[1.1,3.5]$ & $+0.4\%$ $[-0.1,1.0]$ & $+0.5\%$ $[-0.5,1.9]$\\
KD, 0.3, 0.25 & 0.35 & $+0.6\%$ $[-1.7,3.5]$ & $+3.6\%$ $[1.8,5.7]$ & $+4.2\%$ $[1.5,7.6]$ & $+0.0\%$ $[-1.0,1.2]$\\
KD, 0.6, 0.25 & 0.5 & $+4.4\%$ $[-1.4,13.6]$ & $+6.7\%$ $[5.1,8.4]$ & $+12.4\%$ $[6.2,22.3]$ & $-1.0\%$ $[-1.4,-0.6]$\down\\\hline
\end{tabular}}
{Paired differences relative to the level of the second policy, with joint bootstrap intervals in percent. The rows with $\tau=0$ are the cells at the low prices of Table~\ref{tab:minelib} ($s=0.25$) and of Table~\ref{tab:sweep} ($s=0.75$); with $\lambda=0$ the optimistic rolling horizon is RH. The levels of the optimistic rolling horizon are $13.575$, $20.671$, $15.251$, $18.658$, $3.629$, $4.555$, $3.793$, and $4.113$, in the order of the rows, and those of blanket probing $13.487$, $19.975$, $15.557$, $19.160$, $3.651$, $4.631$, $3.930$, and $4.430$; those of RH and PRH are in Tables~\ref{tab:minelib}, \ref{tab:sweep} and~\ref{tab:phase10}.}
\end{table}

\paragraph{Blanket probing elsewhere.}
Table~\ref{tab:blanket} runs blanket probing on the stored paths of the designed family and on the deposits with costlier probes; the cells and the reading of the comparisons were fixed before the run. In the designed family the rule imposes the start of the cap of each outer phase as soon as the bench beside it in the previous phase is complete. It never does significantly worse than RH. In the eight cells with $\eta=0.05$ in which the outer pushbacks are marginal at the prior ($\mu_{\mathrm{ore}}\le-0.50$ and the sweep in $\tau$), it recovers $74\%$ to $92\%$ of the gain of PRH over RH in seven and all of it with $\mu_{\mathrm{ore}}=-1.00$, where it earns $2.4\%$ more than PRH; PRH does better in five of the eight, by $1.3\%$ to $4.4\%$. With $\eta=1$ the rule also earns more than PRH, by $7.3\%$; neither difference in its favor is significant. Where the static plan already opens an outer pushback ($\mu_{\mathrm{ore}}=-0.20$ and $-0.35$, with an informative or an uninformative cap), the rule stays within about $1\%$ of RH and recovers at most $11\%$ of the gain of PRH, which does better than it by $4.3\%$ to $8.3\%$. On the deposits with the effect, the rule matches PRH with minimum start fractions of one half and one, and does better on KD by $0.8\%$. Without the effect, it stays between $-2.9\%$ and $+0.2\%$ of RH with the costlier probes, none of these differences significant, while PRH, run with $\eta=0.5$, deviates from RH $0.06$ and $0.26$ times per path and stays within $0.2\%$ of it.

\begin{table}[h]
\TABLE{Blanket probing in the designed family and with costlier probes on the deposits: paired differences on common paths.\label{tab:blanket}}
{\small\begin{tabular}{@{}lccccc@{}}
\hline\up
Cell & Paths & Imposed starts & Blanket vs RH & PRH vs blanket & Share of PRH $-$ RH\down\\\hline\up
$\mu_{\mathrm{ore}}=-0.20$ & 300 & 1.45 & $+0.2\%$ $[0.0,\,0.7]$ & $+4.3\%$ $[1.4,\,8.3]$ & $5\%$ $[0,\,20]$\\
$\mu_{\mathrm{ore}}=-0.35$ & 500 & 1.40 & $+1.1\%$ $[0.3,\,2.2]$ & $+8.3\%$ $[4.5,\,13.0]$ & $11\%$ $[3,\,24]$\\
$\mu_{\mathrm{ore}}=-0.50$ & 500 & 2.45 & $+21.4\%$ $[14.7,\,29.2]$ & $+4.4\%$ $[1.2,\,8.0]$ & $80\%$ $[67,\,94]$\\
$\mu_{\mathrm{ore}}=-0.65$ & 500 & 2.23 & $+19.1\%$ $[12.3,\,27.2]$ & $+1.5\%$ $[-0.9,\,3.8]$ & $92\%$ $[80,\,106]$\\
$\mu_{\mathrm{ore}}=-0.80$ & 300 & 2.14 & $+14.8\%$ $[7.7,\,23.3]$ & $+1.3\%$ $[0.1,\,2.9]$ & $91\%$ $[81,\,99]$\\
$\mu_{\mathrm{ore}}=-1.00$ & 300 & 2.07 & $+7.9\%$ $[3.1,\,13.5]$ & $-2.4\%$ $[-6.1,\,0.2]$ & $149\%$ $[95,\,308]$\\
Ore-only level, $\mu_{\mathrm{ore}}=-0.35$ & 300 & 1.78 & $-0.4\%$ $[-1.2,\,0.7]$ & $+8.1\%$ $[2.5,\,15.9]$ & $-5\%$ $[-32,\,10]$\\
$\eta=0.5$, $\mu_{\mathrm{ore}}=-0.50$ & 300 & 2.50 & $+22.0\%$ $[11.5,\,34.5]$ & $+1.8\%$ $[-2.7,\,6.7]$ & $91\%$ $[69,\,118]$\\
$\eta=1$, $\mu_{\mathrm{ore}}=-0.50$ & 300 & 3.00 & $+15.3\%$ $[3.9,\,28.3]$ & $-7.3\%$ $[-15.9,\,1.3]$ & $223\%$ $[57,\,1028]$\\
$\tau=0.30$ & 500 & 2.50 & $+9.1\%$ $[6.3,\,12.3]$ & $+2.9\%$ $[1.4,\,4.7]$ & $74\%$ $[63,\,85]$\\
$\tau=0.45$ & 500 & 2.49 & $+14.9\%$ $[10.3,\,20.2]$ & $+4.1\%$ $[1.1,\,7.4]$ & $76\%$ $[61,\,92]$\\
$\tau=0.75$ & 500 & 2.44 & $+25.5\%$ $[16.7,\,35.9]$ & $+3.8\%$ $[0.0,\,7.8]$ & $84\%$ $[70,\,100]$\\
$\tau=0.90$ & 500 & 2.40 & $+28.2\%$ $[17.3,\,41.7]$ & $+2.1\%$ $[-1.8,\,5.4]$ & $91\%$ $[78,\,109]$\\
Newman1, effect, $\eta=0.5$ & 200 & 2.12 & $+9.4\%$ $[2.7,\,18.5]$ & $-0.6\%$ $[-2.8,\,1.4]$ & $107\%$ $[80,\,159]$\\
Newman1, effect, $\eta=1$ & 200 & 2.79 & $+17.6\%$ $[2.4,\,36.7]$ & $-6.3\%$ $[-16.4,\,3.5]$ & --\\
KD, effect, $\eta=0.5$ & 200 & 3.00 & $+11.3\%$ $[5.2,\,20.9]$ & $-0.8\%$ $[-1.1,\,-0.4]$ & $108\%$ $[104,\,120]$\\
KD, effect, $\eta=1$ & 200 & 3.00 & $+14.6\%$ $[8.2,\,24.6]$ & $-0.8\%$ $[-1.5,\,-0.2]$ & $107\%$ $[102,\,117]$\\
Newman1, no effect, $\eta=0.5$ & 200 & 2.25 & $-1.2\%$ $[-2.7,\,0.2]$ & $+1.2\%$ $[-0.2,\,2.8]$ & --\\
Newman1, no effect, $\eta=1$ & 200 & 2.79 & $-2.9\%$ $[-8.7,\,3.4]$ & -- & --\\
KD, no effect, $\eta=0.5$ & 200 & 3.00 & $+0.2\%$ $[-0.3,\,0.7]$ & $+0.0\%$ $[-0.3,\,0.3]$ & --\\
KD, no effect, $\eta=1$ & 200 & 3.00 & $-0.2\%$ $[-1.0,\,0.7]$ & -- & --\down\\\hline
\end{tabular}}
{Designed-family cells use all their stored paths (Tables~\ref{tab:muore} and~\ref{tab:tau}; the cells with $\eta=0.5$, with $\eta=1$, and with a level shared by the ore zone only, so that the cap is uninformative, are those of Section~\ref{sec:designed}); unless stated, $\eta=0.05$ and $\tau=0.6$. Deposit cells are at the low prices; those with the effect ($\tau=0.6$) use the paths of Section~\ref{sec:ec-effect}, and those without it are new cells with $s=0.25$, in which PRH was run only with $\eta=0.5$. Differences are relative to the level of the second policy, with joint bootstrap intervals in percent; the share of PRH $-$ RH is (blanket $-$ RH)/(PRH $-$ RH), given where PRH $-$ RH is significant. Levels use the exact value of the static plan as a control variate.}
\end{table}

\paragraph{Costlier probes and more paths.}
Table~\ref{tab:eta} repeats the cells with $\tau=0.6$ with a minimum start fraction $\eta$ of $0.5$ and $1$ for every policy, so that a probe commits half of a bench-phase, or all of it, in its start period. The exact value of the static plan changes with $\eta$, since the feasible set does. On KD the gain of PRH is unchanged. On Newman1 it falls to $8.8\%$ with $\eta=0.5$, and with $\eta=1$ the problem itself changes: every value falls by half or more, RH improves on the static plan by only $13\%$, and the gain of PRH is no longer significant. On $500$ paths, of which those of Table~\ref{tab:phase10} are the first $200$, the cells of Newman1 with $\tau=0.3$ and $0.6$ give RH $13.543$ and $15.611$, PRH $14.688$ and $18.436$, and clairvoyant $22.036$ and $25.477$; PRH improves on RH by $1.145\pm0.378$ and $2.826\pm0.644$, or $8.5\%$ ($3.1\%$ to $14.9\%$) and $18.1\%$ ($10.2\%$ to $29.3\%$), and the gain grows with $\tau$ by $1.68\pm0.62$ on the same paths. On the path with the largest gain in each deposit, RH never leaves the first phase while PRH mines the second, and the gain of PRH over RH is almost exactly the loss of RH against the static plan.

\begin{table}[h]
\TABLE{Deposits at the low prices with $\tau=0.6$, minimum start fraction $\eta$ ($200$ paths of Table~\ref{tab:phase10}).\label{tab:eta}}
{\small\begin{tabular}{@{}lrrrrcrc@{}}
\hline\up
 & & & & & & & Clairvoyant gap\\
Deposit, $\eta$ & Static & RH & PRH & Clairv. & PRH $-$ RH & Relative (95\% interval) & RH $\to$ PRH\down\\\hline\up
Newman1, 0.05 & 8.956 & 16.423 & 18.756 & 26.092 & $2.333\pm0.926$ & $+14.2\%$ $[3.6,27.8]$ & $37.1\%\to28.1\%$\\
Newman1, 0.5 & 8.881 & 17.148 & 18.652 & 26.001 & $1.504\pm0.633$ & $+8.8\%$ $[2.3,17.6]$ & $34.0\%\to28.3\%$\\
Newman1, 1 & 4.266 & 4.821 & 5.315 & 12.524 & $0.494\pm0.317$ & $+10.2\%$ $[-1.0,24.8]$ & $61.5\%\to57.6\%$\\
KD, 0.05 & 3.388 & 3.940 & 4.387 & 4.620 & $0.447\pm0.140$ & $+11.3\%$ $[5.2,21.1]$ & $14.7\%\to5.0\%$\\
KD, 0.5 & 3.388 & 3.949 & 4.360 & 4.595 & $0.411\pm0.137$ & $+10.4\%$ $[4.4,20.0]$ & $14.1\%\to5.1\%$\\
KD, 1 & 2.784 & 3.129 & 3.556 & 3.784 & $0.427\pm0.111$ & $+13.6\%$ $[7.4,23.7]$ & $17.3\%\to6.0\%$\down\\\hline
\end{tabular}}
{The rows with $\eta=0.05$ are those of Table~\ref{tab:phase10}. ``Static'' is the exact expected value of the static plan for each $\eta$.}
\end{table}

\section{Additional Tables}\label{sec:ec-tables}

\begin{table}[h]
\TABLE{Designed family, sweep in the mean log-grade of the ore ($\tau=0.6$).\label{tab:muore}}
{\small\begin{tabular}{@{}rrrrcccrr@{}}
\hline\up
 & & & & & & & \multicolumn{2}{c}{Clairvoyant gap}\\
$\mu_{\mathrm{ore}}$ & Paths & RH & PRH & PRH $-$ RH & 95\% interval & Relative & RH & PRH\down\\\hline\up
$-0.20$ & 300 & 8.603 & 8.992 & $0.389\pm0.147$ & $[0.14,\,0.70]$ & $+4.5\%$ & 13.3\% & 9.4\%\\
$-0.35$ & 500 & 6.485 & 7.100 & $0.615\pm0.132$ & $[0.37,\,0.89]$ & $+9.5\%$ & 19.0\% & 11.3\%\\
$-0.50$ & 500 & 4.272 & 5.416 & $1.144\pm0.179$ & $[0.83,\,1.52]$ & $+26.8\%$ & 33.6\% & 15.8\%\\
$-0.65$ & 500 & 3.933 & 4.754 & $0.821\pm0.167$ & $[0.52,\,1.18]$ & $+20.9\%$ & 28.2\% & 13.2\%\\
$-0.80$ & 300 & 3.774 & 4.392 & $0.618\pm0.166$ & $[0.32,\,0.98]$ & $+16.4\%$ & 23.9\% & 11.5\%\\
$-1.00$ & 300 & 3.787 & 3.986 & $0.199\pm0.075$ & $[0.07,\,0.36]$ & $+5.3\%$ & 14.2\% & 9.7\%\down\\\hline
\end{tabular}}
{Values of RH and PRH are the exact expected value of the static plan ($7.224$ at $\mu_{\mathrm{ore}}=-0.20$, $4.729$ at $-0.35$ and $3.787$ below) plus the mean paired difference with it; paired differences with standard errors and bootstrap intervals. The clairvoyant gap of a policy is $(\VPI-J)/\VPI$. The joint bootstrap intervals of the relative gains are $[1.5\%,8.6\%]$, $[5.5\%,14.5\%]$, $[19.0\%,35.8\%]$, $[13.1\%,29.9\%]$, $[8.6\%,25.5\%]$, and $[1.9\%,9.6\%]$.}
\end{table}

\begin{table}[h]
\TABLE{Designed family, value-preserving sweep in the pushback-specific spread $\tau$ ($500$ common paths).\label{tab:tau}}
{\small\begin{tabular}{@{}rrrcccrrccc@{}}
\hline\up
 & & & & & & \multicolumn{2}{c}{Clairvoyant gap} & Share of & Top-five & Mean without\\
$\tau$ & RH & PRH & PRH $-$ RH & 95\% interval & Relative & RH & PRH & RH's gap & share & best path\down\\\hline\up
0.30 & 4.307 & 4.839 & $0.531\pm0.087$ & $[0.37,\,0.71]$ & $+12.3\%$ & 21.5\% & 11.8\% & 45\% & 27\% & 0.49\\
0.45 & 4.327 & 5.176 & $0.849\pm0.132$ & $[0.60,\,1.12]$ & $+19.6\%$ & 27.9\% & 13.7\% & 51\% & 26\% & 0.79\\
0.60 & 4.272 & 5.416 & $1.144\pm0.179$ & $[0.83,\,1.52]$ & $+26.8\%$ & 33.6\% & 15.8\% & 53\% & 26\% & 1.06\\
0.75 & 4.306 & 5.609 & $1.303\pm0.228$ & $[0.91,\,1.79]$ & $+30.3\%$ & 36.4\% & 17.1\% & 53\% & 30\% & 1.18\\
0.90 & 4.330 & 5.669 & $1.339\pm0.272$ & $[0.87,\,1.92]$ & $+30.9\%$ & 38.4\% & 19.4\% & 50\% & 37\% & 1.18\down\\\hline
\end{tabular}}
{Values of RH and PRH are the exact expected value of the static plan, $3.787$, plus the mean paired difference with the static plan (Section~\ref{sec:setup}). ``Share of RH's gap'' is $(J(\pi^{\PRH})-J(\pi^{\RH}))/(\VPI-J(\pi^{\RH}))$. ``Top-five share'' is the part of the total gain that comes from the five best paths. The joint bootstrap intervals of the relative gains are $[8.6\%,16.6\%]$, $[13.9\%,26.2\%]$, $[19.0\%,35.8\%]$, $[20.5\%,42.1\%]$, and $[19.4\%,45.2\%]$. On the same paths, the increments of PRH $-$ RH between consecutive cells are $0.32\pm0.08$, $0.30\pm0.08$, $0.16\pm0.07$, and $0.04\pm0.09$. Across cells PRH loses on about two thirds of the paths, $0.13$ to $0.16$ on average, and gains on about one third, $2.0$ to $4.9$ on average.}
\end{table}

\begin{table}[h]
\TABLE{MineLib deposits at the low prices, value-preserving increase of the long-range standard deviation $s$ ($200$ common paths).\label{tab:sweep}}
{\small\begin{tabular}{@{}lrrrcrr@{}}
\hline\up
 & Clairvoyant & Captured & Added by & & Suboptimality & RH share of attainable\\
Deposit, $s$ & $-$ static & by RH & PRH & PRH $-$ RH & of RH, at most & value, at least\down\\\hline\up
Newman1, 0.25 & 11.2 & 41\% & $-0.4\%$ & $-0.049\pm0.038$ & 19.3\% & 59\%\\
Newman1, 0.50 & 18.0 & 54\% & $+0.6\%$ & $\phantom{-}0.110\pm0.144$ & 26.5\% & 59\%\\
Newman1, 0.75 & 22.1 & 49\% & $+1.6\%$ & $\phantom{-}0.350\pm0.344$ & 30.4\% & 57\%\\
KD, 0.25 & 0.52 & 46\% & $+0.2\%$ & $\phantom{-}0.001\pm0.012$ & 3.9\% & 62\%\\
KD, 0.50 & 1.29 & 57\% & $+0.2\%$ & $\phantom{-}0.002\pm0.022$ & 9.9\% & 62\%\\
KD, 0.75 & 1.99 & 61\% & $+2.2\%$ & $\phantom{-}0.044\pm0.029$ & 11.8\% & 67\%\down\\\hline
\end{tabular}}
{``Captured by RH'' and ``Added by PRH'' are shares of the clairvoyant minus static difference. The bootstrap intervals of PRH $-$ RH are $[-0.13,0.01]$, $[-0.09,0.43]$, $[-0.19,1.16]$, $[-0.02,0.03]$, $[-0.04,0.05]$, and $[-0.01,0.10]$. The last column is $(J(\pi^{\RH})-J(\mathrm{static}))/(\bar U-J(\mathrm{static}))$, where $\bar U$ is the smaller of the two estimates $J+g$ of the dual bound obtained with RH and with PRH. The suboptimality bound uses the exact expected value of the static plan, $8.956$ on Newman1 and $3.388$ on KD, plus the mean paired difference of RH with it. At the $95\%$ level (the $95$th and $5$th percentiles of the joint bootstrap distributions), the last two columns become $21.3\%$, $30.5\%$, $36.1\%$, $4.6\%$, $11.0\%$, and $12.7\%$ for the suboptimality of RH, and $53\%$, $53\%$, $48\%$, $54\%$, $57\%$, and $64\%$ for its share of the attainable value.}
\end{table}

\paragraph{Baselines in the designed family.}
The rollout of the rolling horizon scores each candidate by the expected reward of following RH after it, with $10$ samples and a confirmation step; with exact scores it is guaranteed to do at least as well as RH, and it is conservative, with $0.4$ to $0.6$ deviations per path. The optimistic rolling horizon tests whether computing the premium matters or a generic exploration bonus would do; it needs tuning for each instance and has no guarantee. In the variant with a barren cap, the bootstrap interval of the difference behind the gain of $7.7\%$ is $[0.13,0.79]$. We keep the confirmation step of PRH as a safeguard, since it rejects a deviation that only the linear relaxation of the continuation favors; we did not measure its effect separately outside the designed family.

\begin{table}[h]
\TABLE{Designed family, baselines: paired differences on common paths.\label{tab:baselines}}
{\small\begin{tabular}{@{}rccccc@{}}
\hline\up
$\mu_{\mathrm{ore}}$ & Optimistic $-$ RH ($\lambda$) & PRH $-$ optimistic & Rollout $-$ RH & PRH $-$ rollout & PRH $-$ frontier version\down\\\hline\up
$-0.35$ & $0.459\pm0.177$ (0.50) & $0.156\pm0.066$ & $0.274\pm0.136$ & $0.615\pm0.188$ & $-0.061\pm0.044$\\
$-0.50$ & $1.022\pm0.212$ (0.35) & $0.123\pm0.104$ & $0.492\pm0.146$ & $0.692\pm0.296$ & $\phantom{-}0.133\pm0.084$\\
$-0.65$ & $0.301\pm0.193$ (0.50) & $0.519\pm0.073$ & $0.278\pm0.115$ & $0.510\pm0.225$ & $-0.082\pm0.104$\down\\\hline
\end{tabular}}
{The bootstrap intervals of PRH $-$ optimistic are $[0.02,0.28]$, $[-0.10,0.31]$, and $[0.37,0.66]$. Rollout comparisons use $200$ paths.}
\end{table}

\begin{table}[h]
\TABLE{Synthetic pits: policies and certificates.\label{tab:synthetic}}
{\small\begin{tabular}{@{}lrrccccrc@{}}
\hline\up
 & Bench- & & & Clairvoyant & Certified & Share & Subopt.\ of & \\
Pit & phases & $T$ & RH $-$ static & gap of RH & gap of RH & closed & RH, at most & PRH $-$ RH\down\\\hline\up
Central ore & 32 & 8 & $1.14\pm0.16$ & $1.28\pm0.11$ (8.1\%) & $0.77\pm0.05$ & 40\% & 5.0\% & $\phantom{-}0.189\pm0.068$\\
Ore at depth & 32 & 8 & $0.55\pm0.13$ & $0.83\pm0.08$ (4.0\%) & $0.38\pm0.05$ & 54\% & 1.9\% & $-0.004\pm0.001$\\
\quad longer range & 32 & 8 & $1.51\pm0.19$ & $0.79\pm0.07$ (3.6\%) & $0.47\pm0.05$ & 40\% & 2.2\% & $\phantom{-}0.000\pm0.002$\\
\quad higher variance & 32 & 8 & $1.04\pm0.20$ & $1.33\pm0.15$ (2.9\%) & $0.88\pm0.12$ & 34\% & 2.0\% & $\phantom{-}0.042\pm0.039$\\
\quad larger & 50 & 10 & $1.45\pm0.26$ & $1.25\pm0.16$ (3.6\%) & $0.69\pm0.10$ & 45\% & 2.0\% & \\
\quad largest & 72 & 12 & $1.22\pm0.36$ & $1.56\pm0.19$ (2.9\%) & $1.03\pm0.14$ & 34\% & 1.9\% & \down\\\hline
\end{tabular}}
{The clairvoyant gap is also given as a percentage of the perfect-information value. Percentages in this table use sample means of the levels; the control variate of Section~\ref{sec:setup} was not applied to these pits. ``Share closed'' is the part of the clairvoyant gap of RH removed by the penalty. Test paths: $200$ for the pits with $32$ bench-phases and $100$ for the two larger ones, for which PRH was not run. With the certified gap at its upper $95\%$ confidence limit, the suboptimality bounds become $5.6\%$, $2.3\%$, $2.6\%$, $2.4\%$, $2.5\%$, and $2.3\%$.}
\end{table}

\begin{table}[h]
\TABLE{Synthetic pits with $32$ bench-phases: share of the clairvoyant gap of RH closed, by set of features and by fitting objective.\label{tab:families}}
{\small\begin{tabular}{@{}lcccc@{}}
\hline\up
 & Own-value, option & Continuation-value & All & Own-value, option, and cross-start,\\
Pit & and cross-start & feature alone & features & fitted on the bound itself\down\\\hline\up
Central ore & 40.0\% & 14.0\% & 40.3\% & $\phantom{-}28.7\%$\\
Ore at depth & 53.6\% & 23.3\% & 52.6\% & $-27.7\%$\\
\quad longer range & 39.6\% & 8.9\% & 35.3\% & \\
\quad higher variance & 33.5\% & 23.8\% & 40.5\% & \down\\\hline
\end{tabular}}
{The first three columns are fitted on the pathwise gap. The last column uses the same features and paths as the first.}
\end{table}

\begin{table}[h]
\TABLE{Designed family, value-preserving sweep in $\tau$: payoff structure of PRH $-$ RH ($500$ paths).\label{tab:payoff}}
{\small\begin{tabular}{@{}rccccr@{}}
\hline\up
$\tau$ & Share of paths with a loss & Mean loss & Share of paths with a gain & Mean gain & Maximum\down\\\hline\up
0.30 & 0.66 & 0.131 & 0.30 & 2.045 & 20.25\\
0.45 & 0.64 & 0.163 & 0.34 & 2.786 & 30.06\\
0.60 & 0.62 & 0.132 & 0.35 & 3.465 & 45.95\\
0.75 & 0.65 & 0.150 & 0.33 & 4.295 & 63.41\\
0.90 & 0.67 & 0.152 & 0.29 & 4.933 & 81.71\down\\\hline
\end{tabular}}
{}
\end{table}

\end{document}